\documentclass[a4paper,leqno,11pt,twoside]{amsart}
\usepackage{amsmath,amsfonts,amssymb,amsthm,amscd}
\usepackage[utf8]{inputenc}
\usepackage[english]{babel}
\usepackage[colorlinks=true,citecolor=blue, urlcolor=blue, linkcolor=blue,pagebackref]{hyperref}
\usepackage[top=1.in,bottom=1.in,left=1.in,right=1.in]{geometry}
\usepackage{graphicx}
\usepackage{wrapfig}
\usepackage{paralist}
\usepackage{tabto}
\usepackage{standalone}
\usepackage{xfrac}
\usepackage{float}
\usepackage{soul}
\usepackage{comment}

\usepackage{pgf,tikz}
\usetikzlibrary{arrows,chains,decorations.pathreplacing,shapes}

\usepackage[all]{xy}

\usepackage{enumerate}
\usepackage{xcolor}
\usepackage{aliascnt}
\theoremstyle{plain}
\newtheorem{thm}{Theorem}[section]

\newtheorem{thmIntr}{Theorem}

\newaliascnt{exIntr}{thmIntr}

\newaliascnt{propIntr}{thmIntr}

\newaliascnt{corIntr}{thmIntr}
\newtheorem{corIntr}[corIntr]{Corollary}

\newaliascnt{lem}{thm}
\newtheorem{lem}[lem]{Lemma}
\aliascntresetthe{lem}

\newaliascnt{cor}{thm}
\newtheorem{cor}[cor]{Corol\-lary}
\aliascntresetthe{cor}

\newaliascnt{prop}{thm}
\newtheorem{prop}[prop]{Proposition}
\aliascntresetthe{prop}

\theoremstyle{definition}

\newaliascnt{rem}{thm}
\newtheorem{rem}[rem]{Remark}
\aliascntresetthe{rem}

\newaliascnt{defn}{thm}
\newtheorem{defn}[defn]{Definition}
\aliascntresetthe{defn}

\newaliascnt{ex}{thm}
\newtheorem{ex}[ex]{Ex\-ample}
\aliascntresetthe{ex}

\newtheorem*{claim}{Claim}

\addto\extrasenglish{}

\numberwithin{equation}{section}

\def\bQ{\ensuremath{\mathbb{Q}}}
\def\bR{\ensuremath{\mathbb{R}}}
\def\bZ{\ensuremath{\mathbb{Z}}}
\def\bC{\ensuremath{\mathbb{C}}}

\def\cE{\ensuremath{\mathcal{E}}}
\def\cF{\ensuremath{\mathcal{F}}}
\def\cG{\ensuremath{\mathcal{G}}}
\def\cH{\ensuremath{\mathcal{H}}}
\def\cI{\ensuremath{\mathcal{I}}}
\def\cL{\ensuremath{\mathcal{L}}}
\def\cO{\ensuremath{\mathcal{O}}}
\def\cP{\ensuremath{\mathcal{P}}}
\def\cS{\ensuremath{\mathcal{S}}}
\def\cT{\ensuremath{\mathcal{T}}}

\def\Db{\mathop{\mathrm{D}^{\mathrm{b}}}\nolimits}

\DeclareMathOperator{\Pic}{Pic}

\DeclareMathOperator{\Ext}{Ext}
\DeclareMathOperator{\sExt}{\mathcal{E}\!\mathit{xt}}
\DeclareMathOperator{\Hom}{Hom}
\DeclareMathOperator{\sHom}{\mathcal{H}\!\mathit{om}}
\DeclareMathOperator{\sTor}{\mathcal{T}\!\!\mathit{or}}
\DeclareMathOperator{\NS}{NS}
\DeclareMathOperator{\rk}{rk}

\DeclareMathOperator{\Id}{Id}
\DeclareMathOperator{\im}{Im}
\DeclareMathOperator{\ch}{ch}
\DeclareMathOperator{\Coh}{Coh}

\def\blank{\underline{\hphantom{A}}}

\DeclareMathOperator{\chd}{chd}
\DeclareMathOperator{\ext}{ext}

\DeclareMathOperator{\re}{Re}
\DeclareMathOperator{\odisc}{\overline{\Delta}}
\def\wA{\ensuremath{\widehat{A}}}

\definecolor{applegreen}{rgb}{0.55, 0.71, 0.0}

\definecolor{bordeus}{rgb}{0.5, 0.0, 0.5}
\newcommand{\set}[1]{\left\{#1\right\}}

\title[Cohomological rank functions on abelian surfaces]{Cohomological rank functions on abelian surfaces are piecewise polynomial}

\author[M.~Lahoz]{Mart\'{\i} Lahoz}
\address{M. Lahoz \newline 1. Departament de Matem\`atiques i Inform\`atica,
Universitat de Barcelona, Gran Via de les Corts Catalanes, 585, 08007 Barcelona, Spain \newline 2. Centre de Recerca Matemàtica, Edifici C, Campus Bellaterra, 08193 Bellaterra, Spain }
\email{marti.lahoz@ub.edu}

\thanks{
M. Lahoz acknowledges financial support from the Spanish State Research Agency (PID2023-147642NB-I00) and the Govern de Catalunya (2025 SGR 00605).
}

\begin{document}

\begin{abstract}
We prove that the cohomological rank functions of Jiang and Pareschi on a polarized complex abelian surface are piecewise polynomial, with finitely many critical points, all of them rational numbers or quadratic irrationals; this answers their question in dimension two.
The key new result is that every object of the tilted heart $\Coh^\beta(A)$ admits a Bridgeland limit Harder--Narasimhan filtration at every irrational number $\beta$, which follows from the Bogomolov inequality and from a bound on the number of Harder--Narasimhan factors given by Mukai's lemma.
We then show that the critical points of the cohomological rank functions of an object $E$ are the points where the pieces of a chain of objects attached to $E$ are switched on, that the corner at each of them is the square root of the discriminant of the corresponding piece, and that their number is at most $\frac14e^2+e$, where $e=\dim\Ext^1(E,E)$.
As consequences, every vanishing threshold of these functions, such as the basepoint-freeness threshold, the jets-separation thresholds and the IT(0)-thresholds of coherent sheaves, is rational or a quadratic irrational, and at an irrational threshold the function vanishes to order exactly one.
The piecewise polynomiality has been proved independently by Polishchuk, by a different method.
\end{abstract}

% 14F08 Derived categories of sheaves, dg categories, and related constructions in algebraic geometry
% 14K05 Algebraic theory of abelian varieties
% 14J60 Vector bundles on surfaces and higher-dimensional varieties, and their moduli
% 14C20 Divisors, linear systems, invertible sheaves
% 18G80 Derived categories, triangulated categories

\maketitle

%\setcounter{tocdepth}{1}
%\tableofcontents
%\section{\texorpdfstring{Introduction}{Introduction}}\label{sec:intro}

%\subsection*{Main results}
Let $(A,L)$ be a polarized abelian surface over $\bC$, and let $L^2=2d$.
For an object $F\in\Db(A)$, an integer $k$ and a rational number $x=a/b$ with $b>0$, Jiang and Pareschi define
\[
h^k_{F,L}(x)=b^{-4}\,h^k\bigl(A,\mu_b^*F\otimes L^{ab}\otimes\alpha\bigr)\qquad\text{for general }\alpha\in\Pic^0(A),
\]
where $\mu_b$ is the multiplication by $b$ \cite{JiangPareschi:CohomologicalRankFunctions}.
Since $\mu_b^*L$ is algebraically equivalent to $L^{b^2}$, this gives a meaning to the generic cohomological ranks of $F$ twisted by the rational multiple $xL$ of the polarization.
These \emph{cohomological rank functions} extend to continuous functions on $\bR$, and in a left and in a right neighbourhood of every rational number they are given by polynomials \cite[Corollary~2.6 and Theorem~3.2]{JiangPareschi:CohomologicalRankFunctions}.
Functions of this kind first appeared in the work of Barja, Pardini and Stoppino, as the continuous rank functions attached to a line bundle on a variety with a morphism to an abelian variety \cite[Section~4]{BarjaPardiniStoppino:LinearSystems}; for a morphism to $A$ they are differences of cohomological rank functions of objects of $\Db(A)$ (\autoref{lem:BPS}).
Our main result says that these local expressions glue to finitely many polynomials.

\begin{thmIntr}\label{thm:principal}
Let $(A,L)$ be a polarized abelian surface over $\bC$, and let $E\in\Db(A)$ and $k\in\bZ$.
\begin{enumerate}[{\rm (a)}]
\item\label{thm:principal:a} The function $h^k_{E,L}$ is piecewise polynomial: there are real numbers $x_1<\dots<x_n$ such that $h^k_{E,L}$ is a polynomial of degree at most two with integer coefficients on each of the intervals
\[
(-\infty,x_1],\ [x_1,x_2],\ \dots,\ [x_n,+\infty).
\]
\item\label{thm:principal:b} Every critical point of $h^k_{E,L}$ is a rational number or a quadratic irrational, and $h^k_{E,L}$ is not differentiable at its irrational critical points.
\end{enumerate}
\end{thmIntr}

Jiang and Pareschi expected cohomological rank functions to be piecewise polynomial, and observed that this would follow from the absence of accumulation points of critical points \cite[Remark~2.8]{JiangPareschi:CohomologicalRankFunctions}; \autoref{thm:principal} confirms this for abelian surfaces.
An independent proof of \autoref{thm:principal}.\eqref{thm:principal:a}, which is valid in arbitrary characteristic, has been given by Polishchuk \cite[Corollary~4.6]{Polishchuk:BoundaryTStructures}; we explain the relation between the two approaches below.
The statement is optimal: irrational critical points occur, for instance for the line bundles $M$ such that $(L\cdot M)^2-L^2M^2$ is not a square \cite[Example~4.1]{JiangPareschi:CohomologicalRankFunctions} and for the ideal sheaf of a point on some abelian surfaces of Picard rank two \cite{Ito:Remarks,LiSongWang:Syzygies} (see Examples~\ref{ex:fibratsLinia} and~\ref{ex:puntCadena}), and rational critical points at which the function is of class $C^1$ occur as well \cite[Section~7]{LahozRojas:ChernDegree}.
Irrational critical points also occur on every polarized abelian surface with $\NS(A)=\bZ L$, for sheaves of rank two (\autoref{prop:rangU}).
The proof of \autoref{thm:principal} is given in \autoref{sec:ExprLocal}.

We prove \autoref{thm:principal} through the Chern degree functions $\chd^k_{F,L}$ of Lahoz and Rojas \cite{LahozRojas:ChernDegree}, which are defined by means of Harder--Narasimhan (HN) filtrations with respect to the weak stability conditions $\sigma_{0,\beta}$ on the boundary of the $(\alpha,\beta)$-plane of Bridgeland stability conditions, and which coincide with the cohomological rank functions on abelian surfaces \cite[Theorem~D]{LahozRojas:ChernDegree}.
For Chern degree functions, \cite[Remark~4.19]{LahozRojas:ChernDegree} reduces \autoref{thm:principal} to showing that every object has the same HN filtration with respect to all the stability conditions $\sigma_{\alpha,\beta}$ with $\alpha>0$ small, when $\beta$ is irrational.
This is called a \emph{Bridgeland limit HN filtration} at $\beta$ \cite[Definition~4.1]{LahozRojas:ChernDegree}, and its existence was known in all the examples but not in general.
Our second result establishes it.
We write $Z_{0,\beta}=-\ch_2^\beta+i\,L\cdot\ch_1^\beta$ for the limit of the central charges $Z_{\alpha,\beta}$ as $\alpha\to0$, and $\nu_{0,\beta}=\ch_2^\beta/L\cdot\ch_1^\beta$ for the corresponding tilt slope.

\begin{thmIntr}\label{thm:limit}
Let $(A,L)$ be a polarized abelian surface over $\bC$, let $\beta$ be an irrational number and $F\in\Coh^\beta(A)$.
\begin{enumerate}[{\rm (a)}]
\item\label{thm:limit:a} $F$ admits a Bridgeland limit HN filtration at $\beta$, with at most $\frac12\dim\Ext^1(F,F)$ factors.
\item\label{thm:limit:b} Its factors are semistable with respect to the stability function $Z_{0,\beta}$ on $\Coh^\beta(A)$, and their slopes $\nu_{0,\beta}$ are non-increasing; they are strictly decreasing if $\beta$ is not a quadratic irrational.
In particular, $Z_{0,\beta}$ has the HN property on $\Coh^\beta(A)$.
\item\label{thm:limit:c} At most one factor has $\nu_{0,\beta}=0$, and such a factor exists only if $\beta$ is a quadratic irrational.
Let $F^{+}\subset F^{\geq}\subset F$ be the steps of the filtration whose factors are those with $\nu_{0,\beta}>0$, resp.~$\nu_{0,\beta}\geq0$.
Then there is $\epsilon>0$ such that
\[
h^0_{F,L}(x)=\begin{cases}\ch_2^{-x}(F^{+}) & \text{for }x\in(-\beta-\epsilon,-\beta],\\ \ch_2^{-x}(F^{\geq}) & \text{for }x\in[-\beta,-\beta+\epsilon).\end{cases}
\]
\end{enumerate}
\end{thmIntr}

So the pair $\sigma_{0,\beta}=(\Coh^\beta(A),Z_{0,\beta})$, which is the natural candidate for a point on the boundary of the $(\alpha,\beta)$-plane, behaves like a stability condition for every irrational $\beta$, although it does not satisfy the support property (\autoref{rem:frontera}).
The hypothesis that $\beta$ is irrational is essential for our argument: for $\beta\in\bQ$ the function $Z_{0,\beta}$ vanishes on shifts of semihomogeneous bundles of slope $\beta$, the pair $\sigma_{0,\beta}$ is only a weak stability condition, and Bridgeland limit filtrations have to be replaced by the weak limit filtrations of \cite[Section~4]{LahozRojas:ChernDegree} (\autoref{rem:racionals}).
Parts \eqref{thm:limit:a} and \eqref{thm:limit:b} are proved in \autoref{sec:limit}, and part \eqref{thm:limit:c} in \autoref{sec:ExprLocal}.
The number of factors in \eqref{thm:limit:a} is controlled by a uniform bound, which is the reason why abelian surfaces are special: the HN factors $N_1,\dots,N_m$ of an object $F$ with respect to any $\sigma_{\alpha,\beta}$ satisfy $\sum_i\dim\Ext^1(N_i,N_i)\leq\dim\Ext^1(F,F)$ and $\dim\Ext^1(N_i,N_i)\geq2$ (\autoref{prop:longitud}).
% This is a standard consequence of Mukai's lemma, and it fails on K3 surfaces (\autoref{ex:optim}).

\subsection*{The critical points}
The proof of \autoref{thm:principal} uses compactness, and says nothing about the number of critical points.
Our next result shows that this number is controlled by a chain of objects attached to $F$, whose length is bounded by Mukai's lemma.
For a class $u$ we call $\chi_u(x)=\ch_2^{-x}(u)=s+\ell x+drx^2$ its \emph{Hilbert polynomial}, where $(r,\ell,s)=(\ch_0(u),L\cdot\ch_1(u),\ch_2(u))$, since it equals $\chi(u\otimes L^x)$ for $x\in\bZ$ by Riemann--Roch, and its discriminant is $\odisc(u)=\ell^2-4drs$.
The \emph{corner} of a piecewise polynomial function at a point is the difference between its right and left derivatives there.

\begin{thmIntr}\label{thm:cadena}
Let $(A,L)$ be a polarized abelian surface over $\bC$, let $F\in\Db(A)$, and let $J\subset\bR$ be an open interval such that $F\in\Coh^{-x}(A)$ for every $x\in J$.
Let $c_1<\dots<c_n$ be the critical points of $h^0_{F,L}$ in $J$, and put $c_0=\inf J$ and $c_{n+1}=\sup J$.
\begin{enumerate}[{\rm (a)}]
\item\label{thm:cadena:a} The critical points of $h^1_{F,L}$ in $J$ are also $c_1,\dots,c_n$, and $n\leq\frac12\dim\Ext^1(F,F)$.
\item\label{thm:cadena:b} There are objects $G_0,\dots,G_n\in\Db(A)$ and morphisms
\[
G_0\longrightarrow G_1\longrightarrow\cdots\longrightarrow G_n\longrightarrow G_{n+1}=F
\]
such that $h^0_{F,L}(x)=\chi_{G_j}(x)$ for $x\in J\cap[c_j,c_{j+1}]$ and $0\leq j\leq n$.
If $C_j$ denotes the cone of $G_{j-1}\to G_j$, then $v_L(C_j)\neq0$ for $1\leq j\leq n$, and
\[
\dim\Ext^1(G_0,G_0)+\sum_{j=1}^{n+1}\dim\Ext^1(C_j,C_j)\leq\dim\Ext^1(F,F).
\]
\item\label{thm:cadena:c} For $1\leq j\leq n$, the critical point $c_j$ is a root of the Hilbert polynomial of $C_j$, and the corner of $h^0_{F,L}$ at $c_j$ is $\sqrt{\odisc(C_j)}$.
In particular $h^0_{F,L}$ is differentiable at $c_j$ if and only if $\odisc(C_j)=0$, and then $c_j$ is rational.
\end{enumerate}
\end{thmIntr}

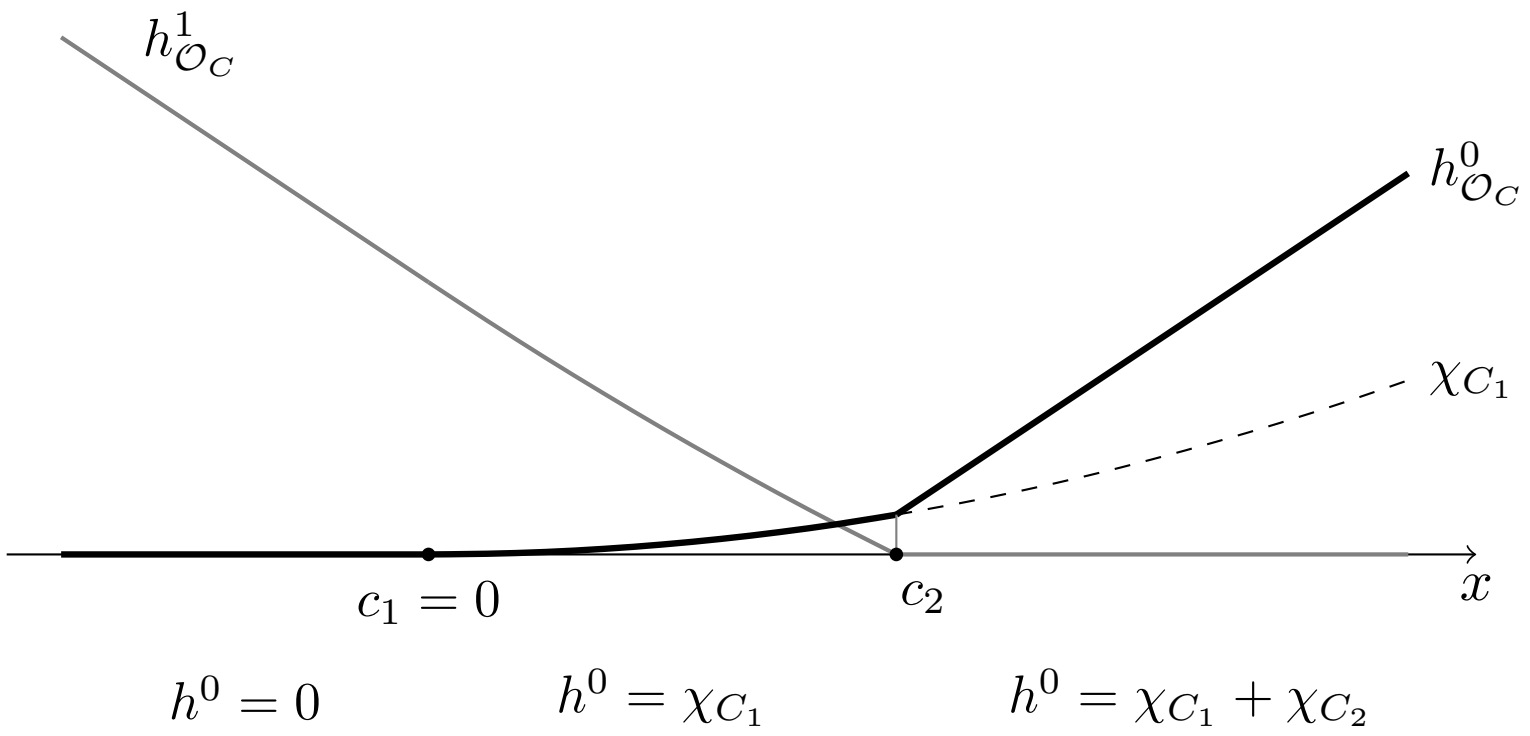
\begin{figure}[ht]
\centering
\begin{tikzpicture}[scale=0.9]
\draw[->] (-0.4,0)--(10.4,0) node[below]{$x$};
\draw[gray,thick] (0.000,3.800)--(2.700,2.000);
\draw[gray,thick] plot[smooth] coordinates {(2.700,2.000) (3.130,1.718) (3.559,1.445) (3.989,1.182) (4.419,0.927) (4.849,0.682) (5.278,0.445) (5.708,0.218) (6.138,0.000)};
\draw[gray,thick] (6.138,0)--(9.9,0);
\draw[dashed] plot[smooth] coordinates {(6.138,0.292) (6.608,0.377) (7.078,0.473) (7.549,0.580) (8.019,0.699) (8.489,0.828) (8.959,0.967) (9.430,1.118) (9.900,1.280)};
\draw[very thick] (0,0)--(2.700,0);
\draw[very thick] plot[smooth] coordinates {(2.700,0.000) (3.130,0.005) (3.559,0.018) (3.989,0.041) (4.419,0.073) (4.849,0.114) (5.278,0.164) (5.708,0.223) (6.138,0.292)};
\draw[very thick] (6.138,0.292)--(9.900,2.800);
\draw[thin,gray] (6.138,0)--(6.138,0.292);
\fill (2.700,0) circle (0.05);
\fill (6.138,0) circle (0.05);
\node[below] at (2.700,-0.05) {\small $c_1=0$};
\node[below] at (6.338,-0.05) {\small $c_2$};
\node at (1.35,-1.05) {\small $h^0=0$};
\node at (4.42,-1.05) {\small $h^0=\chi_{C_1}$};
\node at (8.3,-1.05) {\small $h^0=\chi_{C_1}+\chi_{C_2}$};
\node[right] at (9.9,2.800) {\small $h^0_{\cO_C}$};
\node[right] at (9.9,1.280) {\small $\chi_{C_1}$};
\node[right] at (0.45,3.75) {\small $h^1_{\cO_C}$};
\end{tikzpicture}
\caption{\small The functions $h^0_{\cO_C}$ and $h^1_{\cO_C}$ for the curve $C=(\set0\times E)\cup\Delta$ on $A=E\times E$, polarized by $L=E\times\set0+\set0\times E$, so that $d=1$, $L\cdot C=3$ and $C^2=2$ (\autoref{ex:corbes}).
The chain of \autoref{thm:cadena}, on $J=\bR$, is $0\to\cO_A\to\cO_C$ and has two pieces.
The piece $C_1=\cO_A$ is switched on at $c_1=0$, the double root of $\chi_{C_1}=x^2$, which is a critical point of class $C^1$.
The piece $C_2=\cO_A(-C)[1]$ is switched on at the irrational point $c_2=\frac{3-\sqrt5}2$, a root of $\chi_{C_2}=-(x^2-3x+1)$, with corner $\sqrt5=\sqrt{\odisc(C_2)}$.
%Since $\frac12\dim\Ext^1(\cO_C,\cO_C)=2$, the bound of \autoref{thm:cadena}.\eqref{thm:cadena:a} is attained.
}
\label{fig:cadena}
\end{figure}

So on $J$ we have $h^0_{F,L}=\chi_{G_0}+\sum_{c_j\leq x}\chi_{C_j}$: each piece $C_j$ of the chain is switched on at a root of its Hilbert polynomial, with a corner which is the square root of its discriminant.
\autoref{fig:cadena} shows these functions for a curve with two pieces, one switched on at a point of class $C^1$ and one at an irrational corner.
The object $G_j$ is the positive part of the limit HN filtration of $F$ at an irrational point of $(c_j,c_{j+1})$; roughly speaking, it is the part of $F$ which carries the generic sections of the twists of $F$ by $xL$ for $x\in(c_j,c_{j+1})$, and $n$ counts how many times this part changes when the twist grows.
The new point is that the positive parts at different twists are related by morphisms, which is not visible from stability: it comes from the fact that the vanishing of higher cohomology is preserved by ample twists (\autoref{lem:propagacio}).
The sign of the corners at rational points comes from the Fourier--Mukai transform (\autoref{prop:salts}): every corner of every cohomological rank function on an abelian surface is non-negative, and $h^0_{F,L}$ is convex on $J$ when $F$ is a sheaf (\autoref{cor:convex}).
The bound of \eqref{thm:cadena:a} is attained by line bundles which are not proportional to $L$ and by the ideal sheaf of a point whenever it has an actual wall, in particular whenever $d$ is not a square (Examples~\ref{ex:semirigids} and~\ref{ex:puntCadena}, \autoref{prop:puntBase}).
The hypothesis that $F$ stays in the heart is needed: at the end points of $J$ other critical points appear, such as $x=0$ for $h^1_{\cI_p,L}$.
They are finitely many, and they are taken into account in the following consequence, which bounds the number of critical points in terms of $\dim\Ext^1$ alone.

\begin{corIntr}\label{cor:nombre}
Let $(A,L)$ be a polarized abelian surface over $\bC$, let $E\in\Db(A)$ and $e=\dim\Ext^1(E,E)$.
Then the functions $h^k_{E,L}$, $k\in\bZ$, have altogether at most $\frac14e^2+e$ critical points.
If $E$ is a torsion sheaf there are at most $\frac e2$, and if $E$ is a $\mu_L$-semistable torsion-free sheaf there are at most $e+1$.
\end{corIntr}

While the number of critical points is bounded, their distance is not bounded below in terms of the usual invariants.
The distance between two critical points is a root of a quadratic equation whose coefficients are the ranks of the two corresponding pieces, the sizes of the two corners, and the Euler pairing of the two pieces (\autoref{prop:distancia}).
For the ideal sheaf of a point on an abelian surface with $\NS(A)=\bZ L$ and $d$ not a square, $h^0_{\cI_p,L}$ has exactly two critical points, both of class $C^1$, at distance $1/(dn_0)$, where $(m_0,n_0)$ is the minimal positive solution of $m^2-4dn^2=1$ (\cite{Rojas:BasepointFreeness,Ito:Remarks}, see also \autoref{ex:distanciaPunt}).
The proofs of \autoref{thm:cadena} and \autoref{cor:nombre}, the distance formula and the computation of the chains of line bundles and curves are in \autoref{sec:nombre}; the chain of the ideal sheaf of a point is computed in \autoref{subsec:puntBase}.

\subsection*{Applications}
Cohomological rank functions were introduced in order to study linear systems on abelian varieties, and they have been used to study global generation and syzygies \cite{JiangPareschi:CohomologicalRankFunctions,Caucci:BasepointFreeness,Ito:MRegularity,Rojas:BasepointFreeness}, jets and Seshadri constants \cite{Alvarado:JetsSeparation,AlvaradoPareschi:Semihomogeneous}, and Clifford--Severi inequalities \cite{BarjaPardiniStoppino:LinearSystems,Jiang:SeveriType}.
These applications use the continuity of the functions, their one-sided derivatives at rational points, and explicit formulas in examples; \autoref{thm:principal} adds a global finiteness statement, and \autoref{thm:limit} identifies the objects responsible for the critical points.
We describe four consequences; the proofs are in \autoref{sec:consequencies}.

\emph{Thresholds.}
Let $F$ be a coherent sheaf on $A$ and $x=a/b\in\bQ$ with $b>0$.
Following \cite{JiangPareschi:CohomologicalRankFunctions}, the $\bQ$-twisted sheaf $F\langle xL\rangle$ is \emph{IT(0)} if $H^i(A,\mu_b^*F\otimes L^{ab}\otimes\alpha)=0$ for all $i>0$ and all $\alpha\in\Pic^0(A)$, and its \emph{IT(0)-threshold} is
\[
\tau_L(F)=\inf\set{x\in\bQ\mid F\langle xL\rangle\text{ is IT(0)}}\in\bR\cup\set{-\infty}.
\]
For a closed subscheme $Z\subset A$ we write $\epsilon(Z,L)=\tau_L(\cI_Z)$.
For a point $p\in A$, the number $\epsilon_1(L)=\epsilon(\set p,L)$ is the \emph{basepoint-freeness threshold} of Jiang and Pareschi \cite[Section~8]{JiangPareschi:CohomologicalRankFunctions};
we have $\epsilon_1(L)\leq1$, with equality if and only if $|L|$ has base points, and $\epsilon_1(L)<\frac1{k+2}$ implies property $(N_k)$ \cite{Caucci:BasepointFreeness}.
The thresholds $\epsilon(o^{(k)},L)$ of the infinitesimal neighbourhoods of a point are the jets-separation thresholds of \cite{Alvarado:JetsSeparation}, which compute Seshadri constants.
All these numbers are defined as infima of sets of rational numbers, and a priori they could be arbitrary real numbers.

\begin{corIntr}\label{cor:llindars}
Let $(A,L)$ be a polarized abelian surface over $\bC$, let $E\in\Db(A)$ and $I\subset\bZ$.
Then every boundary point of the set $\set{x\in\bR\mid h^i_{E,L}(x)=0\text{ for all }i\in I}$ is a rational number or a quadratic irrational.
In particular, so are the basepoint-freeness threshold $\epsilon_1(L)$, and the thresholds $\tau_L(F)$ and $\epsilon(Z,L)$ of every coherent sheaf $F$ and every closed subscheme $Z\subset A$, when they are finite.
\end{corIntr}

Indeed, a threshold is a point where a non-negative piecewise polynomial function starts or stops vanishing (\autoref{subsec:llindars}).
For $\epsilon_1(L)$ this also follows from the wall computation of Li, Song and Wang \cite[Propositions~4.3 and~4.4]{LiSongWang:Syzygies}, and both rational and quadratic irrational values occur \cite{Ito:Remarks,LiSongWang:Syzygies}.

At an irrational threshold the stability analysis behind \autoref{thm:limit} gives more than algebraicity: it identifies the order of vanishing, and the object responsible for the threshold.

\begin{thmIntr}\label{thm:irracionals}
Let $(A,L)$ be a polarized abelian surface over $\bC$, and let $F$ be a coherent sheaf on $A$ whose IT(0)-threshold $x_0=\tau_L(F)$ is irrational.
Then $x_0$ is a quadratic irrational, and $h^1_{F,L}$ vanishes to order exactly one at $x_0$: the limit of $h^1_{F,L}(x)/(x_0-x)$ as $x\to x_0^-$ exists and is positive.
\end{thmIntr}

%No assumption on $F$ is needed, because
IT(0) sheaves are continuously globally generated, which forces $F\in\Coh^{-x}(A)$ for $x$ close to an irrational threshold (\autoref{subsec:llindars}).
For $x_0\in\bQ$, the $\bQ$-twisted sheaf $F\langle x_0L\rangle$ is GV, resp.~M-regular, if and only if $h^i_{F,L}(x_0-t)=O(t^i)$, resp.~$O(t^{i+1})$, for $t>0$ small and $i\geq1$ \cite[(4.2)]{Ito:MRegularity}, \cite[Proposition~5.3]{JiangPareschi:CohomologicalRankFunctions}; so, roughly speaking, at an irrational threshold the ``real twist'' $F\langle x_0L\rangle$ is always GV and never M-regular.
The limit in \autoref{thm:irracionals} is $L\cdot\ch_1^{-x_0}(N)$, where $N$ is a quotient of $F$ in the tilted heart which is semistable near the boundary point $(0,-x_0)$ and whose central charge $Z_{0,-x_0}(N)$ is purely imaginary; \autoref{thm:irracionalsPrecis} is the general statement, for $h^0$ and $h^1$ of every object of the tilted heart.

\emph{The basepoint-freeness threshold.}
We have $\epsilon_1(L)\geq1/\sqrt d$, and \emph{the inequality is strict when $d$ is not a square}: if $(m_0,n_0)$ is the minimal positive solution of Pell's equation $m^2-4dn^2=1$, then
\[
\epsilon_1(L)\ \geq\ \frac{2n_0}{m_0-1}\ >\ \frac1{\sqrt d}\qquad\text{and}\qquad h^0_{\cI_p,L}(x)>0\ \text{ for every }x>\frac{2n_0}{m_0+1}
\]
(\autoref{prop:puntBase}).
Both inequalities are sharp, since the numbers $\frac{2n_0}{m_0\pm1}$ are the two critical points of $h^0_{\cI_p,L}$ when $\NS(A)=\bZ L$ \cite{Rojas:BasepointFreeness,Ito:Remarks}.
So, whenever $d$ is not a square, $h^0_{\cI_p,L}$ has exactly two critical points in $(0,\infty)$, the sheaf $\cI_p$ is unstable near the boundary point $-1/\sqrt d$, and the two thresholds $\beta^0\leq\beta^1$ of Alvarado and Pareschi do not coincide (\autoref{cor:AP}).
The lower bound for $\epsilon_1(L)$ is not new: for polarizations of type $(1,d)$ it follows from \cite[Theorem~D]{AlvaradoPareschi:Semihomogeneous} and \cite[Lemma~2.2]{Ito:Remarks}, as in the proof of \cite[Proposition~3.1]{Ito:Remarks}.
Our proof uses simple semihomogeneous bundles as test objects, an idea of Pareschi and of Alvarado and Pareschi \cite{Pareschi:TorsionPoints}, \cite[Propositions~2.2 and~3.3]{AlvaradoPareschi:Semihomogeneous}; what we add is that stability gives the relevant vanishing for \emph{every} twist of the test bundle by $\Pic^0(A)$, and not only for a general one (\autoref{lem:fibratsProva}).
The same lemma gives $\epsilon(Z,L)>\sqrt{k/d}$ for every finite subscheme $Z$ of length $k$ with $dk$ not a square (\autoref{rem:subesquemes}), and shows that the formula of Li, Song and Wang for $\epsilon_1(L)$ in terms of the first wall is a maximum over all classes (\autoref{rem:LSW}); and when $\epsilon_1(L)$ is irrational, the object $N$ of \autoref{thm:irracionals} is a quotient of $\cI_p$ of negative rank (\autoref{cor:punt}).

\emph{Irrational critical points in Picard rank one.}
All the critical points which had been computed on abelian surfaces with $\NS(A)=\bZ L$ are rational; nevertheless, irrational critical points and irrational thresholds exist on every polarized abelian surface of Picard rank one.
If $\NS(A)=\bZ L$ and $E$ is a very general stable sheaf of rank two with $c_1(E)=L$ and $\ch_2(E)=-2$, then
\[
h^0_{E,L}(x)=\max\set{0,\,2dx^2+2dx-2}\quad\text{for }x\geq-\tfrac12,\qquad\text{and}\qquad\tau_L(E)=\frac{-d+\sqrt{d(d+4)}}{2d},
\]
which is $\frac{\sqrt5-1}2$ for a principal polarization (\autoref{ex:rangU}).
More generally, let $u$ be a primitive class of positive rank with $\langle u,u\rangle>0$ whose Mukai pairing with every isotropic class is different from $\pm1$.
Then, at every twist, the very general stable sheaf of class $u$ has at most one non-zero cohomological rank, as a non-degenerate line bundle does, and its critical points are the roots of $\chi_u$ (\autoref{prop:rangU}).
The proof combines the fact that simple semihomogeneous bundles compute cohomological rank functions at rational points (\autoref{lem:semihomogenis}) with a theorem of Yoshioka on the Fourier--Mukai transforms of general stable sheaves \cite[Theorem~3.1]{Yoshioka:FourierMukai}.
The condition on $u$ cannot be dropped, by \autoref{lem:fibratsProva} (\autoref{rem:rangU}); this is what happens for the ideal sheaves of points, whose critical points are rational in Picard rank one.

\emph{Continuous rank functions.}
Finally, let $X$ be a complex projective variety and $a\colon X\to A$ a morphism.
Barja, Pardini and Stoppino attach to a line bundle on $X$ and to a closed subscheme $T\subset X$ a \emph{continuous rank function} $\phi_T$, which measures the generic rank of the restriction to $T$ of the global sections of the twists by $a^*L^x$, $x\in\bQ$, on the étale covers $X\times_{A,\mu_b}A$.
They prove that it is continuous, non-decreasing and differentiable outside a countable set, they use its derivative to prove Clifford--Severi inequalities \cite[Theorems~4.2 and~6.7]{BarjaPardiniStoppino:LinearSystems}, and they ask whether it is piecewise polynomial, as it is in all the known examples \cite[Remark~4.4 and Question~7.7]{BarjaPardiniStoppino:LinearSystems}.
When the abelian variety is a surface the answer is positive: by flat base change, $\phi_T$ is a difference of cohomological rank functions of objects of $\Db(A)$ (\autoref{lem:BPS}), so it is piecewise polynomial, its break points are rational or quadratic irrationals, and their number is bounded by \autoref{cor:nombre} (\autoref{cor:rangContinu}).
In particular, the arguments in which an inequality between left derivatives at rational points is integrated reduce to finitely many polynomials (\autoref{subsec:rangContinu}).

\subsection*{Prior work}
For $T=X$, the continuous rank functions of Barja, Pardini and Stoppino are moreover convex \cite[Theorem~4.2]{BarjaPardiniStoppino:LinearSystems}, and their relation with cohomological rank functions is used in \cite{Jiang:SeveriType}.
For cohomological rank functions on abelian varieties of any dimension, Jiang and Pareschi prove the existence of the polynomial expressions on both sides of every rational number \cite[Corollary~2.6]{JiangPareschi:CohomologicalRankFunctions} and the continuity \cite[Theorem~3.2]{JiangPareschi:CohomologicalRankFunctions}, using the Fourier--Mukai transform.
For Chern degree functions on an arbitrary polarized surface, the same two statements are \cite[Theorem~A]{LahozRojas:ChernDegree}, and the equality $\chd^k_{F,L}=h^k_{F,L}$ on abelian surfaces is \cite[Theorem~D]{LahozRojas:ChernDegree}.
The existence of Bridgeland limit HN filtrations at rational numbers, for objects without HN factors of slope zero, is \cite[Theorem~B]{LahozRojas:ChernDegree}; at irrational numbers, \cite[Remark~4.19]{LahozRojas:ChernDegree} explains why it would imply a local polynomial expression, and states that it holds in all the known examples.
For regular surfaces, such as K3 surfaces, the Chern degree functions are piecewise polynomial for a different reason, explained in the introduction of \cite{LahozRojas:ChernDegree}.
Explicit computations on abelian surfaces, with finitely many critical points, can be found in \cite[Section~7]{LahozRojas:ChernDegree}, \cite{Rojas:BasepointFreeness} and \cite{Ito:Remarks}.
What is new in the first part of the paper is \autoref{thm:limit} at every irrational number; \autoref{thm:principal} follows from it, and \autoref{thm:principal}.\eqref{thm:principal:a} has been proved independently in \cite{Polishchuk:BoundaryTStructures}.
\autoref{prop:longitud} is a standard consequence of \cite[Corollary~2.8]{Mukai:ModuliBundlesK3}; the same two inequalities are used, for a similar purpose, in \cite[Section~4.2]{Polishchuk:BoundaryTStructures}.

Jiang and Pareschi show that at a rational critical point at which $h^i_F$ is of class $C^k$ and not $C^{k+1}$ the jump locus has codimension at most $k+1$ \cite[Proposition~4.4]{JiangPareschi:CohomologicalRankFunctions}; \autoref{prop:salts} is a converse for $k=0$ on surfaces, with a formula for the corner.

The basepoint-freeness threshold was computed by Rojas for $(1,d)$-polarized abelian surfaces with $L\cdot D$ divisible by $2d$ for every divisor $D$, a condition which holds in Picard rank one: it is $1/\sqrt d$ if $d$ is a square, and one of two explicit rational numbers given by solutions of Pell's equation otherwise \cite[Theorem~A]{Rojas:BasepointFreeness}; Ito showed that over $\bC$ it is the first of them \cite[Theorem~1.3]{Ito:Remarks}.
Li, Song and Wang remove the assumption on $\NS(A)$: they describe the stable factors of $\cI_p$ along its actual walls in terms of semihomogeneous bundles, and compute $\epsilon_1(L)$ from the first actual wall on every polarized complex abelian surface, or show that $\epsilon_1(L)=1/\sqrt d$ if there is no actual wall in the region $\beta<0$ \cite[Propositions~4.3 and~4.4]{LiSongWang:Syzygies}.
\autoref{prop:puntBase} shows that the latter only happens when $d$ is a square, which is the case of their example \cite[Example~8.2]{LiSongWang:Syzygies}.
Irrational values of $\epsilon_1(L)$ were found independently by Ito \cite[Corollary~1.4]{Ito:Remarks} and by Li, Song and Wang \cite[Example~8.1]{LiSongWang:Syzygies}.
\autoref{thm:irracionals} does not identify any wall, and applies to all thresholds at once.

The irrational critical points and thresholds in Picard rank one of \autoref{prop:rangU} seem to be new; their existence is a consequence of Yoshioka's study of the Fourier--Mukai transform of a general stable sheaf \cite{Yoshioka:FourierMukai}.

\subsection*{Relation with the work of Polishchuk}
While this paper was being finished, Polishchuk posted the preprint \cite{Polishchuk:BoundaryTStructures}, whose Corollary~4.6 proves \autoref{thm:principal}.\eqref{thm:principal:a} independently, over an algebraically closed field of arbitrary characteristic.
The two approaches are different.
For every class $B\in\NS(A)_\bR$, Polishchuk considers the subcategory of $\Db(A)$ generated, under extensions, positive shifts and direct summands, by the simple semihomogeneous bundles of slope $D\in\NS(A)_\bQ$ with $D-B$ ample, and he proves that it is the aisle of a bounded t-structure \cite[Proposition~4.4]{Polishchuk:BoundaryTStructures}.
Its heart is the tilt of the heart of a Bridgeland stability condition at a torsion pair, which exists by a general criterion: on an abelian surface, every full subcategory of such a heart which is closed under quotients and extensions is a torsion class \cite[Proposition~4.2]{Polishchuk:BoundaryTStructures}.
If $E^k$ denotes the $k$-th cohomology object of $E$ with respect to the heart attached to $B=bL$, for a real number $b$, then $h^k_{E,L}(-y)=\ch_2^{y}(E^k)$ for $y$ in a right neighbourhood of $b$ \cite[Proposition~3.5]{Polishchuk:BoundaryTStructures}; this is the local polynomial expression, and the proof ends by compactness, as ours does.
The key input is the same in both proofs, namely Mukai's lemma and the absence of rigid objects: compare \autoref{prop:longitud} with \cite[Lemma~4.1 and Proposition~4.2]{Polishchuk:BoundaryTStructures}.
What the two arguments extract from it is different: \cite{Polishchuk:BoundaryTStructures} obtains one torsion pair, for every class in $\NS(A)_\bR$ and in every characteristic, while \autoref{thm:limit} gives the whole HN filtration of $Z_{0,\beta}$ on $\Coh^\beta(A)$, as the limit of the HN filtrations of tilt stability, for the classes $\beta L$ with $\beta$ irrational, in characteristic zero.
Polishchuk then shows that the mass functions of these t-structures lie in the Thurston compactification of the space of stability conditions, where the sum of the Chern degree functions of an object appears as a mass function on the boundary \cite[Theorem~5.1 and Lemma~5.5]{Polishchuk:BoundaryTStructures}, and he describes this compactification in Picard rank one \cite[Theorem~5.12]{Polishchuk:BoundaryTStructures}.
The results of the present paper on the critical points (\autoref{thm:cadena}, \autoref{cor:nombre} and \autoref{thm:irracionals}) and the applications of \autoref{sec:consequencies} do not appear there.

\subsection*{Strategy of the proof}
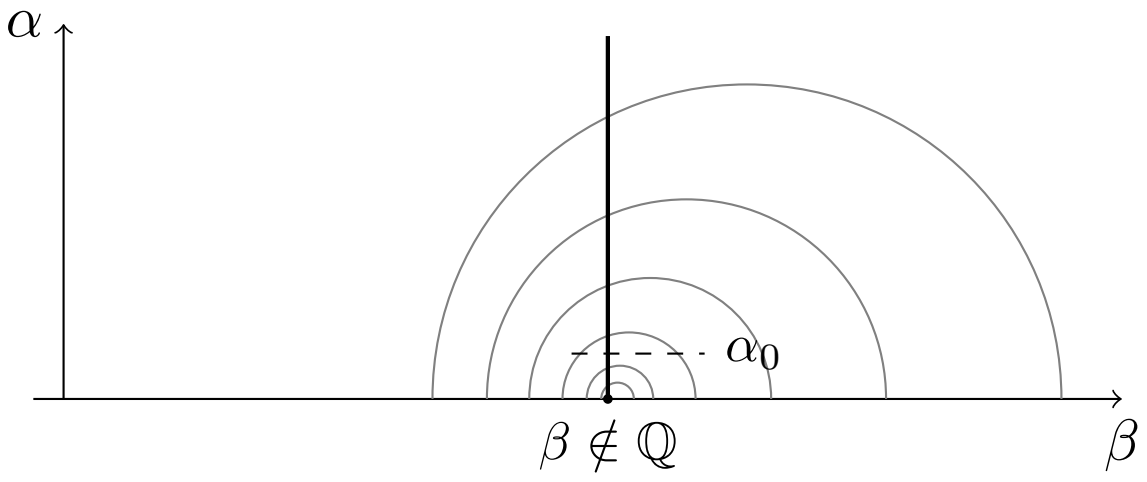
\begin{figure}[ht]
\centering
\begin{tikzpicture}[scale=4.]
\draw[->] (-0.75,0)--(1.05,0) node[below]{$\beta$};
\draw[->] (-0.7,0)--(-0.7,0.62) node[left]{$\alpha$};
\draw[gray] (0.95,0) arc (0:180:0.52);
\draw[gray] (0.66,0) arc (0:180:0.33);
\draw[gray] (0.47,0) arc (0:180:0.2);
\draw[gray] (0.345,0) arc (0:180:0.11);
\draw[gray] (0.275,0) arc (0:180:0.055);
\draw[gray] (0.243,0) arc (0:180:0.027);
\draw[thick] (0.2,0)--(0.2,0.6);
\draw[dashed] (0.14,0.075)--(0.36,0.075) node[right]{\small $\alpha_0$};
\fill (0.2,0) circle (0.008);
\node[below] at (0.2,0) {\small $\beta\notin\bQ$};
\end{tikzpicture}
\caption{\small %The vertical ray over an irrational number $\beta$, and some numerical walls.
\autoref{thm:limit} says that the HN filtration of a given object is constant on the ray for $\alpha<\alpha_0$.}\label{fig:raig}
\end{figure}

Let $F\in\Coh^\beta(A)$ with $\beta$ irrational.
The picture to keep in mind is the vertical ray over $\beta$ in the $(\alpha,\beta)$-plane (\autoref{fig:raig}): as $\alpha\to0$ it crosses the numerical walls of more and more classes, and we have to show that the HN filtration of $F$ changes only finitely many times.
The usual tool to produce HN filtrations for a new central charge, the chain conditions of \cite[Proposition~2.4]{Bridgeland:Stability}, is not available for $Z_{0,\beta}$, because its imaginary part $L\cdot\ch_1^\beta$ takes a dense set of values on $\Coh^\beta(A)$.

We argue instead with the first HN factor of $F$ at $\sigma_{\alpha,\beta}$.
If its tilt slope stays away from zero as $\alpha\to0$, the Bogomolov inequality bounds its rank, hence its class, and the factor stabilizes (\autoref{lem:primerFactor}).
Iterating, the HN filtration for small $\alpha$ begins with a chain of stabilized steps whose factors have positive limit slope, and ends with a similar chain of quotients with negative limit slope.
Every term of these chains is a step of an honest HN filtration, so \autoref{prop:longitud} bounds their length; without this bound the chains could a priori be infinite, built from semistable objects whose slopes approximate $\beta$.
What is left in the middle is a subquotient $N$ with $\ch_2^\beta(N)=0$ all of whose subobjects have $\ch_2^\beta\leq0$.
If $\beta$ is not quadratic, no nonzero class has $\ch_2^\beta=0$, so $N=0$.
If $\beta$ is quadratic, the classes with $\ch_2^\beta=0$ form a lattice of rank one, and a finiteness argument shows that $N$ is semistable for $\alpha$ small (\autoref{lem:pendentZero}).
Finally, we turn the limit filtration into the polynomial expressions of \autoref{thm:limit}.\eqref{thm:limit:c}.
By the structure of numerical walls, a limit factor is semistable on the side of $\beta$ swept by its walls through the vertical ray, and on the other side its HN factors have the same limit slope $\nu_{0,\beta}$ (\autoref{prop:costats} and \autoref{fig:costats}); in both cases the sign of the slope, which is all that matters for $h^0$, is preserved.
This gives a complete proof of the statement sketched in \cite[Remark~4.19]{LahozRojas:ChernDegree}, and a compactness argument gives \autoref{thm:principal}.

For \autoref{thm:cadena}, the positive parts of $F$ at irrational points separated by critical points are related by morphisms (\autoref{lem:propagacio}); their cones are the pieces of the chain, and Mukai's lemma bounds their number as it bounds the length of HN filtrations.
The consequences are short.
Geometrically, an irrational threshold is the point where the hyperbola $\nu_{\alpha,\beta}(N)=0$ of the factor $N$ of slope zero of the limit filtration meets the boundary $\alpha=0$.

\subsection*{Plan of the paper}
After recalling tilt stability, Chern degree functions and the structure of numerical walls in \autoref{sec:preliminars}, we prove the bound on the length of HN filtrations in \autoref{sec:Mukai}.
The stabilization of the first and last HN factors is the content of \autoref{sec:factors}, and \autoref{sec:limit} deduces the existence of limit filtrations.
In \autoref{sec:ExprLocal} we study the HN filtrations of the limit factors on both sides of an irrational point, obtain the local polynomial expressions, and prove \autoref{thm:principal}.
\autoref{sec:nombre} contains the proofs of \autoref{thm:cadena} and \autoref{cor:nombre}, the examples, and the distance between critical points.
Finally, \autoref{sec:consequencies} deals with vanishing thresholds, semihomogeneous test bundles, the basepoint-freeness threshold, irrational critical points in Picard rank one, and continuous rank functions.

\subsection*{Conventions}
We work over $\bC$.
The complex numbers are not essential for the main results.
The arguments of Sections~\ref{sec:preliminars}--\ref{sec:nombre} and of Sections~\ref{subsec:llindars}--\ref{subsec:puntBase} only use tilt stability and Chern degree functions on a polarized abelian surface \cite{LahozRojas:ChernDegree}, Serre duality, the Fourier--Mukai transform, the properties of semihomogeneous bundles \cite{Mukai:SemiHomogeneous} and the results of \cite{JiangPareschi:CohomologicalRankFunctions}, which are available over every algebraically closed field of characteristic zero; so \autoref{thm:principal}, \autoref{thm:limit}, \autoref{thm:cadena}, \autoref{cor:nombre}, \autoref{cor:llindars}, \autoref{thm:irracionals} and \autoref{prop:puntBase} hold over such a field.
The field $\bC$ is used in \autoref{subsec:rangU}, through \cite{Yoshioka:FourierMukai} and in order to speak of very general sheaves, in \autoref{subsec:rangContinu}, where we follow \cite{BarjaPardiniStoppino:LinearSystems}, and in the statements that we quote from \cite{Ito:Remarks} and \cite{LiSongWang:Syzygies}.
For $E\in\Db(A)$ we write $\cH^j(E)$ for its cohomology sheaves and $\cH^j_\beta(E)$ for its cohomology objects with respect to the heart $\Coh^\beta(A)$, and we keep $H^i(A,-)$ for sheaf cohomology.
For objects $E,F$ of a triangulated category we write $\hom(E,F)$ and $\ext^i(E,F)$ for the dimensions of $\Hom(E,F)$ and of $\Hom(E,F[i])$.
Subobjects and quotients of an object of $\Coh^\beta(A)$ are always taken in the abelian category $\Coh^\beta(A)$.
For an object $E \in\Db(A)$, we write $E^\vee = R\!\sHom(E,\cO_A)$.
A \emph{critical point} of a function is a point where it is not of class $C^\infty$.
When the polarization is fixed, we write $h^k_F=h^k_{F,L}$.

\subsection*{Acknowledgements.}
I am grateful to Zhi Jiang, who motivated me to study whether cohomological rank functions are piecewise polynomial, for very stimulating conversations.
I also thank Andrés Rojas, from whom I have learnt a lot through many discussions on these topics.

\subsection*{Use of AI tools}
The author used Claude (Anthropic), an AI system, for cleaning up, catching small errors and producing the figures in \texttt{tikz}.

\section{Preliminaries on tilt stability and Chern degree functions}\label{sec:preliminars}

In this section we fix the notation and recall the results of \cite{LahozRojas:ChernDegree} that we use, together with the properties of Mukai's semihomogeneous bundles which appear in the rest of the paper (\autoref{subsec:semihomogenis}).
Throughout, $(A,L)$ is a polarized abelian surface over $\bC$ and $L^2=2d$.

\subsection{Tilt stability}\label{subsec:tilt}
For $E\in\Db(A)$ we consider the class
\[
v_L(E)=\bigl(\ch_0(E),\,L\cdot\ch_1(E),\,\ch_2(E)\bigr)=(r,\ell,s)\in\bZ^3 .
\]
Given $\beta\in\bR$, we write $\ch^\beta=e^{-\beta L}\cdot\ch$ for the twisted Chern character, and we use the following \emph{twisted coordinates} of a class $u=(r,\ell,s)$:
\begin{equation}\label{eqn:coordenades}
x_\beta(u)=\frac{\ell}{2d}-\beta r=\frac{L\cdot\ch_1^\beta(u)}{2d},\qquad \ch_2^\beta(u)=s-\beta\ell+d\beta^2r .
\end{equation}
Let $\mu_L=L\cdot\ch_1/(L^2\ch_0)$ be the slope of a coherent sheaf.
The subcategories $\cT_\beta$ (resp.~$\cF_\beta$) of sheaves whose HN factors with respect to $\mu_L$ have slope $>\beta$ (resp.~$\leq\beta$) form a torsion pair of $\Coh(A)$, with tilt
\[
\Coh^\beta(A)=\set{E\in\Db(A)\mid \cH^{-1}(E)\in\cF_\beta,\ \cH^0(E)\in\cT_\beta,\ \cH^i(E)=0\text{ for }i\neq0,-1}.
\]
For $\alpha\geq0$ we consider the central charge and the tilt slope
\begin{equation}\label{eqn:carregaCentral}
Z_{\alpha,\beta}(u)=-\ch_2^\beta(u)+d\alpha^2r+2d\,i\,x_\beta(u),\qquad
\nu_{\alpha,\beta}(u)=\frac{\ch_2^\beta(u)-d\alpha^2r}{2d\,x_\beta(u)},
\end{equation}
with $\nu_{\alpha,\beta}=+\infty$ when $x_\beta=0$.
This is the normalization of \cite[Section~2]{LahozRojas:ChernDegree}, since $\frac{\alpha^2}2L^2=d\alpha^2$.

\begin{thm}[{\cite{Bridgeland:K3Surfaces,ArcaraBertram:KTrivial}}]\label{thm:BG}
For every $\alpha>0$ and $\beta\in\bR$, the pair $\sigma_{\alpha,\beta}=(\Coh^\beta(A),Z_{\alpha,\beta})$ is a Bridgeland stability condition on $\Db(A)$.
Every $\sigma_{\alpha,\beta}$-semistable object $N$ satisfies the Bogomolov inequality
\[
\odisc(N)=\bigl(L\cdot\ch_1(N)\bigr)^2-2L^2\ch_0(N)\ch_2(N)\geq0 .
\]
\end{thm}

For $\alpha>0$ we write $\phi_{\alpha,\beta}(E)\in(0,1]$ for the phase of a nonzero object $E\in\Coh^\beta(A)$, so that $Z_{\alpha,\beta}(E)\in\bR_{>0}\,e^{i\pi\phi_{\alpha,\beta}(E)}$; thus $\phi_{\alpha,\beta}(E)=1$ if and only if $x_\beta(E)=0$, and $\phi_{\alpha,\beta}(E)>\frac12$ if and only if $\nu_{\alpha,\beta}(E)>0$.
The following lemma collects the elementary properties of the twisted coordinates.
Part \eqref{lem:coordenades:a} is where the irrationality of $\beta$ enters, and part \eqref{lem:coordenades:d} is the reason why bounding $\rk$, $x_\beta$ and $\ch_2^\beta$ is enough to get finiteness statements, although $x_\beta$ and $\ch_2^\beta$ alone take a dense set of values.

\begin{lem}\label{lem:coordenades}
Let $\beta\in\bR$ and $F\in\Coh^\beta(A)$.
\begin{enumerate}[{\rm (a)}]
\item\label{lem:coordenades:a} We have $x_\beta(F)\geq0$, and if $x_\beta(F)=0$ then $\ch_2^\beta(F)\geq0$.
If $\beta$ is irrational, then $x_\beta(F)=0$ if and only if $F$ is a sheaf of finite length; hence $Z_{0,\beta}$ is a stability function on $\Coh^\beta(A)$.
\item\label{lem:coordenades:b} For every subobject $G\subset F$ with quotient $Q$ we have $0\leq x_\beta(G)\leq x_\beta(F)$, $\rk(G)\geq-\rk \cH^{-1}(F)$ and $\rk(Q)\leq\rk \cH^0(F)$.
\item\label{lem:coordenades:c} If $F$ is $\sigma_{\alpha,\beta}$-semistable for some $\alpha >0$, then $\rk(F)\,\ch_2^\beta(F)\leq d\,x_\beta(F)^2$.
\item\label{lem:coordenades:d} A set of classes $u\in\bZ^3$ on which $\rk$, $x_\beta$ and $\ch_2^\beta$ are bounded is finite.
\end{enumerate}
\end{lem}

\begin{proof}
\eqref{lem:coordenades:a} Since $Z_{\alpha,\beta}$ is a stability function on $\Coh^\beta(A)$ for $\alpha>0$, we have $x_\beta(F)\geq0$, and if $x_\beta(F)=0$ then $\ch_2^\beta(F)>d\alpha^2\rk(F)$ for every $\alpha>0$, so $\ch_2^\beta(F)\geq0$.
The point for $\alpha=0$ is that $x_\beta(F)=0$ if and only if $\cH^0(F)$ has finite length and $\cH^{-1}(F)$ is zero or a $\mu_L$-semistable sheaf of slope $\beta$ (see, e.g.~\cite[Proposition~2.11.(1)]{LahozRojas:ChernDegree}, whose proof works for every real $\beta$).
If $\beta$ is irrational the second possibility does not occur, because slopes of sheaves are rational; so the objects with $x_\beta=0$ are the sheaves of finite length, on which $Z_{0,\beta}$ is minus the length.
Part \eqref{lem:coordenades:b} follows from \eqref{lem:coordenades:a} and the long exact sequence of cohomology sheaves, \eqref{lem:coordenades:c} is a direct computation together with \autoref{thm:BG}, and \eqref{lem:coordenades:d} holds because $(r,\ell,s)\mapsto(r,x_\beta,\ch_2^\beta)$ is a linear automorphism of $\bR^3$.
\end{proof}

\subsection{Chern degree functions}\label{subsec:chd}
For $\alpha=0$ and $\beta\in\bQ$, the pair $\sigma_{0,\beta}=(\Coh^\beta(A),Z_{0,\beta})$ is a weak stability condition, and every object of $\Coh^\beta(A)$ has a HN filtration with respect to it \cite[Section~2]{LahozRojas:ChernDegree}.

\begin{defn}[{\cite[Definition~3.1]{LahozRojas:ChernDegree}}]\label{defn:chd}
Let $\beta\in\bQ$.
If $F\in\Coh^\beta(A)$ has HN factors $N_1,\dots,N_r$ with respect to $\sigma_{0,\beta}$, then
\[
\chd^0_{F,L}(-\beta)=\sum_{\nu_{0,\beta}(N_i)\geq0}\ch_2^\beta(N_i),\qquad
\chd^1_{F,L}(-\beta)=\sum_{\nu_{0,\beta}(N_i)<0}-\ch_2^\beta(N_i).
\]
For $E\in\Db(A)$ and $k\in\bZ$, one defines $\chd^k_{E,L}(-\beta)=\chd^0_{\cH^k_\beta(E),L}(-\beta)+\chd^1_{\cH^{k-1}_\beta(E),L}(-\beta)$, where $\cH^j_\beta(E)$ are the cohomology objects of $E$ with respect to the heart $\Coh^\beta(A)$.
\end{defn}

In particular, if $F\in\Coh^\beta(A)$ then $\chd^k_{F,L}(-\beta)=0$ for $k\neq0,1$ and
\begin{equation}\label{eqn:alternada}
\chd^0_{F,L}(-\beta)-\chd^1_{F,L}(-\beta)=\ch_2^\beta(F).
\end{equation}
We collect the properties of these functions that we need.

\begin{thm}[{\cite{LahozRojas:ChernDegree}}]\label{thm:LR}
Let $E\in\Db(A)$ and $k\in\bZ$.
\begin{enumerate}[{\rm (a)}]
\item\label{thm:LR:a} \cite[Theorem~A]{LahozRojas:ChernDegree} The function $\chd^k_{E,L}\colon\bQ\to\bQ_{\geq0}$ extends to a continuous function on $\bR$, and every $x_0\in\bQ$ has a left and a right neighbourhood on which it is given by a polynomial.
\item\label{thm:LR:b} \cite[Proposition~3.5]{LahozRojas:ChernDegree} If $E$ is a sheaf, then $\chd^k_{E,L}(x)=0$ for $k\neq0$ and $x\gg0$.
Moreover $\chd^k_{E,L}(x)=\chd^{2-k}_{E^\vee,L}(-x)$ for every $x$.
\item\label{thm:LR:c} \cite[Theorem~D]{LahozRojas:ChernDegree} $\chd^k_{E,L}=h^k_{E,L}$ (where $h^k_{E,L}$ are the cohomological rank functions \cite{JiangPareschi:CohomologicalRankFunctions}).
\end{enumerate}
\end{thm}

By continuity, \eqref{eqn:alternada} and the vanishing of $\chd^k_{F,L}(-\beta)$ for $k\neq0,1$ hold at every real $\beta$ with $F\in\Coh^\beta(A)$.
By \autoref{thm:LR}.\eqref{thm:LR:c}, \autoref{thm:principal} for $h^k_{E,L}$ is equivalent to the same statement for $\chd^k_{E,L}$, and in Sections~\ref{sec:Mukai}--\ref{sec:ExprLocal} we work with the latter, which is defined in terms of stability.
Recall also that, for a fixed object $E$, the cohomology objects $\cH^j_\beta(E)$ change only when $\beta$ crosses one of the finitely many slopes of the HN factors of the cohomology sheaves of $E$; these slopes are rational, so the objects $\cH^j_\beta(E)$ are constant for $\beta$ in a neighbourhood of any irrational number \cite[Remark~2.5]{LahozRojas:ChernDegree}.

\begin{defn}[{\cite[Definition~4.1]{LahozRojas:ChernDegree}}]\label{defn:limit}
Let $\beta_0\in\bR$ and $F\in\Coh^{\beta_0}(A)$.
If there is $\alpha_0>0$ such that the HN filtration of $F$ with respect to $\sigma_{\alpha,\beta_0}$ is the same for all $\alpha\in(0,\alpha_0)$, this filtration is called the \emph{Bridgeland limit HN filtration} of $F$ at $\beta_0$.
\end{defn}

The following lemma expresses $\chd^0$ at a rational point as a supremum over subobjects, and as a limit of the corresponding quantity for the Bridgeland stability conditions $\sigma_{\alpha,\beta}$.
This is the form in which \autoref{defn:chd} will be used: the right-hand side of \eqref{eqn:limitChd} only involves HN filtrations with respect to stability conditions with $\alpha>0$, which we can control by means of walls.

\begin{lem}\label{lem:chdLimit}
Let $\beta\in\bQ$ and $F\in\Coh^\beta(A)$, and for $\alpha>0$ put
\[
\Phi_F(\alpha,\beta)=\sup\set{\ch_2^\beta(G)-d\alpha^2\rk(G)\mid G\subset F}.
\]
Then $\chd^0_{F,L}(-\beta)=\max\set{\ch_2^\beta(G)\mid G\subset F}$, and
\begin{equation}\label{eqn:limitChd}
\chd^0_{F,L}(-\beta)=\lim_{\alpha\to0}\Phi_F(\alpha,\beta).
\end{equation}
\end{lem}

\begin{proof}
Let $F_s\subset F$ be the step of the HN filtration of $F$ with respect to $\sigma_{0,\beta}$ whose factors are those with $\nu_{0,\beta}>0$, so that $\chd^0_{F,L}(-\beta)=\ch_2^\beta(F_s)$, since factors with $\nu_{0,\beta}=0$ have $\ch_2^\beta=0$ (see \cite[Definition~3.4]{LahozRojas:ChernDegree} and the discussion preceding it).
Let $G\subset F$.
The image $G'$ of $G$ in $F/F_s$ is a subobject of $F/F_s$, so all its HN factors have slope $\nu_{0,\beta}\leq0$, hence $x_\beta>0$ and $\ch_2^\beta\leq0$; thus $\ch_2^\beta(G')\leq0$.
The quotient $F_s/(G\cap F_s)$ has HN factors of slope $\nu_{0,\beta}>0$ or $\nu_{0,\beta}=+\infty$, and both kinds have $\ch_2^\beta\geq0$, the second one by \autoref{lem:coordenades}.\eqref{lem:coordenades:a}.
Hence $\ch_2^\beta(G)=\ch_2^\beta(G\cap F_s)+\ch_2^\beta(G')\leq\ch_2^\beta(F_s)$, which proves the first statement.

For the second one, put $M=\chd^0_{F,L}(-\beta)$.
On the one hand $\Phi_F(\alpha,\beta)\geq\ch_2^\beta(F_s)-d\alpha^2\rk(F_s)$, which tends to $M$.
On the other hand $\rk(G)\geq-\rk \cH^{-1}(F)$ for every $G\subset F$, by \autoref{lem:coordenades}.\eqref{lem:coordenades:b}, so $\Phi_F(\alpha,\beta)\leq M+d\alpha^2\rk \cH^{-1}(F)$.
\end{proof}

\subsection{Numerical walls}\label{subsec:murs}
The local expressions at irrational points will be obtained from an analysis of walls near the boundary point $(0,\beta)$.
Let $v,w\in\bR^3$ be non-proportional.
The \emph{numerical wall} $W(v,w)$ is the set of points $(\alpha,\beta)$ with $\alpha>0$ at which $Z_{\alpha,\beta}(v)$ and $Z_{\alpha,\beta}(w)$ are $\bR$-linearly dependent; where $x_\beta(v),x_\beta(w)>0$ this means $\nu_{\alpha,\beta}(v)=\nu_{\alpha,\beta}(w)$.
For a class $v$ and a point $(\alpha,\beta)$ with $\alpha\geq0$ and $x_\beta(v)\neq0$ we let $C_v(\alpha,\beta)$ be the semicircle
\begin{equation}\label{eqn:semicercle}
C_v(\alpha,\beta)=\set{(\alpha',\beta')\mid\alpha'>0,\ (\beta'-\beta-\nu)^2+\alpha'^2=\nu^2+\alpha^2},\qquad\nu=\nu_{\alpha,\beta}(v),
\end{equation}
which is empty if $\alpha=\nu=0$.
When $\alpha=0$ and $\nu_{0,\beta}(v)\neq0$, it is the semicircle with end points $\beta$ and $\beta+2\nu_{0,\beta}(v)$.
Its centre $\beta+\nu_{\alpha,\beta}(v)$ and its radius depend continuously on $(\alpha,\beta)$, also at the points with $\alpha=0$, as long as $x_\beta(v)\neq0$.
We also use the symmetric bilinear form $\langle u,u'\rangle=\ell\ell'/2d-rs'-r's$ on $\bR^3$, which has signature $(2,1)$ and satisfies $\odisc(u)=2d\langle u,u\rangle$, and for $Q=(\alpha,\beta)$ with $\alpha\geq0$ we put $k(Q)=(1,2d\beta,d(\beta^2+\alpha^2))$; for $\alpha>0$ it spans the kernel of $Z_{\alpha,\beta}$ on $\bR^3$.
Part \eqref{lem:murs:a} of the following lemma is part of Bertram's nested wall theorem \cite{Maciocia:Walls}, see \cite[Proposition~6.22]{MacriSchmidt:Lectures}; part \eqref{lem:murs:b} is the same computation at the boundary points $(0,b)$.

\begin{lem}[Bertram's nested wall theorem I]\label{lem:murs}
Let $v\in\bZ^3$ be a nonzero class with $\odisc(v)\geq0$, and let $P=(\alpha,\beta)$ with $\alpha>0$ and $x_\beta(v)\neq0$.
\begin{enumerate}[{\rm (a)}]
\item\label{lem:murs:a} If $P\in W(v,w)$ for some $w$ not proportional to $v$, then $W(v,w)=C_v(P)$.
Two such semicircles $C_v(P)$ and $C_v(P')$ are equal or disjoint, and $x_{\beta'}(v)$ has the sign of $x_\beta(v)$ at every point $(\alpha',\beta')\in C_v(P)$.
\item\label{lem:murs:b} Let $b\in\bR$ with $x_b(v)\neq0$.
Then the following are equivalent: $P\in C_v(0,b)$; $b$ is an end point of $C_v(P)$; $C_v(P)=C_v(0,b)$.
In this case the end points of $C_v(P)$ are $b$ and $b+2\nu_{0,b}(v)$.
\end{enumerate}
\end{lem}

\begin{proof}
Part \eqref{lem:murs:a} is \cite{Maciocia:Walls}, see \cite[Proposition~6.22]{MacriSchmidt:Lectures} or \cite[Theorem~2.8]{LahozRojas:ChernDegree}.
For \eqref{lem:murs:b} we recall the usual computation.
In the coordinates $(\rk,x_b,\ch_2^b)$ at a point $b\in\bR$ we have $\langle u,u'\rangle=2d\,xx'-ry'-r'y$ and $k(\alpha',\beta')=\bigl(1,\beta'-b,d((\beta'-b)^2+\alpha'^2)\bigr)$.
Let $Q_0=(\alpha_0,b)$ with $\alpha_0\geq0$ and $x_b(v)\neq0$; then $v$ and $k(Q_0)$ are linearly independent, and a nonzero vector $n$ orthogonal to both is a multiple of $(1,\nu,-d\alpha_0^2)$, with $\nu=\nu_{\alpha_0,b}(v)$.
Hence $\langle n,k(\alpha',\beta')\rangle=-d\bigl((\beta'-b-\nu)^2+\alpha'^2-\nu^2-\alpha_0^2\bigr)$, so $C_v(Q_0)$ is the zero locus of $\langle n,k(\blank)\rangle$ in the upper half-plane, and its end points are the zeros of $\langle n,k(0,\blank)\rangle$.
Applying this to $Q_0=P$ and to $Q_0=(0,b)$, each of the three conditions in \eqref{lem:murs:b} says that the normal vectors $n_P$ and $n_{(0,b)}$ are proportional.
\end{proof}

The following is the usual statement that semistability is constant along numerical walls \cite{Maciocia:Walls} (see also \cite[Theorem~2.8.(6)]{LahozRojas:ChernDegree} and \cite[Section~6.4]{MacriSchmidt:Lectures}).
These references state it for the set of semistable objects of a class; since we use it for a fixed object, and for the heart, we recall the argument.

%No és que un mur de veritat sigui siguent un mur de veritat a tots els punts, si no que tot objecte estable, segueix essent estable.

\begin{thm}[Bertram's nested wall theorem II]\label{thm:Bertram}
Let $(\alpha,\beta)$ be a point with $\alpha>0$ and let $F\in\Coh^\beta(A)$ be $\sigma_{\alpha,\beta}$-semistable, with $x_\beta(v_L(F))>0$.
Then, for every $(\alpha',\beta')\in C_{v_L(F)}(\alpha,\beta)$, we have $F\in\Coh^{\beta'}(A)$ and $F$ is $\sigma_{\alpha',\beta'}$-semistable.
\end{thm}
\begin{proof}
Let $v=v_L(F)$ and $W=C_v(\alpha,\beta)$, and let $U\subset W$ be the set of points $Q=(\alpha',\beta')$ such that $F\in\Coh^{\beta'}(A)$ and $F$ is $\sigma_Q$-semistable.
We have $\odisc(v)\geq0$ by \autoref{thm:BG}, hence $x_{\beta'}(v)>0$ on $W$ by \autoref{lem:murs}.\eqref{lem:murs:a}, and the phase of $Z_Q(v)$ lies in $(0,1)$ for every $Q\in W$.
The set $U$ is closed in $W$, because the map $Q\mapsto\sigma_Q$ to the space of stability conditions is continuous, semistability is a closed condition, and a $\sigma_Q$-semistable object of phase in $(0,1)$ lies in $\Coh^{\beta'}(A)$.
It is also open.
Indeed, let $Q\in U$ and let $S_1,\dots,S_m$ be the Jordan--H\"older factors of $F$ with respect to $\sigma_Q$.
Either $v_L(S_i)$ is proportional to $v$, or $Q\in W(v,v_L(S_i))$, and then $W(v,v_L(S_i))=W$ by \autoref{lem:murs}.\eqref{lem:murs:a}.
In both cases $Z_{Q'}(S_i)$ is a real multiple of $Z_{Q'}(v)$ for every $Q'\in W$, and the ratio is positive: it is positive at $Q$, it is continuous, and it does not vanish on $W$ because $\odisc(S_i)\geq0$.
Since stability is an open condition (\cite[Section~9]{Bridgeland:K3Surfaces}), %see also \cite[Proposition~3.3]{BayerMacri:LocalP2}),
for $Q'\in W$ close to $Q$ the object $F$ is an extension of $\sigma_{Q'}$-stable objects of the same phase, so $Q'\in U$.
As $W$ is connected, $U=W$.
\end{proof}

\subsection{Semihomogeneous bundles}\label{subsec:semihomogenis}
Simple semihomogeneous bundles play two roles in this paper: at a rational point $\beta$ they lie, up to shift, in the kernel of $Z_{0,\beta}$ (\autoref{rem:racionals}), and they are test objects for the cohomological rank functions at rational twists (\autoref{subsec:fibratsProva}).
We recall here the properties that we use; they are due to Mukai.

A vector bundle $G$ on $A$ is \emph{semihomogeneous} if for every $a\in A$ there is $P\in\Pic^0(A)$ with $t_a^*G\cong G\otimes P$, and \emph{simple} if $\Hom(G,G)=\bC$.
The \emph{Mukai vector} of an object $E\in\Db(A)$ is $v(E)=\ch(E)\in\bZ\oplus\NS(A)\oplus\bZ$, and the \emph{Mukai pairing} $\langle(r,D,s),(r',D',s')\rangle=D\cdot D'-rs'-r's$ satisfies $\chi(E,E')=-\langle v(E),v(E')\rangle$, by Riemann--Roch.
A Mukai vector $w$ is \emph{isotropic} if $\langle w,w\rangle=0$.
For a simple object $G$ we have $\hom(G,G)=\ext^2(G,G)=1$ by Serre duality, so
\begin{equation}\label{eqn:ext1simple}
\ext^1(G,G)=2+\langle v(G),v(G)\rangle .
\end{equation}

\begin{prop}[Mukai]\label{prop:Mukai}
\begin{enumerate}[{\rm (a)}]
\item\label{prop:Mukai:a} A simple vector bundle $G$ on $A$ is semihomogeneous if and only if $\ext^1(G,G)=2$, i.e.~if and only if $v(G)$ is isotropic.
In this case $\sHom(G,G)$ is homogeneous: it is a direct sum of vector bundles $P\otimes U$, where $P\in\Pic^0(A)$ and $U$ has a filtration with all factors isomorphic to $\cO_A$.
\item\label{prop:Mukai:b} If $G$ is simple and semihomogeneous, there are an isogeny $\pi\colon B\to A$ and a line bundle $N$ on $B$ such that $G\cong\pi_*N$.
Moreover $G$ is Gieseker stable with respect to every polarization, and it is $\mu_L$-stable.
\item\label{prop:Mukai:c} For every $\delta\in\NS(A)_\bQ$ there is a simple semihomogeneous bundle $G$ with $c_1(G)=\rk(G)\,\delta$, and it is unique up to tensor product with an element of $\Pic^0(A)$.
\item\label{prop:Mukai:d} Every primitive isotropic Mukai vector of positive rank is the Mukai vector of a simple semihomogeneous bundle.
\end{enumerate}
\end{prop}

\begin{proof}[References]
\eqref{prop:Mukai:a} is \cite[Theorem~5.8, (1)$\Leftrightarrow$(2)$\Leftrightarrow$(3)]{Mukai:SemiHomogeneous}, since $\Ext^1(G,G)=H^1(A,\sHom(G,G))$, together with \eqref{eqn:ext1simple} and the description of homogeneous bundles in \cite[Theorem~4.17]{Mukai:SemiHomogeneous}.
\eqref{prop:Mukai:b} is \cite[Theorem~5.8, (2)$\Rightarrow$(4), and Proposition~6.16]{Mukai:SemiHomogeneous}.
The $\mu_L$-stability does not follow formally from the Gieseker stability, which only gives $\mu_L$-semistability; it holds because $v(G)$ is isotropic.
Indeed, if $G'\subset G$ is a saturated subsheaf with $0<\rk(G')<\rk(G)$ and $\mu_L(G')=\mu_L(G)$, then $G'$ and $G/G'$ are $\mu_L$-semistable, and the Bogomolov inequality for both, together with the Hodge index theorem, gives $\ch(G')/\rk(G')=\ch(G)/\rk(G)$ in numerical equivalence, which contradicts the Gieseker stability of $G$ (see also \cite[Section~2.2]{Ito:Remarks}).
\eqref{prop:Mukai:c} is \cite[Corollary~6.23 and Proposition~6.17.(1)]{Mukai:SemiHomogeneous}.
For \eqref{prop:Mukai:d}, see \cite[Proposition~4.2 and its proof]{Yoshioka:FourierMukai}.
\end{proof}

We will use the following consequences.
Let $G$ be a simple semihomogeneous bundle of rank $\rho$, and let $\mu=\mu_L(G)$.
By \eqref{prop:Mukai:a}, $\ch_2(G)=c_1(G)^2/2\rho$, so its Hilbert polynomial $\chi_G(x)=\ch_2^{-x}(G)$ is
\begin{equation}\label{eqn:chiSemihomogeni}
\chi_G(x)=d\rho\,(x+\mu)^2-\frac{\odisc(G)}{4d\rho},\qquad\odisc(G)=(L\cdot c_1(G))^2-L^2\,c_1(G)^2\geq0,
\end{equation}
with equality in the last inequality if and only if $c_1(G)\in\bQ L$, by the Hodge index theorem.
In particular, if $\beta\in\bQ$ and $c_1(G)=\beta\rho L$, then $\ch^\beta(G)=(\rho,0,0)$, so $Z_{0,\beta}(G)=0$; such bundles exist for every $\beta\in\bQ$ by \eqref{prop:Mukai:c}.
Finally, the semihomogeneous bundles $G\otimes P$, $P\in\Pic^0(A)$, and $G^\vee$ are again simple and semihomogeneous, with $v(G^\vee)=(\rho,-c_1(G),\ch_2(G))$.

\section{The length of Harder--Narasimhan filtrations}\label{sec:Mukai}

In this section we prove the following bound on the number of HN factors.
It is used in the proof of \autoref{thm:limit}.\eqref{thm:limit:a}, to show that the chains of \autoref{sec:limit} are finite, and, through \autoref{lem:Mukai}, in the proofs of \autoref{thm:cadena} and \autoref{cor:nombre}.
Apart from the comparison $\chd^k_{E,L}=h^k_{E,L}$ of \autoref{thm:LR}.\eqref{thm:LR:c}, it is the only place in the proof of \autoref{thm:principal} where we use that $A$ is an abelian surface, through Serre duality with trivial canonical bundle and through the absence of rigid objects.

\begin{prop}\label{prop:longitud}
Let $\alpha>0$ and $\beta\in\bR$, and let $F\in\Db(A)$ be a nonzero object with HN factors $N_1,\dots,N_m$ with respect to $\sigma_{\alpha,\beta}$.
Then
\[
\sum_{i=1}^m\ext^1(N_i,N_i)\leq\ext^1(F,F)\qquad\text{and}\qquad\ext^1(N_i,N_i)\geq2\ \text{ for every }i.
\]
In particular $m\leq\frac12\ext^1(F,F)$.
\end{prop}

The first inequality is Mukai's lemma, and the second one is the absence of rigid objects on an abelian surface; both are well known.
Mukai's lemma is not available on surfaces with non-trivial canonical bundle.
Recall that $\Db(A)$ is a $2$-Calabi--Yau category: $\Hom(E,F[i])\cong\Hom(F,E[2-i])^*$ for all $E,F\in\Db(A)$.

The following lemma is due to Mukai for sheaves \cite[Corollary~2.8]{Mukai:ModuliBundlesK3}; see \cite[Lemma~5.2]{Bridgeland:K3Surfaces} for short exact sequences in a heart and \cite[Lemma~2.7]{HuybrechtsMacriStellari:GenericK3} for exact triangles, where it is stated under the additional hypotheses $\Hom(G,Q[i])=0$ and $\Hom(Q,Q[i])=0$ for $i<0$.
These references deal with K3 surfaces, but the proof only uses Serre duality in a $2$-Calabi--Yau category and the vanishing $\Hom(G,Q)=0$, so it applies verbatim to $\Db(A)$, and we include it; we need it for a triangle in which $G$ is a step of a HN filtration and $Q$ is the next factor, and in \autoref{sec:nombre} for triangles which do not come from a filtration in a heart.

\begin{lem}[Mukai]\label{lem:Mukai}
Let $G\to F\to Q\xrightarrow{\delta}G[1]$ be an exact triangle in a $2$-Calabi--Yau category %\Db(A)
with $\Hom(G,Q)=0$.
Then
\[
\ext^1(G,G)+\ext^1(Q,Q)\leq\ext^1(F,F).
\]
\end{lem}

\begin{proof}
We follow the argument of \cite{Bridgeland:K3Surfaces,HuybrechtsMacriStellari:GenericK3}.
Given $a\in\Ext^1(G,G)$ and $b\in\Ext^1(Q,Q)$, the compositions $a[1]\circ\delta$ and $\delta[1]\circ b$ lie in $\Hom(Q,G[2])\cong\Hom(G,Q)^*=0$, so $(a,b)$ extends to a morphism $(a,f,b)$ from the triangle to its shift by one, with $f\in\Ext^1(F,F)$.
Conversely, $f$ determines $a$ and $b$: if $(a,0,b)$ is such a morphism, then $a$ factors through $\delta$ and $b$ through $\delta$, and both factorizations go through $\Hom(G,Q)=0$.
So the space of such triples surjects onto $\Ext^1(G,G)\oplus\Ext^1(Q,Q)$ and injects into $\Ext^1(F,F)$.
\end{proof}

The second ingredient is that an abelian surface has no rigid objects:
\begin{equation}\label{eqn:rigids}
\ext^1(N,N)\geq2\qquad\text{for every }N\in\Db(A)\text{ with }v_L(N)\neq0,
\end{equation}
see \cite[proof of Lemma~15.1]{Bridgeland:K3Surfaces} and, in arbitrary characteristic, \cite[Lemma~4.1]{Polishchuk:BoundaryTStructures}.
Indeed, if $\rk(N)\neq0$, the map $a\mapsto a\otimes\Id_N$ from $H^1(A,\cO_A)$ to $\Ext^1(N,N)$, composed with the trace map $\Ext^1(N,N)\to H^1(A,\cO_A)$, is the multiplication by $\rk(N)$, so $\ext^1(N,N)\geq h^1(A,\cO_A)=2$.
If $\rk(N)=0$, then $\ch(N)=(0,D,s)\neq0$, so there is a line bundle $M$ with $\chi(N\otimes M)=s+D\cdot c_1(M)\neq0$; the Fourier--Mukai transform of $N\otimes M$ with kernel the Poincar\'e bundle \cite{Mukai:Duality} has rank $\chi(N\otimes M)\neq0$ and the same $\ext^1$ as $N$, because it is an equivalence.

\begin{proof}[Proof of \autoref{prop:longitud}]
Let $0=F_0\to F_1\to\dots\to F_m=F$ be the HN filtration of $F$ with respect to $\sigma_{\alpha,\beta}$, with exact triangles $F_{i-1}\to F_i\to N_i$ and phases $\phi(N_1)>\dots>\phi(N_m)$.
For $i\geq2$ we have $\Hom(F_{i-1},N_i)=0$, because $F_{i-1}$ is an iterated extension of semistable objects of phase larger than $\phi(N_i)$.
By \autoref{lem:Mukai}, $\ext^1(F_{i-1},F_{i-1})+\ext^1(N_i,N_i)\leq\ext^1(F_i,F_i)$, and descending induction on $i$ gives the first inequality.
Each $N_i$ is a nonzero semistable object, so $Z_{\alpha,\beta}(N_i)\neq0$ and $v_L(N_i)\neq0$, and the second inequality is \eqref{eqn:rigids}.
\end{proof}

The following examples show that the bound is sharp, and that it has no analogue on K3 surfaces.

\begin{ex}\label{ex:optim}
If $F=L\oplus L^2\oplus\dots\oplus L^m$ and $\beta<1$, then $F$ has exactly $m$ HN factors.
On the other hand $\ext^1(F,F)=2m$, so the bound of \autoref{prop:longitud} is attained.
On a polarized K3 surface the same object has $\ext^1(F,F)=0$ and still $m$ HN factors for $\alpha\gg0$; so no bound in terms of $\ext^1(F,F)$ can hold there, the reason being the existence of spherical objects.
\end{ex}

\section{First and last Harder--Narasimhan factors}\label{sec:factors}

This section shows that, for $\beta\in\bR\setminus\bQ$, the first HN factor of an object $F\in\Coh^\beta(A)$ with respect to $\sigma_{\alpha,\beta}$ stabilizes as $\alpha\to0$ when its limit slope is positive, and dually for the last factor.
It replaces the chain conditions of \cite[Proposition~2.4]{Bridgeland:Stability}, which cannot be checked for $Z_{0,\beta}$.
Nothing in this section is special to abelian surfaces: we only use \autoref{thm:BG} and \autoref{lem:coordenades}.

The first lemma is the usual description of the subobject on which $-\re Z_{\alpha,\beta}=\ch_2^\beta-d\alpha^2\rk$ is maximal.
We use it to bound $\ch_2^\beta$ from above on subobjects of non-positive rank, where the Bogomolov inequality says nothing.

\begin{lem}\label{lem:partPositiva}
Let $\alpha>0$ and $F\in\Coh^\beta(A)$, and let $F^{>}_\alpha\subset F$ be the step of the HN filtration of $F$ with respect to $\sigma_{\alpha,\beta}$ whose factors are those of phase larger than $\frac12$, i.e.~with $\nu_{\alpha,\beta}>0$.
Then, for every subobject $G\subset F$,
\[
\ch_2^\beta(G)-d\alpha^2\rk(G)\ \leq\ \ch_2^\beta(F^>_\alpha)-d\alpha^2\rk(F^>_\alpha).
\]
In particular, the number $c_F=\max\set{\ch_2^\beta(G)-d\,\rk(G)\mid G\subset F}$ is finite.
\end{lem}

\begin{proof}
Let $\rho=-\re Z_{\alpha,\beta}$.
An object of $\Coh^\beta(A)$ whose HN factors have phase larger than $\frac12$ has $\rho\geq0$, and one whose HN factors have phase at most $\frac12$ has $\rho\leq0$.
Let $G\subset F$, let $G'$ be the image of $G$ in $F/F^>_\alpha$ and $G''=G\cap F^>_\alpha$ the kernel of $G\to G'$.
The HN factors of the subobject $G'$ of $F/F^>_\alpha$ have phase at most $\frac12$, so $\rho(G')\leq0$.
The HN factors of the quotient $F^>_\alpha/G''$ of $F^>_\alpha$ have phase larger than $\frac12$, so $\rho(F^>_\alpha/G'')\geq0$.
Hence $\rho(G)=\rho(G'')+\rho(G')\leq\rho(G'')=\rho(F^>_\alpha)-\rho(F^>_\alpha/G'')\leq\rho(F^>_\alpha)$.
\end{proof}

From now on, and until the end of \autoref{sec:limit}, $\beta$ is irrational.
Then the nonzero objects of $\Coh^\beta(A)$ of phase one with respect to $\sigma_{\alpha,\beta}$ are the sheaves of finite length, for every $\alpha>0$, by \autoref{lem:coordenades}.\eqref{lem:coordenades:a}.
So the HN factor of phase one of $0\neq F\in\Coh^\beta(A)$ is the largest subobject $T_0(F)\subset F$ which is a sheaf of finite length, for every $\alpha>0$; it need not be contained in $\cH^0(F)$, for instance $k(p)\subset\cI_p[1]$ for $\beta>0$.
For $\alpha\geq0$ we use the usual notation
\[
\nu^+_{\alpha,\beta}(F)=\sup\set{\nu_{\alpha,\beta}(G)\mid 0\neq G\subset F},\qquad
\nu^-_{\alpha,\beta}(F)=\inf\set{\nu_{\alpha,\beta}(Q)\mid F\twoheadrightarrow Q,\ x_\beta(Q)>0}.
\]
For $\alpha>0$ they are the slopes of the first and of the last HN factor of $F$, and if $T_0(F)=0$, resp.~$x_\beta(F)>0$, we denote these factors by $F^{\max}_\alpha\subset F$ and $F\twoheadrightarrow F^{\min}_\alpha$: $F^{\max}_\alpha$ is the largest subobject of slope $\nu^+_{\alpha,\beta}(F)$, and every quotient of slope $\nu^-_{\alpha,\beta}(F)$ is a quotient of $F^{\min}_\alpha$.
For $\alpha=0$ we do not know a priori that the supremum and the infimum are attained.

The following lemma is the main technical step in the proof of \autoref{thm:limit}.\eqref{thm:limit:a}.
The idea is that a subobject of very negative rank does not exist by \autoref{lem:coordenades}.\eqref{lem:coordenades:b}, and a semistable subobject of very large rank has tilt slope at most slightly positive by the Bogomolov inequality; so a first factor whose slope stays away from zero has bounded class.
The hypothesis $\nu_{0,\beta}^+(F)>0$ is needed for this argument: when all the slopes are non-positive, large positive ranks are not excluded by the Bogomolov inequality.
That case is treated in \autoref{sec:limit} by other means, and a posteriori, by \autoref{thm:limit}, the first factor always stabilizes.

\begin{lem}[First factor]\label{lem:primerFactor}
Let $\beta\in\bR\setminus\bQ$, $0\neq F\in\Coh^\beta(A)$ with $T_0(F)=0$ and $\nu_{0,\beta}^+(F)>0$.
Then there are $\alpha_0>0$ and a subobject $F^{\max}\subset F$ such that $F^{\max}_\alpha=F^{\max}$ for all $0<\alpha<\alpha_0$.
Moreover $\nu_{0,\beta}(F^{\max})=\nu_{0,\beta}^+(F)$, and $F^{\max}$ is $Z_{0,\beta}$-semistable.
\end{lem}
\begin{proof}
Since $T_0(F)=0$, every nonzero subobject of $F$ has $x_\beta>0$.
Choose $G_0\subset F$ with $\nu_{0,\beta}(G_0)>0$, and then $c_0>0$ and $\alpha_1\leq1$ such that $\nu_{\alpha,\beta}(G_0)\geq c_0$ for $0<\alpha\leq\alpha_1$.
Then $\nu^+_{\alpha,\beta}(F)\geq c_0$ for these $\alpha$.

\emph{Step 1: the set $\cS$ of the classes of the subobjects $F^{\max}_\alpha$, $0<\alpha\leq\alpha_1$, is finite.}
This is where the Bogomolov inequality enters.
Let $(r,x,s)$ be the values of $(\rk,x_\beta,\ch_2^\beta)$ on $E=F^{\max}_\alpha$, and $h=\rk \cH^{-1}(F)$.
Then $0<x\leq x_\beta(F)$ and $r\geq-h$ by \autoref{lem:coordenades}.\eqref{lem:coordenades:b}, and $\nu_{\alpha,\beta}(E)\geq c_0$ reads $s\geq2dc_0x+d\alpha^2r$.
If $r>0$, then $s>0$, and since $E$ is semistable \autoref{lem:coordenades}.\eqref{lem:coordenades:c} gives $s\leq d\,x^2/r\leq d\,x_\beta(F)^2$ and
\[
c_0\leq\nu_{\alpha,\beta}(E)<\frac{s}{2d\,x}\leq\frac{x}{2r},\qquad\text{so}\qquad r<\frac{x_\beta(F)}{2c_0}.
\]

If $r\leq0$, then $s\geq-dh$ (recall that $\alpha_1\leq1$), and $s\leq c_F+d\,r\leq c_F$ by \autoref{lem:partPositiva}.
So $r$, $x$ and $s$ are bounded, and the claim follows from \autoref{lem:coordenades}.\eqref{lem:coordenades:d}.

\emph{Step 2: stabilization.}
Every $u\in\cS$ is the class of a subobject of $F$, so $\nu^+_{\alpha,\beta}(F)=\max_{u\in\cS}\nu_{\alpha,\beta}(u)$ for $0<\alpha\leq\alpha_1$.
Each $\nu_{\alpha,\beta}(u)$ is an affine function of $t=\alpha^2$, so this maximum of finitely many affine functions is affine on $(0,\alpha_0^2)$ for some $\alpha_0\leq\alpha_1$.
Let $\alpha,\alpha'<\alpha_0$.
The affine function $t\mapsto\nu_{\sqrt t,\beta}(F^{\max}_{\alpha'})$ is bounded above by $\nu^+_{\sqrt t,\beta}(F)$ and equal to it at $t=\alpha'^2$, hence they coincide on $(0,\alpha_0^2)$.
So $F^{\max}_{\alpha'}$ attains the maximum at $\alpha$ and is contained in $F^{\max}_\alpha$; by symmetry they are equal.

\emph{Step 3: the limit slope.}
For every nonzero $G\subset F$ we have
\[
\nu_{0,\beta}(G)=\lim_{\alpha\to0}\nu_{\alpha,\beta}(G)\leq\lim_{\alpha\to0}\nu_{\alpha,\beta}(F^{\max})=\nu_{0,\beta}(F^{\max}).
\]
Hence $\nu_{0,\beta}(F^{\max})=\nu_{0,\beta}^+(F)$, and in particular $\nu_{0,\beta}(G)\leq\nu_{0,\beta}(F^{\max})$ for every $G\subset F^{\max}$.
\end{proof}

The statement for the last factor is dual.
We give the modifications of the proof instead of deducing it by means of the duality functor ${}^\vee[1]$, because the bounds on the ranks are not symmetric.

\begin{lem}[Last factor]\label{lem:darrerFactor}
Let $\beta\in\bR\setminus\bQ$, $F\in\Coh^\beta(A)$ with $x_\beta(F)>0$ and $\nu_{0,\beta}^-(F)<0$.
Then there are $\alpha_0>0$ and a quotient $F\twoheadrightarrow F^{\min}$ such that $F^{\min}_\alpha=F^{\min}$ for all $0<\alpha<\alpha_0$.
Moreover $\nu_{0,\beta}(F^{\min})=\nu_{0,\beta}^-(F)$, and $F^{\min}$ is $Z_{0,\beta}$-semistable.
\end{lem}

\begin{proof}
The proof of \autoref{lem:primerFactor} applies to quotients, with the following changes in Step~1.
Choose a quotient $Q_0$ of $F$ with $x_\beta(Q_0)>0$ and $\nu_{\alpha,\beta}(Q_0)\leq-c_0<0$ for $0<\alpha\leq\alpha_1\leq1$, so that $\nu^-_{\alpha,\beta}(F)\leq-c_0$.
Let $(r,x,s)$ be the values on $Q=F^{\min}_\alpha$, and $h_0=\rk \cH^0(F)$.
Then $0<x\leq x_\beta(F)$ and $r\leq h_0$, and $\nu_{\alpha,\beta}(Q)\leq-c_0$ reads $s\leq-2dc_0x+d\alpha^2r$.
If $r<0$, then $s<0$, and \autoref{lem:coordenades}.\eqref{lem:coordenades:c} gives $|s|\leq d\,x^2/|r|\leq d\,x_\beta(F)^2$ and $-c_0\geq\nu_{\alpha,\beta}(Q)>s/2d\,x\geq-x/2|r|$, so $|r|<x_\beta(F)/2c_0$.
If $r\geq0$, then $s\leq dh_0$; moreover the kernel $K$ of $F\twoheadrightarrow Q$ satisfies $\ch_2^\beta(K)\leq c_F+d\,\rk(K)\leq c_F+d\,\rk(F)$ by \autoref{lem:partPositiva}, so $s\geq\ch_2^\beta(F)-c_F-d\,\rk(F)$.
In Step~2 maxima are replaced by minima, and we use that every quotient attaining the minimum is a quotient of $F^{\min}_\alpha$; in Step~3 the inequalities are reversed.
\end{proof}

\section{Limit filtrations at irrational points}\label{sec:limit}

In this section we prove parts \eqref{thm:limit:a} and \eqref{thm:limit:b} of \autoref{thm:limit}.
We keep $\beta$ irrational and iterate the two lemmas of \autoref{sec:factors}.

Let $F\in\Coh^\beta(A)$ and put $F_0=T_0(F)$.
If $F_{j-1}\neq F$ and $\nu_{0,\beta}^+(F/F_{j-1})>0$, let $F_j\subset F$ be the preimage of the subobject $(F/F_{j-1})^{\max}$ given by \autoref{lem:primerFactor}, and $E_j=F_j/F_{j-1}$; otherwise stop.
This is the \emph{top chain} $F_0\subset F_1\subset F_2\subset\cdots$ of $F$.
Dually, put $F^0=F$; if $x_\beta(F^{j-1})>0$ and $\nu_{0,\beta}^-(F^{j-1})<0$, let $F^j$ be the kernel of $F^{j-1}\twoheadrightarrow (F^{j-1})^{\min}$ given by \autoref{lem:darrerFactor}, and $Q_j=F^{j-1}/F^j$; otherwise stop.
This is the \emph{bottom chain} $F=F^0\supset F^1\supset F^2\supset\cdots$.
The definition of $F_j$ uses that $T_0(F/F_{j-1})=0$, and that of $F^j$ that $x_\beta(F^{j-1})>0$; the first fact is part of the inductive proof of \autoref{prop:cadenes}.\eqref{prop:cadenes:a} below, so the chains and that statement are constructed together, one step at a time.

A priori both chains could be infinite, built from semistable objects whose slopes $\nu_{0,\beta}$ tend to zero.
The point of the next proposition is that the terms of both chains are steps of the HN filtration of $F$ for $\alpha$ small, so that \autoref{prop:longitud} excludes this.

\begin{prop}\label{prop:cadenes}
Let $\beta\in\bR\setminus\bQ$ and $F\in\Coh^\beta(A)$.
\begin{enumerate}[{\rm (a)}]
\item\label{prop:cadenes:a} For every $n$ there is $\alpha_n>0$ such that, for $0<\alpha<\alpha_n$, the HN filtration of $F$ with respect to $\sigma_{\alpha,\beta}$ begins with $F_0\subset F_1\subset\cdots\subset F_n$ and ends with $F^n\subset\cdots\subset F^1\subset F$ (as far as these are defined).
In particular $F_n\subset F^m$ for all $n,m$, the objects $E_j$ and $Q_j$ are $Z_{0,\beta}$-semistable, and
\[
\nu_{0,\beta}(E_1)\geq\nu_{0,\beta}(E_2)\geq\cdots>0>\cdots\geq\nu_{0,\beta}(Q_2)\geq\nu_{0,\beta}(Q_1).
\]
\item\label{prop:cadenes:b} Both chains are finite: if they stop at $F_k$ and at $F^l$, then $k+l\leq\frac12\ext^1(F,F)$.
\item\label{prop:cadenes:c} We have $\ch_2^\beta(G')\leq0$ for every subobject $G'$ of $F/F_k$, $\ch_2^\beta(Q')\geq0$ for every quotient $Q'$ of $F^l$, and $\ch_2^\beta(G)\leq\ch_2^\beta(F_k)$ for every subobject $G$ of $F$.
\item\label{prop:cadenes:d} The object $N=F^l/F_k$ satisfies $T_0(N)=0$ and $\ch_2^\beta(N)=0$, and $\ch_2^\beta(G)\leq0$ for every subobject $G\subset N$.
\end{enumerate}
\end{prop}

\begin{proof}
\eqref{prop:cadenes:a} We argue by induction on $j$.
Assume that $F_0\subset\cdots\subset F_{j-1}$ is the beginning of the HN filtration of $F$ for $\alpha$ small.
Then the HN factors of $F/F_{j-1}$ have phase less than one, so $T_0(F/F_{j-1})=0$ and \autoref{lem:primerFactor} applies: for $\alpha$ small $F_j/F_{j-1}$ is the first HN factor of $F/F_{j-1}$, hence $F_j$ is the next step of the HN filtration of $F$.
The same argument with \autoref{lem:darrerFactor} works at the other end, since the HN filtration of a step $F^{j-1}$ is the truncation of that of $F$.
For $\alpha$ small we have $\nu_{\alpha,\beta}(E_n)>0>\nu_{\alpha,\beta}(Q_m)$, because the limits $\nu_{0,\beta}(E_n)=\nu_{0,\beta}^+(F/F_{n-1})$ and $\nu_{0,\beta}(Q_m)=\nu_{0,\beta}^-(F^{m-1})$ are nonzero, so the step $F_n$ comes before $F^m$ (for $n=0$, because $F_0$ has phase one).
The inequalities between the slopes $\nu_{0,\beta}$ are the limits of the strict inequalities between the slopes $\nu_{\alpha,\beta}$ of the HN factors.

\eqref{prop:cadenes:b} By \eqref{prop:cadenes:a}, for every $n$ and $m$ for which they are defined, $E_1,\dots,E_n$ and $Q_m,\dots,Q_1$ are $n+m$ different HN factors of $F$ with respect to $\sigma_{\alpha,\beta}$, for $\alpha$ small.
So $n+m\leq\frac12\ext^1(F,F)$ by \autoref{prop:longitud}.

\eqref{prop:cadenes:c} The top chain stops when $F_k=F$ or $\nu_{0,\beta}^+(F/F_k)\leq0$, and every nonzero subobject of $F/F_k$ has $x_\beta>0$; this is the first statement.
The bottom chain stops when $x_\beta(F^l)=0$ or $\nu_{0,\beta}^-(F^l)\geq0$, and a quotient with $x_\beta=0$ is a sheaf of finite length, with $\ch_2^\beta\geq0$; this is the second one.
Let $G\subset F$.
Then $G/(G\cap F_k)\subset F/F_k$ has $\ch_2^\beta\leq0$.
On the other hand, for $\alpha$ small all the HN factors of $F_k$ have phase larger than $\frac12$, so the same holds for its quotient $F_k/(G\cap F_k)$, which therefore has $\ch_2^\beta-d\alpha^2\rk\geq0$; letting $\alpha\to0$, we get $\ch_2^\beta(G\cap F_k)\leq\ch_2^\beta(F_k)$.
Adding, $\ch_2^\beta(G)\leq\ch_2^\beta(F_k)$.

\eqref{prop:cadenes:d} We have $F_k\subset F^l$ by \eqref{prop:cadenes:a}, and $N$ is a subobject of $F/F_k$ and a quotient of $F^l$.
So $T_0(N)=0$, $\ch_2^\beta(N)\leq0$ and $\ch_2^\beta(N)\geq0$ by \eqref{prop:cadenes:c}, and the subobjects of $N$ are subobjects of $F/F_k$.
\end{proof}

It remains to understand the middle object $N$, which has tilt slope $\nu_{0,\beta}=0$.
The next lemma says that it vanishes unless $\beta$ is a quadratic irrational, and that otherwise it is already semistable for $\alpha$ small.
The idea is that the first HN factor of $N$ has $\ch_2^\beta$ in an interval $[-C\alpha^2,0]$ and bounded class, and that $0$ is isolated in the set of values of $\ch_2^\beta$ on a finite set of classes.

\begin{lem}[Slope zero]\label{lem:pendentZero}
Let $\beta\in\bR\setminus\bQ$ and $N\in\Coh^\beta(A)$ be a nonzero object with $T_0(N)=0$ and $\ch_2^\beta(N)=0$, such that $\ch_2^\beta(G)\leq0$ for every subobject $G\subset N$.
Then $\beta$ is a quadratic irrational, and $N$ is $\sigma_{\alpha,\beta}$-semistable for all sufficiently small $\alpha>0$.
\end{lem}

\begin{proof}
By \autoref{lem:coordenades}.\eqref{lem:coordenades:a} we have $x_\beta(N)>0$, so $v_L(N)=(r_N,\ell_N,s_N)$ is nonzero, and $s_N-\beta\ell_N+d\beta^2r_N=0$.
Since $\beta$ is irrational, it is a quadratic irrational and $(d\,r_N,-\ell_N,s_N)$ is proportional to the coefficients of its minimal polynomial.
For the same reason, every $u\in\bZ^3$ with $\ch_2^\beta(u)=0$ is a rational multiple of $v_L(N)$.

Let $0<\alpha\leq1$ and let $E=N^{\max}_\alpha$ be the first HN factor of $N$, with values $(r,x,s)$ of $(\rk,x_\beta,\ch_2^\beta)$.
Put $h=\rk \cH^{-1}(N)$.
By hypothesis $s\leq0$, and by \autoref{lem:coordenades}.\eqref{lem:coordenades:b} we have $0<x\leq x_\beta(N)$ and $r\geq-h$.
Since $\ch_2^\beta(N)=0$, the inequality $\nu_{\alpha,\beta}(E)\geq\nu_{\alpha,\beta}(N)$ reads
\[
s\ \geq\ d\alpha^2\Bigl(r-r_N\,\frac{x}{x_\beta(N)}\Bigr).
\]
Together with $s\leq0$ this gives $r\leq r_N\,x/x_\beta(N)\leq|r_N|$, and then $0\geq s\geq-d\alpha^2(h+|r_N|)$.
So $(r,x,s)$ lies in a bounded set which does not depend on $\alpha\in(0,1]$, and by \autoref{lem:coordenades}.\eqref{lem:coordenades:d} the class of $E$ lies in a finite set $\cS$.
Let $\epsilon>0$ be such that no $u\in\cS$ has $-\epsilon<\ch_2^\beta(u)<0$.
If $d\alpha^2(h+|r_N|)<\epsilon$, then $s=0$, so the class of $E$ is a rational multiple of $v_L(N)$ and $\nu_{\alpha,\beta}(E)=\nu_{\alpha,\beta}(N)$.
Thus the largest slope of a subobject of $N$ is the slope of $N$, that is, $N$ is $\sigma_{\alpha,\beta}$-semistable.
\end{proof}

\begin{proof}[Proof of \autoref{thm:limit}.\eqref{thm:limit:a} and \eqref{thm:limit:b}]
By \autoref{prop:cadenes}.\eqref{prop:cadenes:b} both chains are finite; let $N=F^l/F_k$.
By \autoref{prop:cadenes}.\eqref{prop:cadenes:a}, for $\alpha$ small the HN filtration of $F$ begins with $F_0\subset\cdots\subset F_k$ and ends with $F^l\subset\cdots\subset F$, and between $F_k$ and $F^l$ it is induced by the HN filtration of $N$.
If $N\neq0$, then $N$ is semistable for $\alpha$ small by \autoref{prop:cadenes}.\eqref{prop:cadenes:d} and \autoref{lem:pendentZero}.
So
\begin{equation}\label{eqn:filtracioLimit}
F_0\subset F_1\subset\cdots\subset F_k\subset F^l\subset\cdots\subset F^1\subset F
\end{equation}
is the HN filtration of $F$ with respect to $\sigma_{\alpha,\beta}$ for all sufficiently small $\alpha$, and the number of its factors is bounded by \autoref{prop:longitud}.
This proves \eqref{thm:limit:a}.

The factors $E_j$ and $Q_j$ are $Z_{0,\beta}$-semistable by \autoref{prop:cadenes}.\eqref{prop:cadenes:a}, and so is $N$, because its subobjects have $\ch_2^\beta\leq0$, that is, $\nu_{0,\beta}\leq0=\nu_{0,\beta}(N)$.
Assume that two factors $N'$, $N''$ of \eqref{eqn:filtracioLimit} with $x_\beta>0$ have the same slope $\nu_{0,\beta}$, and let $u'$, $u''$ be their classes.
Then $Z_{0,\beta}(u'-\lambda u'')=0$ for some $\lambda>0$.
The kernel of $Z_{0,\beta}$ on $\bR^3$ is spanned by $k(0,\beta)=(1,2d\beta,d\beta^2)$.
If $u'$ and $u''$ were proportional, we would have $\nu_{\alpha,\beta}(N')=\nu_{\alpha,\beta}(N'')$ for every $\alpha$, which is impossible for two HN factors.
So $k(0,\beta)$ lies in the rational plane spanned by $u'$ and $u''$, and $\beta$ satisfies a nonzero rational equation of degree at most two; hence $\beta$ is quadratic.
Finally, an extension of two $Z_{0,\beta}$-semistable objects of the same slope is $Z_{0,\beta}$-semistable, so after merging the consecutive factors with the same $\nu_{0,\beta}$ the filtration \eqref{eqn:filtracioLimit} becomes a HN filtration for $Z_{0,\beta}$.
This proves \eqref{thm:limit:b}.
\end{proof}

Note that, by \autoref{prop:cadenes}.\eqref{prop:cadenes:c}, the supremum of $\ch_2^\beta(G)$ over the subobjects $G\subset F$ is attained by $F_k$.
We end this section with two remarks on the hypotheses.

\begin{rem}[Rational points]\label{rem:racionals}
For $\beta\in\bQ$ the function $x_\beta$ vanishes on the objects $K[1]$, with $K$ a $\mu_L$-semistable sheaf of slope $\beta$, so \autoref{lem:coordenades}.\eqref{lem:coordenades:a} fails.
On an abelian surface some of these objects lie in the kernel of $Z_{0,\beta}$ for every rational $\beta$, namely the shifts of the simple semihomogeneous bundles $G$ with $c_1(G)=\beta\rk(G)L$ (\autoref{subsec:semihomogenis}), so $Z_{0,\beta}$ is not a stability function.
This is why \cite[Section~4]{LahozRojas:ChernDegree} needs weak limit filtrations.
We do not know whether every object of $\Coh^\beta(A)$ admits a Bridgeland limit HN filtration at a rational $\beta$; this is \cite[Theorem~B]{LahozRojas:ChernDegree} for objects without HN factors of slope zero.
%\autoref{prop:longitud} holds for every $\beta$, and might simplify that part of \cite{LahozRojas:ChernDegree} for abelian surfaces.
\end{rem}

\begin{rem}[Other surfaces]\label{rem:altresSuperficies}
Let $(X,L)$ be a polarized surface in the setting of \cite{LahozRojas:ChernDegree}.
The results of \autoref{sec:factors}, parts \eqref{prop:cadenes:a}, \eqref{prop:cadenes:c} and \eqref{prop:cadenes:d} of \autoref{prop:cadenes}, and \autoref{lem:pendentZero} hold on $X$ with the same proofs.
Hence an object of $\Coh^\beta(X)$, with $\beta$ irrational, admits a Bridgeland limit HN filtration at $\beta$ if and only if its two chains are finite.
The same holds for \autoref{prop:costats}, whose proof does not use \autoref{prop:longitud}.
\end{rem}

\section{Local expressions at irrational points}\label{sec:ExprLocal}

In this section we turn the limit filtrations of \autoref{sec:limit} into polynomial expressions for the Chern degree functions on both sides of an irrational point, and we prove \autoref{thm:principal}.
By \autoref{lem:chdLimit}, the value of $\chd^0_{F,L}$ at a rational point $-\beta$ close to $-\beta_0$ is the limit of $-\re Z_{\alpha,\beta}$ of the positive part of $F$ as $\alpha\to0$.
So we have to control the HN filtrations of $F$ at the points $(\alpha,\beta)$ with $\beta$ close to $\beta_0$ and $\alpha$ small with respect to $|\beta-\beta_0|$.
The picture to keep in mind is that of the semicircular walls through the boundary point $(0,\beta_0)$: a limit factor $E$ of positive slope is semistable on the region to the left of $\beta_0$ swept by its walls, and on the right it may be destabilized, but only by objects whose slopes $\nu_{0,\beta_0}$ coincide with that of $E$.
In both cases the sign of the slopes is preserved, and this is what the local expressions need.

\begin{defn}\label{defn:regio}
Let $\beta_0\in\bR$.
A set $S\subset\set{(\alpha,\beta)\mid\alpha>0}$ is a \emph{left region} (resp.~a \emph{right region}) at $\beta_0$ if there is $\epsilon>0$ such that for every $\beta\in(\beta_0-\epsilon,\beta_0)$ (resp.~$\beta\in(\beta_0,\beta_0+\epsilon)$) there is $\eta>0$ with $(\alpha,\beta)\in S$ for all $0<\alpha<\eta$.
\end{defn}

The intersection of finitely many left (resp.~right) regions is a left (resp.~right) region, and the intersection of a neighbourhood of $(0,\beta_0)$ in $\bR^2$ with the upper half-plane is both a left and a right region.

The first lemma concerns a vertical segment, where the heart does not change.
Both parts are standard, and we record them in the form we need.

\begin{lem}\label{lem:vertical}
Let $\beta\in\bR$, $E\in\Coh^\beta(A)$ and $\alpha_1>0$.
\begin{enumerate}[{\rm (a)}]
\item\label{lem:vertical:a} If an object $G\in\Coh^\beta(A)$ is $\sigma_{\alpha,\beta}$-semistable for a sequence of values of $\alpha$ converging to $\alpha_1$, then it is $\sigma_{\alpha_1,\beta}$-semistable.
\item\label{lem:vertical:b} There is $\delta>0$ such that the HN filtration of $E$ with respect to $\sigma_{\alpha,\beta}$ is the same for all $\alpha\in(\alpha_1-\delta,\alpha_1)$, and the same for all $\alpha\in(\alpha_1,\alpha_1+\delta)$.
\end{enumerate}
\end{lem}

\begin{proof}
\eqref{lem:vertical:a} The heart $\Coh^\beta(A)$ does not depend on $\alpha$, and for every nonzero object $S$ of it the phase $\phi_{\alpha,\beta}(S)\in(0,1]$ is a continuous function of $\alpha>0$, because $Z_{\alpha,\beta}(S)\neq0$ depends continuously on $\alpha$.
So the inequalities $\phi_{\alpha,\beta}(S)\leq\phi_{\alpha,\beta}(G)$, for the nonzero subobjects $S\subset G$, pass to the limit.

\eqref{lem:vertical:b} By the local finiteness of walls for a fixed object \cite[Section~9]{Bridgeland:K3Surfaces}, %\cite[Proposition~3.3]{BayerMacri:LocalP2},
only finitely many walls for $E$ meet the compact segment $\set\beta\times[\alpha_1/2,2\alpha_1]$, and the HN filtration of $E$ is constant on each connected component of the complement of these walls in the segment.
\end{proof}

The next proposition is the main step in the proof of \autoref{thm:limit}.\eqref{thm:limit:c}.
It describes, on both sides of an irrational point, the HN filtrations of an object which is semistable along the vertical ray, for instance a factor of a Bridgeland limit HN filtration.

\begin{prop}\label{prop:costats}
Let $\beta_0$ be an irrational number, let $\alpha_0>0$, and let $E\in\Coh^{\beta_0}(A)$ be a nonzero object with $x_{\beta_0}(E)>0$ which is $\sigma_{\alpha,\beta_0}$-semistable for every $\alpha\in(0,\alpha_0)$.
Let $\nu_0=\nu_{0,\beta_0}(E)$.
Then there are a left region $R$ and a right region $R'$ at $\beta_0$ such that the following hold.
\begin{enumerate}[{\rm (a)}]
\item\label{prop:costats:a} If $\nu_0\neq0$, then for every $(\alpha,\beta)\in R\cup R'$ all the HN factors of $E$ with respect to $\sigma_{\alpha,\beta}$ have slope $\nu_{\alpha,\beta}$ of the same sign as $\nu_0$.
\item\label{prop:costats:b} If $\nu_0=0$, then $E$ is $\sigma_{\alpha,\beta}$-semistable for every $(\alpha,\beta)\in R\cup R'$, with $\nu_{\alpha,\beta}(E)>0$ on $R$ and $\nu_{\alpha,\beta}(E)<0$ on $R'$.
\end{enumerate}
\end{prop}

At a rational point $\beta_0$, the analogous statements are the existence of right weak limit HN filtrations for objects with $\nu^+_{0,\beta_0}<0$ and for semistable objects of positive slope \cite[Lemmas~4.9 and~4.10]{LahozRojas:ChernDegree}, proved with similar wall arguments, and the vanishing of $\chd^0$ on one side of a semistable object of slope zero \cite[Proposition~4.17]{LahozRojas:ChernDegree}; \cite[Remark~4.19]{LahozRojas:ChernDegree} indicates how they adapt to an irrational $\beta_0$, on the side $\beta>\beta_0$.
\autoref{prop:costats} treats both sides at once.

\begin{figure}[ht]
\centering
\begin{tikzpicture}[scale=2.7]
\fill[gray!12] (2,0) arc (0:180:1) -- cycle;
\draw[->] (-0.35,0)--(2.55,0) node[below]{$\beta$};
\draw[very thick] (2,0) arc (0:180:1);
\draw[thin,->] (-0.3,0.95) node[left]{$W_0$}--(0.38,0.79);
\draw[thin] (2.1,0) arc (0:180:1.075);
\draw[thin] (2.04,0) arc (0:180:1.03);
\draw[thin,dashed] (1.9,0) arc (0:180:0.925);
\draw[thin,dashed] (1.8,0) arc (0:180:0.85);
\draw[very thick] (2,0)--(2,1.15) node[above]{$V$};
\draw[dotted] (1.9,0.8)--(2.25,0.8) node[right]{\small $\alpha_0$};
\fill (1.5,0.866) circle (0.02);
\node[left] at (1.49,0.87) {\small $q$};
\draw[thick,gray] (1.5,0.72)--(1.5,0.85);
\draw[very thin,gray] (1.5,0)--(1.5,0.72);
\fill (0,0) circle (0.015) node[below]{\small $b_0$};
\fill (2,0) circle (0.015) node[below]{\small $\beta_0$};
\node[below] at (1.5,0) {\small $\beta_q$};
\node at (1.0,0.35) {$D_0$};
\draw[thin,->] (2.35,0.25) node[right]{\small walls of $v$ through $R'$}--(2.03,0.3);
\draw[thin,->] (0.55,0.15) node[left]{\small $C_{u_i}(Q)$}--(0.95,0.6);
\end{tikzpicture}
\caption{\small The proof of \autoref{prop:costats} when $\nu_0<0$. %(the case $\nu_0>0$ is symmetric).
$E$ is semistable on the vertical ray $V$ below $\alpha_0$, and the walls of $v=v_L(E)$ through the points of the right region $R'$ cross $V$ below $\alpha_0$, so $E$ is semistable on $R'$.
On the left, $E$ is semistable at the point $q$ of the wall $W_0$ through $(0,\beta_0)$; its HN factors just below $q$ are aligned with $E$ along $W_0$, and they are semistable on the semicircles $C_{u_i}(Q)$, nested inside $W_0$, through the points $Q$ of the half-disc $D_0$ close to $(0,\beta_0)$.}\label{fig:costats}
\end{figure}
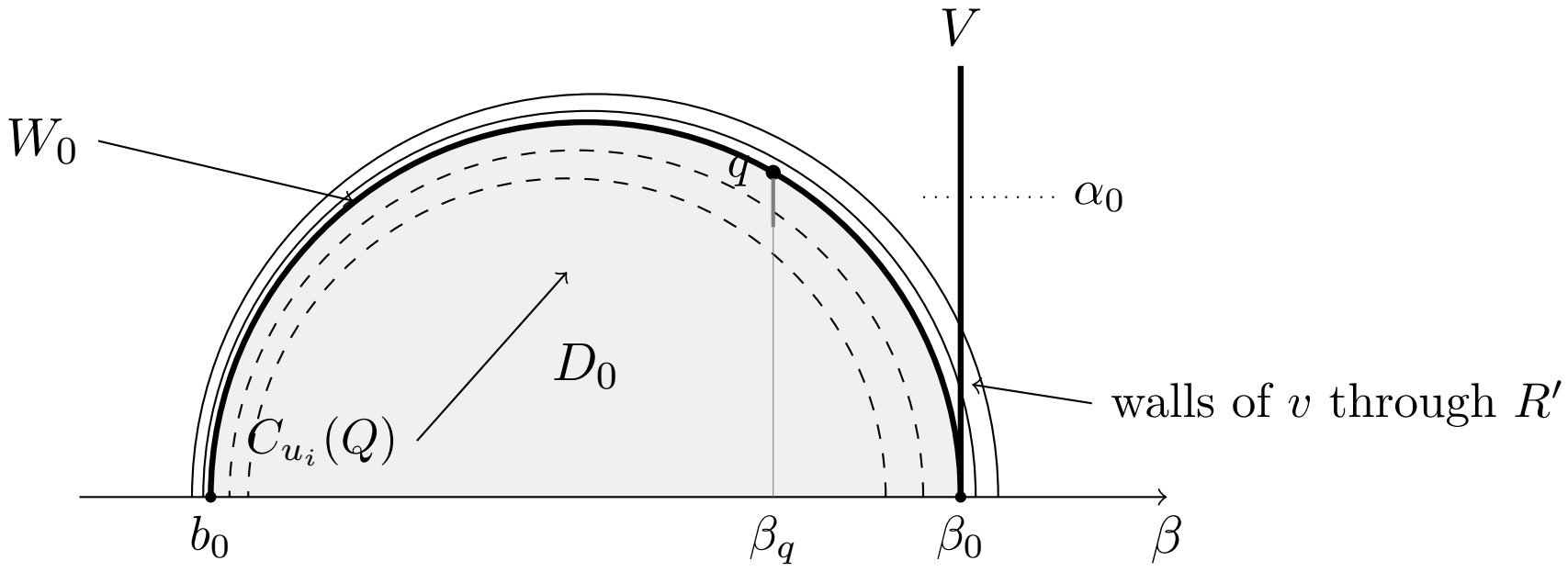

The proof is summarized in \autoref{fig:costats}.

\begin{proof}
Let $v=v_L(E)$, and let $V=\set{(\alpha,\beta_0)\mid0<\alpha<\alpha_0}$.
Since $E\in\Coh^{\beta_0}(A)$ and $\beta_0$ is irrational, $E\in\Coh^\beta(A)$ for all $\beta$ in a neighbourhood of $\beta_0$, and we only consider such $\beta$, with moreover $x_\beta(v)>0$.
The basic observation is the following.
\begin{claim}
If $Q$ is a point such that $C_v(Q)$ meets $V$, then $E$ is $\sigma_Q$-semistable.
\end{claim}
Indeed, if $P\in C_v(Q)\cap V$, then $C_v(Q)=C_v(P)$ by \autoref{lem:murs}.\eqref{lem:murs:a}, and $E$ is semistable along $C_v(P)$ by \autoref{thm:Bertram}.
Recall also that, as $Q\to(0,\beta)$, the semicircle $C_v(Q)$ converges to $C_v(0,\beta)$, which has centre $\beta+\nu_{0,\beta}(v)$ and radius $|\nu_{0,\beta}(v)|$.

\emph{Step 1: the case $\nu_0=0$.}
Then $\beta_0$ is a root of $\ch_2^\beta(v)$, so $\odisc(v)>0$.
Since $\frac{d}{d\beta}\ch_2^\beta(v)=-L\cdot\ch_1^\beta(v)=-2d\,x_\beta(v)$, the derivative of $\ch_2^\beta(v)$ at $\beta_0$ is negative.
Hence the function $\varphi(a)=a+2\nu_{0,a}(v)$ is smooth near $\beta_0$, with $\varphi(\beta_0)=\beta_0$ and $\varphi'(\beta_0)=-1$, so it is decreasing on an interval $J$ around $\beta_0$.
As $Q\to(0,\beta_0)$, the semicircle $C_v(Q)$ shrinks to the point $\beta_0$, so for $Q$ close to $(0,\beta_0)$ its end points $a_Q<b_Q$ lie in $J$, and $b_Q=\varphi(a_Q)$ by \autoref{lem:murs}.\eqref{lem:murs:b}.
If $a_Q\geq\beta_0$, then $b_Q=\varphi(a_Q)\leq\beta_0\leq a_Q$, which is absurd; so $a_Q<\beta_0<b_Q$.
Therefore $C_v(Q)$ meets the line $\beta=\beta_0$ at height $\bigl((\beta_0-a_Q)(b_Q-\beta_0)\bigr)^{1/2}$, which tends to $0$, and by the claim $E$ is semistable on a neighbourhood of $(0,\beta_0)$ in the upper half-plane.
Finally, $\ch_2^\beta(v)>0$ for $\beta\in(\beta_0-\epsilon,\beta_0)$ and $\ch_2^\beta(v)<0$ for $\beta\in(\beta_0,\beta_0+\epsilon)$, so for each such $\beta$ the slope $\nu_{\alpha,\beta}(E)=(\ch_2^\beta(v)-d\alpha^2\rk(v))/2d\,x_\beta(v)$ has the sign of $\ch_2^\beta(v)$ for $\alpha$ small.
So the points $(\alpha,\beta)$ of this neighbourhood with $\beta<\beta_0$ (resp.~$\beta>\beta_0$) and $\alpha$ small form a left region $R$ (resp.~a right region $R'$) as in \eqref{prop:costats:b}.

From now on $\nu_0\neq0$.
By symmetry we only treat the case $\nu_0<0$; the case $\nu_0>0$ is obtained by exchanging left and right.

\emph{Step 2: the right side, where $E$ stays semistable.}
For $\beta>\beta_0$ close to $\beta_0$, the semicircle $C_v(0,\beta)$ has end points $\beta+2\nu_{0,\beta}(v)<\beta_0<\beta$, by continuity.
So it meets the line $\beta'=\beta_0$ at height $h(\beta)=\bigl((\beta-\beta_0)(\beta_0-\beta-2\nu_{0,\beta}(v))\bigr)^{1/2}$, which tends to $0$ as $\beta\to\beta_0$.
Choose $\epsilon>0$ such that $0<h(\beta)<\alpha_0$ and $\nu_{0,\beta}(v)<0$ for $\beta\in(\beta_0,\beta_0+\epsilon)$.
For such a $\beta$, by continuity in $\alpha$, the semicircle $C_v(\alpha,\beta)$ meets the line $\beta'=\beta_0$ at a height in $(0,\alpha_0)$ and $\nu_{\alpha,\beta}(v)<0$ for all $\alpha$ smaller than some $\eta>0$.
By the claim, $E$ is semistable at these points, with negative slope.
This gives the right region $R'$ in \eqref{prop:costats:a}.

Let $W_0=C_v(0,\beta_0)$ be the semicircle with end points $\beta_0$ and $b_0=\beta_0+2\nu_0<\beta_0$.

\emph{Step 3: the left side.}
Here $E$ can be unstable, and we show that its HN factors have the same limit slope $\nu_0$ as $E$.
Since $b_0-\beta_0=2\nu_0$, a direct computation and the Bogomolov inequality $\odisc(v)\geq0$ give
\[
x_{b_0}(v)=x_{\beta_0}(v)-2\nu_0\rk(v)=\frac{d\,x_{\beta_0}(v)^2-\rk(v)\ch_2^{\beta_0}(v)}{d\,x_{\beta_0}(v)}=\frac{\odisc(v)}{4d^2x_{\beta_0}(v)}\geq0,
\]
so $x_\beta(v)>0$ for $\beta\in(b_0,\beta_0]$.
Fix $\beta_q\in(b_0,\beta_0)$ and let $q=(\alpha_q,\beta_q)$ be the point of $W_0$ above it.

\emph{Step 3a: $E$ is $\sigma_q$-semistable.}
Let $P_n=(\alpha_q+1/n,\beta_q)$, which lies outside the half-disc bounded by $W_0$.
By \autoref{lem:murs}, $C_v(q)=W_0$, so $C_v(P_n)\neq W_0$ and the two semicircles are disjoint.
Two disjoint semicircles whose diameters both contain $\beta_q$ are nested, so $C_v(P_n)$, which passes through $P_n$ above $\beta_q$, encloses $W_0$; it does not end at $\beta_0$, since otherwise it would be $C_v(0,\beta_0)=W_0$ by \autoref{lem:murs}.\eqref{lem:murs:b}.
So its end points $a_n<c_n$ satisfy $a_n\leq b_0<\beta_0<c_n$, and they converge to $b_0$ and $\beta_0$ because $C_v(P_n)\to C_v(q)$.
Hence $C_v(P_n)$ meets the line $\beta=\beta_0$ at a height which tends to $0$, and $E$ is $\sigma_{P_n}$-semistable for $n\gg0$ by the claim.
By \autoref{thm:Bertram}, $E\in\Coh^{\beta_q}(A)$, and $E$ is $\sigma_q$-semistable by \autoref{lem:vertical}.\eqref{lem:vertical:a}.

\emph{Step 3b: the HN factors of $E$ just below $q$ are aligned with $E$ along $W_0$.}
By \autoref{lem:vertical}.\eqref{lem:vertical:b}, there is $\delta>0$ such that the HN filtration of $E$ with respect to $\sigma_{\alpha,\beta_q}$ is the same for all $\alpha\in(\alpha_q-\delta,\alpha_q)$; let $F_1,\dots,F_m$ be its factors and $u_i=v_L(F_i)$.
They are $\sigma_q$-semistable by \autoref{lem:vertical}.\eqref{lem:vertical:a}.
They have $x_{\beta_q}>0$: only $F_1$ could have phase one, and then it would be a nonzero subobject of $E$ with $x_{\beta_q}=0$, which is impossible because $E$ is $\sigma_q$-semistable with $x_{\beta_q}(v)>0$.
Taking limits, $\nu_q(F_1)\geq\dots\geq\nu_q(F_m)$, while $\nu_q(F_1)\leq\nu_q(E)\leq\nu_q(F_m)$ because $E$ is $\sigma_q$-semistable; so all these slopes are equal.
It follows that $Z_Q(u_i)$ and $Z_Q(v)$ are $\bR$-proportional for every $Q\in W_0$: this is clear if $u_i$ is proportional to $v$, and otherwise $q\in W(v,u_i)$, so $W(v,u_i)=C_v(q)=W_0$ by \autoref{lem:murs}.
The ratio is continuous and nonzero on $W_0$, hence positive, since it is positive at $q$.
Letting $Q\to(0,\beta_0)$ along $W_0$ we get $Z_{0,\beta_0}(u_i)\in\bR_{\geq0}Z_{0,\beta_0}(v)$, and $Z_{0,\beta_0}(u_i)\neq0$ because $\beta_0$ is irrational.
Therefore
\begin{equation}\label{eqn:alineats}
x_{\beta_0}(u_i)>0\qquad\text{and}\qquad\nu_{0,\beta_0}(u_i)=\nu_0\qquad\text{for }i=1,\dots,m.
\end{equation}
In particular $C_{u_i}(0,\beta_0)=W_0$, and $C_{u_i}(q)=W_0$ by \autoref{lem:murs}.\eqref{lem:murs:b} applied to $u_i$, which is legitimate because $\odisc(u_i)\geq0$.

\emph{Step 3c: the factors $F_i$ are semistable near $(0,\beta_0)$ inside $W_0$.}
Let $D_0$ be the open half-disc bounded by $W_0$, and let $Q=(\alpha,\beta)\in D_0$ with $\beta$ close to $\beta_0$, so that $x_\beta(u_i)>0$ by \eqref{eqn:alineats}.
Since $C_{u_i}(Q)\neq W_0=C_{u_i}(q)$, the two semicircles are disjoint by \autoref{lem:murs}.\eqref{lem:murs:a}.
As $Q\to(0,\beta_0)$, the semicircle $C_{u_i}(Q)$ converges to $C_{u_i}(0,\beta_0)=W_0$; so for $Q$ close to $(0,\beta_0)$ its diameter contains $\beta_q$, it is enclosed by $W_0$ because it passes through $Q\in D_0$, and it meets the line $\beta'=\beta_q$ at a height in $(\alpha_q-\delta,\alpha_q)$.
At that point $F_i$ is semistable, so $F_i\in\Coh^\beta(A)$ and $F_i$ is $\sigma_Q$-semistable by \autoref{thm:Bertram} and \autoref{lem:murs}.\eqref{lem:murs:a}.

\emph{Step 3d: the order of the slopes.}
For $i\neq j$ the classes $u_i,u_j$ are not proportional, since $F_i,F_j$ have different slopes at the points of the segment $\set{\beta_q}\times(\alpha_q-\delta,\alpha_q)$.
By Step~3b, $Z_Q(u_i)$ and $Z_Q(u_j)$ are $\bR$-proportional for $Q\in W_0$, so $W(u_i,u_j)=C_{u_i}(q)=W_0$ by \autoref{lem:murs}.
Hence the function $f_{ij}(Q)=\im\bigl(Z_Q(u_i)\overline{Z_Q(u_j)}\bigr)$ does not vanish on the connected set $D_0$, and it has constant sign there.
Where $x_\beta(u_i),x_\beta(u_j)>0$ we have $f_{ij}=4d^2x_\beta(u_i)x_\beta(u_j)\bigl(\nu(u_i)-\nu(u_j)\bigr)$, so the order of the slopes of $u_1,\dots,u_m$ at the points of $D_0$ close to $(0,\beta_0)$ is the same as on the segment, namely $\nu_Q(u_1)>\dots>\nu_Q(u_m)$.

\emph{Conclusion.}
For $Q=(\alpha,\beta)\in D_0$ close to $(0,\beta_0)$, the objects $F_i$ are $\sigma_Q$-semistable objects of $\Coh^\beta(A)$ with strictly decreasing slopes, and $E\in\Coh^\beta(A)$.
The steps of the filtration of $E$ with factors $F_1,\dots,F_m$ are extensions of objects of $\Coh^\beta(A)$, hence lie in $\Coh^\beta(A)$, so this filtration is the HN filtration of $E$ with respect to $\sigma_Q$.
By \eqref{eqn:alineats}, $\nu_Q(u_i)\to\nu_0<0$ as $Q\to(0,\beta_0)$.
Since $D_0$ contains the points $(\alpha,\beta)$ with $\beta\in(b_0,\beta_0)$ and $\alpha$ small, we obtain the left region $R$ in \eqref{prop:costats:a}.
\end{proof}

When $\beta_0$ is not a quadratic irrational, \eqref{eqn:alineats} forces the classes $u_i$ to be proportional to $v$, as in the proof of \autoref{thm:limit}.\eqref{thm:limit:b}, so $m=1$ and $E$ is semistable on both sides.
For quadratic irrationals the factors $F_i$ can be non-trivial; their classes lie in the rational plane spanned by $k(0,\beta_0)$ and its conjugate, which is the orthogonal for $\langle\,,\rangle$ of the integral classes $u$ with $\ch_2^{\beta_0}(u)=0$.

We can now prove the last part of \autoref{thm:limit}.

\begin{proof}[Proof of \autoref{thm:limit}.\eqref{thm:limit:c}]
Let \eqref{eqn:filtracioLimit} be the limit filtration of $F$, with $N=F^l/F_k$.
Its factors are $F_0$, which is a sheaf of finite length, the objects $E_j$ with $\nu_{0,\beta}(E_j)>0$, the object $N$, which is zero or has $\nu_{0,\beta}(N)=0$, and the objects $Q_j$ with $\nu_{0,\beta}(Q_j)<0$; so $F^+=F_k$ and $F^{\geq}=F^l$.
Let $R$ and $R'$ be the intersections of the left and right regions, respectively, given by \autoref{prop:costats} for all the factors other than $F_0$.
We may assume that $F^+$, $F/F^+$, $F^{\geq}$ and $F/F^{\geq}$ lie in $\Coh^{\beta'}(A)$ for all the points $(\alpha',\beta')$ of $R\cup R'$, since they lie in $\Coh^\beta(A)$ and $\beta$ is irrational.

Let $(\alpha',\beta')\in R'$.
By \autoref{prop:costats}, all the HN factors of the objects $E_j$ have $\nu_{\alpha',\beta'}>0$, and those of $N$ and of the objects $Q_j$ have $\nu_{\alpha',\beta'}<0$; moreover $F_0$ has phase one.
So $F^+$ is an extension of objects whose HN factors have phase larger than $\frac12$, and $F/F^+$ of objects whose HN factors have phase smaller than $\frac12$.
Hence $F^+$ is the step $F^>_{\alpha'}$ of the HN filtration of $F$ with respect to $\sigma_{\alpha',\beta'}$ whose factors have phase larger than $\frac12$, and by \autoref{lem:partPositiva}
\[
\Phi_F(\alpha',\beta')=\ch_2^{\beta'}(F^+)-d\alpha'^2\rk(F^+).
\]
For every rational $\beta'\in(\beta,\beta+\epsilon)$ this holds for all small $\alpha'$, and \autoref{lem:chdLimit} gives $\chd^0_{F,L}(-\beta')=\ch_2^{\beta'}(F^+)$.
Both sides are continuous functions of $\beta'$, by \autoref{thm:LR}.\eqref{thm:LR:a}, so $\chd^0_{F,L}(x)=\ch_2^{-x}(F^+)$ for $x\in(-\beta-\epsilon,-\beta]$.
On $R$ the same argument applies with $F^{\geq}$ in place of $F^+$, because $N$ now has positive slope, and gives the expression on $[-\beta,-\beta+\epsilon)$.
Since $\chd^0_{F,L}=h^0_{F,L}$ by \autoref{thm:LR}.\eqref{thm:LR:c}, this is the statement of \autoref{thm:limit}.\eqref{thm:limit:c}.
\end{proof}

The two expressions differ by the polynomial $\ch_2^{-x}(N)$, which vanishes at $x=-\beta$.
The next corollary computes the resulting corner; it is the analogue at irrational points of \cite[Proposition~C]{LahozRojas:ChernDegree}.

\begin{cor}\label{cor:salt}
Let $\beta$ be an irrational number.
\begin{enumerate}[{\rm (a)}]
\item\label{cor:salt:a} Let $F\in\Coh^\beta(A)$, and let $N=F^{\geq}/F^+$ be the factor of slope zero of its limit filtration.
The right and left derivatives of $\chd^0_{F,L}$ at $-\beta$ differ by $L\cdot\ch_1^\beta(N)\geq0$, and the same holds for $\chd^1_{F,L}$.
Hence $-\beta$ is a critical point of these functions if and only if $N\neq0$, and then they are not differentiable at $-\beta$.
\item\label{cor:salt:b} Let $E\in\Db(A)$ and $k\in\bZ$.
Then $-\beta$ is a critical point of $\chd^k_{E,L}$ if and only if $\cH^k_\beta(E)$ or $\cH^{k-1}_\beta(E)$ has a nonzero limit factor of slope zero, and then $\chd^k_{E,L}$ is not differentiable at $-\beta$.
\end{enumerate}
\end{cor}

\begin{proof}
\eqref{cor:salt:a} For a class $u=(r,\ell,s)$ we have $\ch_2^{-x}(u)=s+\ell x+drx^2$, whose derivative at $x=-\beta$ is $\ell-2d\beta r=L\cdot\ch_1^\beta(u)$.
By \autoref{thm:limit}.\eqref{thm:limit:c}, the difference between the right and the left expression of $\chd^0_{F,L}$ is $\ch_2^{-x}(N)$, which gives the first statement.
Since $F\in\Coh^{-x}(A)$ for $x$ close to $-\beta$, \eqref{eqn:alternada} shows that $\chd^1_{F,L}=\chd^0_{F,L}-\ch_2^{-x}(F)$ near $-\beta$, so it has the same corner.
Finally $L\cdot\ch_1^\beta(N)=2d\,x_\beta(N)$ is positive if $N\neq0$, by \autoref{lem:coordenades}.\eqref{lem:coordenades:a}.

\eqref{cor:salt:b} The cohomology objects $\cH^j_{\beta'}(E)$ do not depend on $\beta'$ in a neighbourhood of $\beta$, so $\chd^k_{E,L}=\chd^0_{\cH^k_\beta(E),L}+\chd^1_{\cH^{k-1}_\beta(E),L}$ near $-\beta$.
By \eqref{cor:salt:a} both summands are polynomials on each side of $-\beta$, and their corners are non-negative, so they cannot cancel.
\end{proof}

We can now prove the main theorem.
The only new input is the existence of local expressions at irrational points; the rest is a compactness argument, together with the behaviour of the functions for $|x|\gg0$.

\begin{proof}[Proof of \autoref{thm:principal}]
\emph{Step 1: every $x_0\in\bR$ has a left and a right neighbourhood on which $\chd^k_{E,L}$ is a polynomial of degree at most two.}
For $x_0\in\bQ$ this is \cite[Corollary~2.6]{JiangPareschi:CohomologicalRankFunctions}, which gives polynomials of degree at most two on surfaces, together with \autoref{thm:LR}.\eqref{thm:LR:c}; see also \cite[Theorem~A]{LahozRojas:ChernDegree}.
For $x_0=-\beta$ irrational, it follows from \autoref{thm:limit}.\eqref{thm:limit:c} applied to the cohomology objects $\cH^k_\beta(E)$ and $\cH^{k-1}_\beta(E)$, as in the proof of \autoref{cor:salt}.\eqref{cor:salt:b}.

\emph{Step 2: there are finitely many critical points.}
By Step~1 every $x_0\in\bR$ has a neighbourhood in which $x_0$ is the only possible critical point, so the set of critical points is closed and discrete.
Moreover $\chd^k_{E,L}$ is a polynomial for $x\gg0$.
Indeed, for $\beta\ll0$ the cohomology objects of $E$ with respect to $\Coh^\beta(A)$ are its cohomology sheaves $\cH^j(E)$, and for a sheaf $G$ and $x\gg0$ we have $\chd^1_{G,L}(x)=0$ by \autoref{thm:LR}.\eqref{thm:LR:b}, hence $\chd^0_{G,L}(x)=\ch_2^{-x}(G)$ by \eqref{eqn:alternada}; so $\chd^k_{E,L}(x)=\ch_2^{-x}(\cH^k(E))$ for $x\gg0$.
By the duality of \autoref{thm:LR}.\eqref{thm:LR:b}, the same holds for $x\ll0$.
So the critical points form a finite set $x_1<\dots<x_n$.

\emph{Step 3: the polynomials.}
On each of the intervals determined by the points $x_i$ the function is locally a polynomial, hence a polynomial, of degree at most two by Step~1.
Its coefficients are integers: the interval contains an irrational point, where by \autoref{thm:limit}.\eqref{thm:limit:c} and \eqref{eqn:alternada} the polynomial is a sum of polynomials $\pm\ch_2^{-x}(G)=\pm(s+\ell x+d\,r\,x^2)$ with $(r,\ell,s)=v_L(G)\in\bZ^3$; compare \cite[Corollary~6.6]{LahozRojas:ChernDegree}.
This proves \eqref{thm:principal:a}.

\emph{Step 4: the critical points.}
At a critical point $x_i$ the polynomials $P^-$ and $P^+$ on the two sides are different, and $P^-(x_i)=P^+(x_i)$ by continuity.
So $x_i$ is a root of a nonzero polynomial of degree at most two with rational coefficients.
If $x_i$ is irrational, $\chd^k_{E,L}$ is not differentiable at $x_i$ by \autoref{cor:salt}.\eqref{cor:salt:b}.
This proves \eqref{thm:principal:b}.
\end{proof}

The factor of slope zero in \autoref{thm:limit}.\eqref{thm:limit:c} does occur, so that irrational critical points exist and \autoref{thm:principal}.\eqref{thm:principal:b} is optimal.
The simplest instance is given by line bundles, whose cohomological rank functions were computed by Jiang and Pareschi; our results explain the corner.

\begin{ex}[Line bundles]\label{ex:fibratsLinia}
Let $M$ be a line bundle on $A$ such that $D=(L\cdot M)^2-L^2M^2$, which is non-negative by the Hodge index theorem, is not a square; this requires Picard rank at least two.
Let $\beta_-<\mu_L(M)$ be the smaller root of $\ch_2^\beta(M)=\frac12(M-\beta L)^2$, a quadratic irrational.
Jiang and Pareschi show that $h^0_{M,L}(x)=0$ for $-\mu_L(M)<x\leq-\beta_-$ and $h^0_{M,L}(x)=\frac12(M+xL)^2$ for $x\geq-\beta_-$ \cite[Example~4.1]{JiangPareschi:CohomologicalRankFunctions}.
In the language of this paper, $M$ is $\sigma_{\alpha,\beta}$-semistable for all $\alpha>0$ and $\beta<\mu_L(M)$ by \autoref{prop:longitud}, because $\ext^1(M,M)=2$; so it is its own limit filtration, and at $\beta=\beta_-$ it is the factor $N=F^{\geq}$ of slope zero of \autoref{thm:limit}.\eqref{thm:limit:c}, with $F^+=0$.
By \autoref{cor:salt}, the corner at $-\beta_-$ is $L\cdot\ch_1^{\beta_-}(M)=\sqrt D$.
\end{ex}

\begin{rem}[The boundary of the $(\alpha,\beta)$-plane]\label{rem:frontera}
By \autoref{thm:limit}.\eqref{thm:limit:b}, for every irrational $\beta$ the stability function $Z_{0,\beta}$ and its HN filtrations define a slicing of $\Db(A)$ with heart $\Coh^\beta(A)$.
By \cite[Proposition~5.3]{Bridgeland:Stability}, the pair $\sigma_{0,\beta}$ is then a stability condition in the sense of \cite[Definition~1.1]{Bridgeland:Stability}, but it does not satisfy the support property: the kernel of $Z_{0,\beta}$ on $\bR^3$ is the line spanned by $k(0,\beta)$, which is isotropic for $\langle\,,\rangle$, and there are semistable objects with bounded $|Z_{0,\beta}|$ and unbounded rank, such as the semihomogeneous bundles whose slopes are good rational approximations of $\beta$.
A t-structure attached to the boundary point $(0,\beta)$ is constructed in \cite[Proposition~4.4]{Polishchuk:BoundaryTStructures} for every $\beta\in\bR$, rational or not, and more generally for every class in $\NS(A)_\bR$; its mass function lies in the Thurston compactification of the space of stability conditions \cite[Theorem~5.1]{Polishchuk:BoundaryTStructures}.
\end{rem}

\section{The critical points}\label{sec:nombre}

In this section we prove \autoref{thm:cadena} and \autoref{cor:nombre}.
The Fourier--Mukai transform relates the positive parts of an object at two irrational twists (\autoref{lem:propagacio}) and gives the sign of the corners at rational points (\autoref{prop:salts}); then \autoref{thm:cadena} is a count with Mukai's lemma.
We write $h^k_F=h^k_{F,L}$, and for a class $u$ we write $\chi_u(x)=\ch_2^{-x}(u)$ for its Hilbert polynomial, so that $\chi_u'(x)=L\cdot\ch_1^{-x}(u)$.

\subsection{Two consequences of the Fourier--Mukai transform}\label{subsec:FM}
Let $\Phi_{\cP}\colon\Db(A)\to\Db(\wA)$ be the Fourier--Mukai transform with kernel the Poincar\'e bundle, and $\varphi_L\colon A\to\wA$ the polarization isogeny, of degree $d^2$.
We use the transformation formula of Jiang and Pareschi in the following form.

\begin{thm}[{\cite[Corollary~2.4]{JiangPareschi:CohomologicalRankFunctions}}]\label{thm:transformada}
Let $G\in\Db(A)$, $K=\Phi_{\cP}(G)$ and $K'=\Phi_{\cP^\vee}(G^\vee)$.
There is $y_0>0$ such that, for all rational $0<y<y_0$,
\[
h^i_G(-y)=\frac{y^2}d\,\chi_{\varphi_L^*\cH^i(K)}\bigl(\tfrac1y\bigr),\qquad
h^i_G(y)=\frac{y^2}d\,\chi_{\varphi_L^*\cH^{2-i}(K')}\bigl(\tfrac1y\bigr).
\]
Moreover, for $x_0=\frac ab$ with $b>0$ and $G_1=\mu_b^*G\otimes L^{ab}$ we have $h^i_{G_1}(y)=b^4\,h^i_G(x_0+y/b^2)$ for all $y\in\bR$.
\end{thm}

%The first formula is \cite[Proposition~2.3]{JiangPareschi:CohomologicalRankFunctions} for negative arguments, together with the fact that, for $z\gg0$, the functions of a complex at $z$ are the Hilbert polynomials of its cohomology sheaves (see Step~2 of the proof of \autoref{thm:principal}); the second one is the same statement applied to $G^\vee$, by Serre duality.
For a coherent sheaf $S$ on $A$ we have $\frac{y^2}d\chi_S(\frac1y)=\rk(S)+\frac{L\cdot c_1(S)}d\,y+\frac{\chi(S)}d\,y^2$.

The first consequence is that an object without higher cohomology on an interval keeps this property for all larger twists.
For sheaves this is the fact that IT(0) is preserved by GV twists \cite[Proposition~3.4]{Caucci:BasepointFreeness}; we need it for objects of the heart.

\begin{lem}\label{lem:propagacio}
Let $G\in\Db(A)$ and $x_0\in\bR$, and assume that there is $\epsilon>0$ such that $h^i_G(x)=0$ for all $x\in(x_0-\epsilon,x_0)$ and all $i\neq0$.
Then $h^i_G(x)=0$ for all $x\geq x_0$ and all $i>0$.
\end{lem}

\begin{proof}
Let $x_1\in(x_0-\epsilon,x_0)$ be rational.
By continuity it suffices to prove that $h^i_G(x)=0$ for $i>0$ and every rational $x>x_1$.
Write $x_1=\frac ab$ and $x=\frac{a'}b$ with a common denominator $b>0$, so that $a'>a$, and let $G_1=\mu_b^*G\otimes L^{ab}$ and $K=\Phi_{\cP}(G_1)$.
By \autoref{thm:transformada}, $h^i_{G_1}(-y)=b^4h^i_G(x_1-y/b^2)=0$ for $i\neq0$ and $y>0$ small, and then the Hilbert polynomial of $\varphi_L^*\cH^i(K)$ vanishes at infinitely many points.
So $\varphi_L^*\cH^i(K)=0$, and $\cH^i(K)=0$ because $\varphi_L$ is finite and surjective; hence $K\cong R$ for a coherent sheaf $R$ on $\wA$.

Let $M$ be an ample line bundle on $A$.
Then $\widehat M=\Phi_{\cP}((-1_A)^*M)$ is a locally free sheaf, and $\Psi_{\cP}(\widehat M)\cong M[-2]$, where $\Psi_{\cP}\colon\Db(\wA)\to\Db(A)$ is the transform with the same kernel, by Mukai's inversion theorem \cite{Mukai:Duality}.
The projection formula on $A\times\wA$ gives
\[
H^{i}(A,G_1\otimes M)=H^{i+2}\bigl(A,G_1\otimes\Psi_{\cP}(\widehat M)\bigr)=H^{i+2}\bigl(\wA,\Phi_{\cP}(G_1)\otimes\widehat M\bigr)=H^{i+2}(\wA,R\otimes\widehat M),
\]
which vanishes for $i>0$ because $R\otimes\widehat M$ is a sheaf on a surface.
Applying this to $M=L^{(a'-a)b}\otimes\alpha$ for every $\alpha\in\Pic^0(A)$, we get $H^i(A,\mu_b^*G\otimes L^{a'b}\otimes\alpha)=0$ for $i>0$, hence $h^i_G(x)=0$.
\end{proof}

The second consequence describes the corners at rational points; it is the counterpart of \autoref{cor:salt}.\eqref{cor:salt:a}, and it says in particular that every corner of every cohomological rank function on $A$ is non-negative.
For $x_0=\frac ab\in\bQ$ with $b>0$, let $G_1=\mu_b^*F\otimes L^{ab}$ as above.
The \emph{jump locus} $J^{i+}(F\langle x_0L\rangle)\subset\wA$ is the set of $\alpha\in\wA$ such that $h^i(A,G_1\otimes\alpha)$ is larger than its generic value \cite[Section~4]{JiangPareschi:CohomologicalRankFunctions}.

\begin{prop}\label{prop:salts}
Let $F\in\Db(A)$, $i\in\bZ$ and $x_0=\frac ab\in\bQ$ with $b>0$.
For every $j$, let $D_j$ be the first Chern class of the torsion subsheaf of $\cH^j(\Phi_{\cP}(G_1))$, which is an effective divisor class on $\wA$.
\begin{enumerate}[{\rm (a)}]
\item\label{prop:salts:a} The corner of $h^i_F$ at $x_0$ is
\[
D^+h^i_F(x_0)-D^-h^i_F(x_0)=\frac1{d\,b^2}\,L\cdot\varphi_L^*(D_i+D_{i+1})\ \geq0 .
\]
\item\label{prop:salts:b} $h^i_F$ is not differentiable at $x_0$ if and only if $J^{i+}(F\langle x_0L\rangle)$ contains a curve, and the union of the curves contained in it is the support of $D_i+D_{i+1}$.
\end{enumerate}
\end{prop}

\begin{proof}
By the last statement of \autoref{thm:transformada}, the corner of $h^i_{G_1}$ at $0$ is $b^2$ times the corner of $h^i_F$ at $x_0$, so we may assume that $x_0=0$ and $G_1=F$.
Let $K=\Phi_{\cP}(F)$.
By Grothendieck duality for the projection $A\times\wA\to\wA$, whose relative dualizing complex is $\cO[2]$, we have $\Phi_{\cP^\vee}(F^\vee)\cong K^\vee[-2]$, so $\cH^{2-i}(\Phi_{\cP^\vee}(F^\vee))=\cH^{-i}(K^\vee)$.

\eqref{prop:salts:a} By \autoref{thm:transformada}, for $y>0$ small,
\begin{align*}
h^i_F(-y)&=\rk\cH^i(K)+\frac yd\,L\cdot\varphi_L^*c_1(\cH^i(K))+O(y^2),\\
h^i_F(y)&=\rk\cH^{-i}(K^\vee)+\frac yd\,L\cdot\varphi_L^*c_1(\cH^{-i}(K^\vee))+O(y^2).
\end{align*}
The two ranks are equal by continuity, and the corner of $h^i_F$ at $0$ is $\frac1dL\cdot\varphi_L^*\bigl(c_1(\cH^{-i}(K^\vee))+c_1(\cH^i(K))\bigr)$.
To compute the first class we use the spectral sequence
\[
E_2^{p,q}=\sExt^p(\cH^{-q}(K),\cO_{\wA})\Longrightarrow\cH^{p+q}(K^\vee).
\]
For a coherent sheaf $S$ on the smooth surface $\wA$ with torsion subsheaf $T$, the sheaf $\sExt^2(S,\cO)$ has finite length, $c_1(\sExt^1(S,\cO))=c_1(T)$ and $c_1(\sHom(S,\cO))=-c_1(S)+c_1(T)$.
The differentials of the spectral sequence that can be non-zero go from $E_2^{0,q}$ to $E_2^{2,q-1}$, which has finite length, so they do not change first Chern classes.
Hence
\[
c_1(\cH^{-i}(K^\vee))=c_1(E_2^{0,-i})+c_1(E_2^{1,-i-1})=-c_1(\cH^i(K))+D_i+D_{i+1},
\]
which gives the formula.
The corner is non-negative because $D_i+D_{i+1}$ is effective, $\varphi_L^*$ of an effective divisor is effective, and $L$ is ample.

\eqref{prop:salts:b} Let $D\subset\wA$ be an irreducible curve and $\alpha\in D$ a general point.
By base change, $H^m(A,F\otimes\alpha)$ is the cohomology of the derived restriction $Li_\alpha^*K$ to $\alpha$.
At $\alpha$ the sheaves $\cH^q(K)$ have projective dimension at most one, so the spectral sequence $\sTor_{-p}(\cH^q(K),k(\alpha))\Rightarrow H^{p+q}(A,F\otimes\alpha)$ has two columns and degenerates, and
\[
h^i(A,F\otimes\alpha)=\dim\cH^i(K)\otimes k(\alpha)+\dim\sTor_1(\cH^{i+1}(K),k(\alpha)).
\]
Near a general point of $D$, a coherent sheaf $S$ is the sum of a free sheaf and of its torsion, so the numbers $\dim S\otimes k(\alpha)-\rk S$ and $\dim\sTor_1(S,k(\alpha))$ are both positive if $D$ is contained in the support of the torsion of $S$, and both zero otherwise.
Hence $D\subset J^{i+}(F)$ if and only if $D$ is a component of $D_i$ or of $D_{i+1}$, and by \eqref{prop:salts:a} this happens for some $D$ if and only if the corner is positive.
\end{proof}

\subsection{The chain of positive parts}\label{subsec:cadena}
For an irrational number $x$ and $F\in\Coh^{-x}(A)$ we call $F^+$ and $F^{\geq}$, as in \autoref{thm:limit}.\eqref{thm:limit:c}, the \emph{positive part} and the \emph{non-negative part} of $F$ at $-x$; the following lemma relates them at two different twists.

\begin{lem}\label{lem:factoritzacio}
Let $F\in\Db(A)$ and let $x<x'$ be irrational numbers with $F\in\Coh^{-x}(A)$ and $F\in\Coh^{-x'}(A)$.
Let $G$ be the positive part of $F$ at $-x$, and $G'$ its non-negative part at $-x'$.
\begin{enumerate}[{\rm (a)}]
\item\label{lem:factoritzacio:a} $G\in\Coh^{-x'}(A)$, and all the factors of the limit filtration of $G$ at $-x'$ have $\nu_{0,-x'}\geq0$.
\item\label{lem:factoritzacio:b} The morphism $G\to F$ factors through $G'\to F$, in a unique way.
\item\label{lem:factoritzacio:c} The cone $C$ of $G\to G'$ satisfies $\Hom(G,C)=0$.
Hence $\ext^1(G,G)+\ext^1(C,C)\leq\ext^1(G',G')$.
\end{enumerate}
\end{lem}

\begin{proof}
\eqref{lem:factoritzacio:a} Since $G\subset F$ in $\Coh^{-x}(A)$, the sheaf $\cH^{-1}(G)$ is a subsheaf of $\cH^{-1}(F)$, which lies in $\cF_{-x'}$ because $F\in\Coh^{-x'}(A)$; so $\cH^{-1}(G)\in\cF_{-x'}$.
Moreover $\cH^0(G)\in\cT_{-x}\subset\cT_{-x'}$, because $-x'<-x$.
Hence $G\in\Coh^{-x'}(A)$.

The limit filtration of $G$ at $-x$ is the truncation of that of $F$, so all its factors have positive slope and $G^+=G^{\geq}=G$ at $-x$.
Since $x$ is irrational, $G\in\Coh^{-t}(A)$ for $t$ close to $x$, so by \eqref{eqn:alternada} and \autoref{thm:limit}.\eqref{thm:limit:c} we have $h^i_G=0$ for $i\neq0,1$ and $h^1_G=h^0_G-\chi_G=0$ on a neighbourhood of $x$.
By \autoref{lem:propagacio}, $h^1_G(x')=0$.
Now we apply \autoref{thm:limit}.\eqref{thm:limit:c} to $G$ at $-x'$: we get $h^1_G(x')=\chi_{G^+}(x')-\chi_G(x')=-\sum_i\chi_{Q_i}(x')$, where the $Q_i$ are the factors of negative slope of the limit filtration of $G$ at $-x'$, because the factor of slope zero has $\chi(x')=0$.
Each term $-\chi_{Q_i}(x')=-\ch_2^{-x'}(Q_i)$ is positive, so there are no such factors.

\eqref{lem:factoritzacio:b} Let $Q'=F/G'$ in $\Coh^{-x'}(A)$.
The factors of the limit filtration of $Q'$ at $-x'$ have negative slope $\nu_{0,-x'}$, and those of $G$ have non-negative slope or are sheaves of finite length, by \eqref{lem:factoritzacio:a}.
% For $\alpha$ small both filtrations are HN filtrations with respect to $\sigma_{\alpha,-x'}$, and the slopes $\nu_{\alpha,-x'}$ of the factors of $G$ are larger than those of the factors of $Q'$, since this holds for the limits and the factor of slope zero of $G$ has $\nu_{\alpha,-x'}\to0$.
% Hence $\Hom(G,Q')=0$.
By \autoref{thm:limit}.\eqref{thm:limit:b} these factors are semistable for the stability function $Z_{0,-x'}$ on $\Coh^{-x'}(A)$, and those of $G$ have larger phase than those of $Q'$; hence $\Hom(G,Q')=0$.
Also $\Hom(G,Q'[-1])=0$, because both objects lie in $\Coh^{-x'}(A)$.
Applying $\Hom(G,-)$ to the exact triangle $G'\to F\to Q'$ gives the factorization and its uniqueness.

\eqref{lem:factoritzacio:c} Let $Q=F/G$ in $\Coh^{-x}(A)$.
The octahedral axiom for $G\to G'\to F$ gives an exact triangle $C\to Q\to Q'\to C[1]$.
% We have $\Hom(G,Q)=0$, because $G$ is a step of the HN filtration of $F$ with respect to $\sigma_{\alpha,-x}$ for $\alpha$ small, and $\Hom(G,Q'[-1])=0$ as before.
We have $\Hom(G,Q)=0$, because by \autoref{thm:limit}.\eqref{thm:limit:b} the factors of the limit filtration of $G$ at $-x$ are $Z_{0,-x}$-semistable of phase larger than $\frac12$, and those of $Q$ have phase at most $\frac12$; moreover $\Hom(G,Q'[-1])=0$ as before.
So $\Hom(G,C)=0$, and the inequality is \autoref{lem:Mukai}.
\end{proof}

The morphism $G\to G'$ need not be injective in $\Coh^{-x'}(A)$: for $F=\cO_C$ with $C\in|L|$ and $0<x<1<x'$, it is $\cO_A\to\cO_C$, whose kernel in $\Coh^{-x'}(A)$ is $L^{-1}$.
This is why we work with triangles.

\begin{proof}[Proof of \autoref{thm:cadena}]
The first statement of \eqref{thm:cadena:a} holds because $h^0_F-h^1_F=\chi_F$ on $J$, by \eqref{eqn:alternada}.

For $0\leq j\leq n$ choose an irrational number $x_j\in(c_j,c_{j+1})$.
It is not a critical point, so $F^+=F^{\geq}$ at $-x_j$ by \autoref{cor:salt}; we call this object $G_j$.
By \autoref{thm:limit}.\eqref{thm:limit:c} we have $h^0_F=\chi_{G_j}$ near $x_j$, hence on $J\cap[c_j,c_{j+1}]$, where $h^0_F$ is a polynomial by \autoref{thm:principal}.
\autoref{lem:factoritzacio} applied to $x_{j-1}<x_j$ gives morphisms $G_{j-1}\to G_j$, compatible with the morphisms to $F$, whose cones $C_j$ satisfy
\begin{equation}\label{eqn:Mukai}
\ext^1(G_{j-1},G_{j-1})+\ext^1(C_j,C_j)\leq\ext^1(G_j,G_j)\qquad\text{for }1\leq j\leq n.
\end{equation}
Since $G_n$ is a step of a HN filtration of $F$, we have $\Hom(G_n,F/G_n)=0$, and \eqref{eqn:Mukai} also holds for $j=n+1$, with $G_{n+1}=F$ and $C_{n+1}=F/G_n$, by \autoref{lem:Mukai}.
Adding these inequalities we obtain the inequality of \eqref{thm:cadena:b}.

Let $1\leq j\leq n$.
On the two sides of $c_j$ the function $h^0_F$ is given by $\chi_{G_{j-1}}$ and $\chi_{G_j}$, which are different because $c_j$ is a critical point.
Their difference is $\chi_{C_j}$, so $v_L(C_j)\neq0$, and $\ext^1(C_j,C_j)\geq2$ by \eqref{eqn:rigids}.
This proves \eqref{thm:cadena:b}, and $2n\leq\ext^1(F,F)$, which is \eqref{thm:cadena:a}.

By continuity of $h^0_F$ we have $\chi_{C_j}(c_j)=0$, and the corner at $c_j$ is $\chi_{C_j}'(c_j)$.
The square of the derivative of a polynomial of degree at most two at one of its roots is its discriminant, so $\chi_{C_j}'(c_j)^2=\odisc(C_j)$.
The corner is non-negative, by \autoref{cor:salt}.\eqref{cor:salt:a} if $c_j$ is irrational and by \autoref{prop:salts}.\eqref{prop:salts:a} if it is rational, so it is $\sqrt{\odisc(C_j)}$.
Finally, if $\odisc(C_j)=0$, then $\rk(C_j)\neq0$, because otherwise $L\cdot\ch_1(C_j)=0$ and $\chi_{C_j}$ would be a non-zero constant; so $\chi_{C_j}=d\rk(C_j)(x-c_j)^2$ with $c_j=-L\cdot\ch_1(C_j)/2d\rk(C_j)$, which is rational.
This proves \eqref{thm:cadena:c}.
\end{proof}

The classes $v_L(G_j)$ and $v_L(C_j)$ do not depend on the choice of the points $x_j$ in the proof of \autoref{thm:cadena}, because they are determined by the polynomials which give $h^0_F$.

If $c_j$ is irrational, then $\chi_{C_j}=\chi_N$, where $N$ is the factor of slope zero of the limit filtration of $F$ at $-c_j$, by \autoref{thm:limit}.\eqref{thm:limit:c}, and $\odisc(C_j)$ is a positive integer which is not a square.
At a rational critical point the class of $C_j$ can differ from that of the factor of slope zero, but only by the class of a semihomogeneous bundle, so that the corner is given by the same formula.

\begin{rem}[Rational critical points]\label{rem:racionalsCritics}
Let $c_j=-\beta_0$ be a rational critical point, and let $N_0$ be the HN factor of $F$ of slope zero with respect to the weak stability condition $\sigma_{0,\beta_0}$, possibly zero.
The integral classes $u$ with $\chi_u(c_j)=0$ are those with $\ch_2^{\beta_0}(u)=0$, and such a class is determined by $\chi_u'(c_j)=L\cdot\ch_1^{\beta_0}(u)$ up to a multiple of $k(0,\beta_0)=(1,2d\beta_0,d\beta_0^2)$, which is the direction of the classes of the simple semihomogeneous bundles $G$ with $c_1(G)=\beta_0\rk(G)L$ (\autoref{subsec:semihomogenis}).
Since $\chi_{C_j}(c_j)=\chi_{N_0}(c_j)=0$, and the corner of $h^0_F$ at $c_j$ is $\chi_{C_j}'(c_j)$, we get:
\[
v_L(C_j)-v_L(N_0)\in\bR\,k(0,\beta_0)\quad\iff\quad\text{the corner of }h^0_F\text{ at }c_j\text{ is }L\cdot\ch_1^{\beta_0}(N_0).
\]
Both conditions always hold, as at irrational points; this follows from the description of the two local expressions at a rational point in \cite[Section~5.2]{LahozRojas:ChernDegree}.
Indeed, let $F_s\subset F_{s+1}\subset F$ be the steps of the HN filtration of $F$ with respect to $\sigma_{0,\beta_0}$ whose factors have slope $\nu_{0,\beta_0}>0$, resp.~$\nu_{0,\beta_0}\geq0$, so that $N_0=F_{s+1}/F_s$.
By \cite[(5.1)]{LahozRojas:ChernDegree}, on the left of $c_j$ we have $\chd^0_F=\chi_{G_s}$, where $G_s\subset F_s$ is a subobject such that $F_s/G_s$ lies in the kernel of $Z_{0,\beta_0}$, and on the right of $c_j$ we have $\chd^1_F=-\chi_{F/F_{s+1}}+\chi_{S}$, where $S$ is a $\mu_L$-semistable vector bundle of slope $\beta_0$ with $\odisc(S)=0$, possibly zero, which is a subobject of $F/F_{s+1}$ in $\Coh^\beta(A)$ for $\beta<\beta_0$ close to $\beta_0$.
Here we use that $F\in\Coh^\beta(A)$ for all $\beta$ close to $\beta_0$, so that the terms of \cite[(5.1)]{LahozRojas:ChernDegree} which come from $\cH^{-1}$ of the HN factor of slope $+\infty$ vanish.
Since $h^0_F=\chi_F+h^1_F$ on $J$, the difference between the right and the left expression of $h^0_F$ is
\[
\chi_{C_j}=\chi_{N_0}+\chi_{F_s/G_s}+\chi_{S},
\]
and the classes of $F_s/G_s$ and of $S$ are multiples of $k(0,\beta_0)$.
So \emph{the corner of $h^0_F$ at every critical point $c_j\in J$ is $L\cdot\ch_1^{-c_j}(N)$, where $N$ is the factor of slope zero of $F$ at $-c_j$}: of the limit filtration if $c_j$ is irrational (\autoref{cor:salt}), and of the HN filtration with respect to $\sigma_{0,-c_j}$ if $c_j$ is rational; compare \cite[Propositions~C and~5.3]{LahozRojas:ChernDegree}.
What is special at a rational point is that the classes of $C_j$ and $N_0$ need not coincide: the two semihomogeneous terms are responsible for the rational critical points of class $C^1$, as in \autoref{ex:distanciaPunt}, where $N_0=0$.
\end{rem}

\begin{cor}\label{cor:convex}
Let $(A,L)$ be a polarized abelian surface over $\bC$.
\begin{enumerate}[{\rm (a)}]
\item\label{cor:convex:a} At every point, the right derivative of every cohomological rank function $h^k_{E,L}$, $E\in\Db(A)$, is at least its left derivative.
\item\label{cor:convex:b} If $F$ is a coherent sheaf and $J$ is an open interval with $F\in\Coh^{-x}(A)$ for all $x\in J$, then $h^0_{F,L}$ is convex on $J$.
\end{enumerate}
\end{cor}

\begin{proof}
\eqref{cor:convex:a} By \autoref{thm:principal} only the critical points matter; at irrational ones this is \autoref{cor:salt}, and at rational ones \autoref{prop:salts}.\eqref{prop:salts:a}.
\eqref{cor:convex:b} By \autoref{thm:cadena}.\eqref{thm:cadena:b}, on $J\cap[c_j,c_{j+1}]$ we have $h^0_F=\chi_{G_j}$, where $G_j$ is a subobject of $F$ in $\Coh^{-x_j}(A)$ for some $x_j\in J$, so that $\rk(G_j)\geq-\rk \cH^{-1}(F)=0$ by \autoref{lem:coordenades}.\eqref{lem:coordenades:b}.
Hence each polynomial $\chi_{G_j}=s+\ell x+d\rk(G_j)x^2$ is convex, and the corners are non-negative by \eqref{cor:convex:a}.
\end{proof}

Part \eqref{cor:convex:b} is consistent with the convexity of the continuous rank functions \cite[Theorem~4.2]{BarjaPardiniStoppino:LinearSystems}.
%The classes $v_L(G_j)$ and $v_L(C_j)$ do not depend on the choice of the points $x_j$ in the proof of \autoref{thm:cadena}, because they are determined by the polynomials which give $h^0_F$.
%
%\begin{rem}[Rational critical points]\label{rem:racionalsCritics}
%At a rational critical point $c_j=-\beta_0$, let $N_0$ be the HN factor of $F$ of slope zero for the weak stability condition $\sigma_{0,\beta_0}$, possibly zero.
%Since $\chi_{C_j}(c_j)=0=\chi_{N_0}(c_j)$, the classes of $C_j$ and $N_0$ differ by a multiple of the class $(1,2d\beta_0,d\beta_0^2)$ of a semihomogeneous bundle of slope $\beta_0$ if and only if the corner of $h^0_F$ at $c_j$ is $L\cdot\ch_1^{\beta_0}(N_0)$.
%This holds if $F$ is $\sigma_{0,\beta_0}$-semistable with $\nu_{0,\beta_0}(F)=0$: by \cite[Proposition~4.17]{LahozRojas:ChernDegree}, $\chd^0_F$ vanishes on the left of $c_j$, and by the same statement applied to $F^\vee[1]$, which is $\sigma_{0,-\beta_0}$-semistable of slope zero by \cite[Proposition~2.13]{LahozRojas:ChernDegree}, and by \cite[Proposition~3.5.(2)]{LahozRojas:ChernDegree}, $\chd^1_F$ vanishes on its right; so the corner is $\chi_F'(c_j)=L\cdot\ch_1^{\beta_0}(F)$.
%\end{rem}

\begin{proof}[Proof of \autoref{cor:nombre}]
As recalled in \autoref{subsec:chd}, the objects $\cH^k_\beta(E)$ change only at the slopes of the $\mu_L$-HN factors of the torsion-free parts of the cohomology sheaves of $E$.
The truncation triangles of $E$ with respect to the standard t-structure satisfy the hypothesis of \autoref{lem:Mukai}, and so do the torsion filtration and the $\mu_L$-HN filtration of a sheaf.
Hence the sum of $\ext^1(B,B)$ over all the torsion parts and the HN factors $B$ of the torsion-free parts of the cohomology sheaves of $E$ is at most $e$, and each term is at least $2$ by \eqref{eqn:rigids}, because a nonzero sheaf has $v_L\neq0$.
So the objects $\cH^k_\beta(E)$ change at most at $\frac e2$ values of $\beta$, which cut $\bR$ into at most $\frac e2+1$ open intervals.

Let $I$ be one of these intervals and $A_k=\cH^k_\beta(E)$ for $\beta\in I$.
The truncation triangles with respect to the t-structure with heart $\Coh^\beta(A)$ satisfy the hypothesis of \autoref{lem:Mukai}, so $\sum_k\ext^1(A_k,A_k)\leq e$.
By definition $h^k_E=h^0_{A_k}+h^1_{A_{k-1}}$ on $-I$, so every critical point in $-I$ of one of the functions $h^k_E$ is a critical point of $h^0_{A_k}$ or of $h^1_{A_k}$ for some $k$.
By \autoref{thm:cadena}.\eqref{thm:cadena:a}, applied to each $A_k$ and $J=-I$, there are at most $\sum_k\frac12\ext^1(A_k,A_k)\leq\frac e2$ of them.
The total number of critical points is therefore at most $\frac e2+(\frac e2+1)\frac e2=\frac14e^2+e$.

A torsion sheaf lies in every heart $\Coh^\beta(A)$, so there is one interval and no end point.
A $\mu_L$-semistable torsion-free sheaf of slope $\mu$ lies in $\Coh^\beta(A)$ for $\beta<\mu$, and its shift by one for $\beta\geq\mu$, which gives two intervals and one end point.
\end{proof}

\subsection{Examples}\label{subsec:exemplesCadena}
We compute the chain of \autoref{thm:cadena} for semirigid objects and for curves; the pieces are \emph{semirigid}, i.e.~$\ext^1(C_j,C_j)=2$.
The ideal sheaf of a point, whose chain depends on the walls computed by Li, Song and Wang, is treated in \autoref{subsec:puntBase}.

\begin{ex}[Semirigid objects]\label{ex:semirigids}
Let $N$ be an object with $\ext^1(N,N)=2$ which lies in $\Coh^{-x}(A)$ for $x\in J$.
By \autoref{prop:longitud} it is $\sigma_{\alpha,-x}$-semistable for all $\alpha>0$, so $h^0_N=\max\set{\chi_N,0}$ on $J$, and the chain is $0\to N$ when $\chi_N$ changes sign on $J$.
For a simple semihomogeneous bundle $N$, for instance a line bundle, $\odisc(N)$ vanishes if and only if $c_1(N)\in\bQ L$, by \eqref{eqn:chiSemihomogeni}; otherwise the only critical point in $J=(-\mu_L(N),\infty)$ is the larger root of $\chi_N$, with corner $\sqrt{\odisc(N)}$. %, and the bound of \autoref{thm:cadena}.\eqref{thm:cadena:a} is attained.
\end{ex}

\begin{ex}[Curves]\label{ex:corbes}
Let $C\subset A$ be a curve, $F=\cO_C$ and $J=\bR$.
Let $\gamma_1\leq\gamma_2$ be the roots of $\chi_{\cO(-C)}(x)=\frac12(xL-C)^2$, whose discriminant is $D=(L\cdot C)^2-L^2C^2\geq0$; we have $\gamma_1\gamma_2=C^2/L^2\geq0$.
For $x<\gamma_1$, $\gamma_1<x<\gamma_2$ and $x>\gamma_2$ the twist $\cO_A(-C)\otimes L^x$ has index $2$, $1$ and $0$ respectively, and the long exact sequence of generic cohomology of $0\to\cO_A(-C)\to\cO_A\to\cO_C\to0$ gives
\[
h^0_{\cO_C}(x)=\begin{cases}0&x\leq0,\\[-4pt] dx^2&0\leq x\leq\gamma_1,\\[-4pt] (L\cdot C)x-\tfrac12C^2&x\geq\gamma_1.\end{cases}
\]
If $C^2>0$, the chain is $0\to\cO_A\to\cO_C$, with pieces $\cO_A$, switched on at $0$ as a point of class $C^1$, and $\cO_A(-C)[1]$, switched on at $\gamma_1$ with corner $\sqrt D$.
If $C^2=0$, the middle interval disappears and there is one corner $L\cdot C$ at $0$.
For $C$ smooth and connected, the bound $\frac12\ext^1(\cO_C,\cO_C)=\frac12C^2+1$ of \autoref{thm:cadena} is attained only for $C^2\in\set{0,2}$.
For instance, let $A=E\times E$ for an elliptic curve $E$, let $L=E\times\set0+\set0\times E$, so that $d=1$, and let $C=(\set0\times E)\cup\Delta$, the union of two elliptic curves meeting transversally at the origin.
Then $L\cdot C=3$ and $C^2=2$, so $D=5$, and $h^0_{\cO_C}$ has the critical points $0$, of class $C^1$, and $\frac{3-\sqrt5}2$, with corner $\sqrt5$ (\autoref{fig:cadena}).
Since $C$ is reduced and connected, $\hom(\cO_C,\cO_C)=\ext^2(\cO_C,\cO_C)=1$ and $\ext^1(\cO_C,\cO_C)=2+C^2=4$, so the bound is attained here as well.
\end{ex}

\subsection{Distances between critical points}\label{subsec:distancia}
The next proposition says that the distance between two critical points is determined by the ranks and the corners of the corresponding pieces and by an Euler pairing; in \autoref{subsec:puntBase} we will see that no lower bound for it holds in terms of $\ch(F)$ and $\ext^1(F,F)$ alone.
For two classes $u=(r,\ell,s)$ and $u'=(r',\ell',s')$ we put
\[
\chi_L(u,u')=-\langle u,u'\rangle=rs'+r's-\frac{\ell\ell'}{2d},\qquad\text{so that}\qquad\chi_L(u,u)=-\frac{\odisc(u)}{2d},
\]
and we call it the \emph{$L$-Euler pairing}.
By Riemann--Roch, $\chi(E,E')=\chi_L(E,E')-D\cdot D'$, where $D$ and $D'$ are the components of $\ch_1(E)$ and $\ch_1(E')$ orthogonal to $L$; so $\chi_L(E,E')=\chi(E,E')$ if $\ch_1(E)$ or $\ch_1(E')$ lies in $\bQ L$, for instance if $\NS(A)=\bZ L$.

\begin{prop}\label{prop:distancia}
Let $F$, $J$, $c_1<\dots<c_n$ and $C_1,\dots,C_n$ be as in \autoref{thm:cadena}.
For $1\leq i<j\leq n$ put $r_i=\rk(C_i)$, and let $\kappa_i=\sqrt{\odisc(C_i)}$ be the corner of $h^0_F$ at $c_i$.
Then the distance $\delta=c_j-c_i$ satisfies
\begin{equation}\label{eqn:quadratica}
d\,r_ir_j\,\delta^2-(r_i\kappa_j-r_j\kappa_i)\,\delta-\frac{\kappa_i\kappa_j}{2d}=\chi_L(C_i,C_j).
\end{equation}
\end{prop}

\begin{proof}
A polynomial $s+\ell x+drx^2$ which vanishes at $c$ with derivative $\kappa$ has $\ell=\kappa-2drc$ and $s=drc^2-\kappa c$.
By \autoref{thm:cadena}.\eqref{thm:cadena:c} this gives $v_L(C_i)=\bigl(r_i,\ \kappa_i-2dr_ic_i,\ dr_ic_i^2-\kappa_ic_i\bigr)$, and the same for $j$.
Substituting in the definition of $\chi_L$ we obtain \eqref{eqn:quadratica}.
\end{proof}

If $h^0_F$ is of class $C^1$ at $c_i$ and at $c_j$, then $\kappa_i=\kappa_j=0$ and $r_ir_j\neq0$ by \autoref{thm:cadena}.\eqref{thm:cadena:c}, so \eqref{eqn:quadratica} reads $\delta^2=\chi_L(C_i,C_j)/(d\,r_ir_j)$.
If moreover $\NS(A)=\bZ L$, and $u_i$, $u_j$ are the primitive classes of which the classes of $C_i$ and $C_j$ in the numerical Grothendieck group are multiples, then $\chi(u_i,u_j)$ is an integer, which is not zero because $\delta\neq0$, and
\begin{equation}\label{eqn:distanciaC1}
\delta=\sqrt{\frac{\chi(u_i,u_j)}{d\,\rk(u_i)\rk(u_j)}}\ \geq\ \frac1{\sqrt{d\,|\rk(u_i)\rk(u_j)|}} .
\end{equation}
So in Picard rank one a lower bound for the distance between two critical points of class $C^1$ is the same as an upper bound for the ranks of the pieces; for corners there is no such bound in terms of the ranks alone, since \eqref{eqn:quadratica} involves the sizes of the corners.

\section{Consequences}\label{sec:consequencies}

In this section we deduce the consequences announced in the introduction.
The results on vanishing thresholds (\autoref{subsec:llindars}) are short consequences of \autoref{thm:principal} and \autoref{thm:limit}.
For the basepoint-freeness threshold and for irrational critical points in Picard rank one we also use semihomogeneous bundles as test objects (\autoref{subsec:fibratsProva}), and \autoref{subsec:rangU} uses in addition a theorem of Yoshioka.

\subsection{Vanishing thresholds}\label{subsec:llindars}
We prove \autoref{cor:llindars} and \autoref{thm:irracionals}; the point is to see the thresholds, which are infima of sets of rational numbers, as boundary points of zero sets of cohomological rank functions.
Let $F$ be a coherent sheaf on $A$ and $x=a/b\in\bQ$ with $b>0$.
Recall that $F\langle xL\rangle$ is IT(0) if $\mu_b^*F\otimes L^{ab}$ has no higher cohomology after twisting by any $\alpha\in\Pic^0(A)$; this does not depend on the representation $x=a/b$ \cite{JiangPareschi:CohomologicalRankFunctions}.
Since $F$ is a sheaf on a surface, $h^i_F=0$ for $i\neq0,1,2$.

\begin{thm}[{\cite[(4.2)]{Ito:MRegularity}, based on \cite[Theorem~5.2]{JiangPareschi:CohomologicalRankFunctions}}]\label{thm:criteriIT}
Let $F$ be a coherent sheaf on $A$ and $x_0\in\bQ$.
Then $F\langle x_0L\rangle$ is IT(0) if and only if there is $t_0>0$ such that $h^1_F(x_0-t)=h^2_F(x_0-t)=0$ for all rational $t\in(0,t_0)$.
\end{thm}

Note that the condition of \autoref{thm:criteriIT} is on a left neighbourhood of $x_0$, and not at $x_0$: it fails at the threshold itself, as the following lemma shows.

\begin{lem}\label{lem:llindarFrontera}
Let $F$ be a coherent sheaf on $A$ such that $\tau=\tau_L(F)$ is finite, and let $H=h^1_F+h^2_F$.
Then $H$ vanishes on $[\tau,\infty)$, and on no interval $(\tau-t,\tau]$ with $t>0$.
In particular $\tau$ is a boundary point of $\set{x\in\bR\mid H(x)=0}$.
\end{lem}

\begin{proof}
Assume first that $H$ vanishes on $(\tau-t,\tau]$, and let $x\in(\tau-t,\tau)$ be rational.
Then $H$ vanishes on a left neighbourhood of $x$, so $F\langle xL\rangle$ is IT(0) by \autoref{thm:criteriIT}, which contradicts $x<\tau$.
Now let $x>\tau$.
By definition of $\tau$ there is a rational $x'\in[\tau,x)$ such that $F\langle x'L\rangle$ is IT(0).
By \autoref{thm:criteriIT} the continuous function $H$ vanishes on an interval $(x'-t_0,x')$, and $h^i_F=0$ for $i\neq0,1,2$ because $F$ is a sheaf.
So $H$ vanishes on $[x',\infty)$ by \autoref{lem:propagacio}, in particular at $x$.
Hence $H$ vanishes on $(\tau,\infty)$, and on $[\tau,\infty)$ by continuity.
\end{proof}

\begin{rem}[The lower bound]\label{rem:punt}
For $0<x<1/\sqrt d$ we have $h^1_{\cI_p}(x)\geq h^0_{k(p)}(x)-h^0_{\cO_A}(x)=1-dx^2>0$, by the exact sequence $0\to\cI_p\to\cO_A\to k(p)\to0$; hence $\epsilon_1(L)\geq1/\sqrt d$. %, compare \cite{Ito:MRegularity}.
%By \autoref{prop:puntBase} below, equality can only hold if $d$ is a square, and then it holds if and only if $\cI_p$ has no actual wall in the region $\beta<0$ \cite[Proposition~4.4]{LiSongWang:Syzygies}, for instance if $\NS(A)=\bZ L$ \cite[Theorem~A]{Rojas:BasepointFreeness}.
\end{rem}

\begin{proof}[Proof of \autoref{cor:llindars}]
Only finitely many of the functions $h^i_E$ are not identically zero, so $H=\sum_{i\in I}h^i_E$ is a finite sum of non-negative continuous functions, and $V=\set{H=0}$ is closed.
Let $x_0$ be a boundary point of $V$, so that $x_0\in V$.
By \autoref{thm:principal}, $H$ is given by polynomials $P^-$ and $P^+$ of degree at most two with integer coefficients on the two sides of $x_0$; one of them is nonzero, since $x_0$ is not an interior point of $V$, and it vanishes at $x_0$.
So $x_0$ is rational or a quadratic irrational.
If $F$ is a coherent sheaf with $\tau_L(F)$ finite, then $\tau_L(F)$ is a boundary point of the zero set of $h^1_F+h^2_F$ by \autoref{lem:llindarFrontera}; this includes $\epsilon(Z,L)=\tau_L(\cI_Z)$, and $\epsilon_1(L)$ is finite, since $1/\sqrt d\leq\epsilon_1(L)\leq1$ by \autoref{rem:punt} and \cite[Section~8]{JiangPareschi:CohomologicalRankFunctions}.
\end{proof}

At an irrational point the local expressions of \autoref{thm:limit}.\eqref{thm:limit:c} identify the object which is responsible for a threshold, and we obtain the following more precise form of \autoref{thm:irracionals}.
For a class $u$ with $v_L(u)=(r,\ell,s)$ we use the expansion
\begin{equation}\label{eqn:Taylor}
\ch_2^{-x}(u)=\ch_2^{-x_0}(u)+L\cdot\ch_1^{-x_0}(u)\,(x-x_0)+d\,r\,(x-x_0)^2.
\end{equation}

\begin{thm}\label{thm:irracionalsPrecis}
Let $x_0$ be an irrational number and $F\in\Coh^{-x_0}(A)$; for instance, $F$ can be any torsion-free sheaf whose $\mu_L$-semistable factors have slope larger than $-x_0$.
\begin{enumerate}[{\rm (a)}]
\item\label{thm:irracionalsPrecis:a} Assume that $h^1_F$ vanishes on $[x_0,x_0+\epsilon)$ for some $\epsilon>0$, but on no interval $(x_0-\epsilon',x_0)$.
Then $x_0$ is a quadratic irrational, and $F$ has a nonzero quotient $N$ in $\Coh^{-x_0}(A)$ which is $\sigma_{\alpha,-x_0}$-semistable for all sufficiently small $\alpha>0$, with $\ch_2^{-x_0}(N)=0$ and $L\cdot\ch_1^{-x_0}(N)>0$, such that
\[
h^1_F(x)=-\ch_2^{-x}(N)=L\cdot\ch_1^{-x_0}(N)\,(x_0-x)-d\rk(N)\,(x_0-x)^2
\]
for $x\leq x_0$ close to $x_0$.
In particular, $h^1_F$ vanishes to order exactly one at $x_0$.
\item\label{thm:irracionalsPrecis:b} Dually, if $h^0_F$ vanishes on $(x_0-\epsilon,x_0]$ for some $\epsilon>0$, but on no interval $(x_0,x_0+\epsilon')$, then $x_0$ is a quadratic irrational and $F$ has a nonzero subobject $N$ with the same properties, such that $h^0_F(x)=\ch_2^{-x}(N)$ for $x\geq x_0$ close to $x_0$.
\end{enumerate}
\end{thm}

\begin{proof}
Let $\beta=-x_0$, which is irrational, and let $F^+\subset F^{\geq}\subset F$ and $N=F^{\geq}/F^+$ be as in \autoref{thm:limit}.\eqref{thm:limit:c}.
Since $\beta$ is irrational, $F\in\Coh^{-x}(A)$ for all $x$ close to $x_0$, so $h^1_F(x)=h^0_F(x)-\ch_2^{-x}(F)$ there by \eqref{eqn:alternada} and \autoref{thm:LR}.\eqref{thm:LR:c}.
We also use the following observation: if an object $G\in\Coh^\beta(A)$ has $\ch_2^{-x}(G)=0$ for all $x$ in a nonempty open interval, then $G=0$.
Indeed, the polynomial $s+\ell x+drx^2$ vanishes identically only if $v_L(G)=(r,\ell,s)=0$; then $L\cdot\ch_1^\beta(G)=0$, so $G$ is a sheaf of finite length by \autoref{lem:coordenades}.\eqref{lem:coordenades:a}, and its length is $\ch_2(G)=0$.

\eqref{thm:irracionalsPrecis:a} By \autoref{thm:limit}.\eqref{thm:limit:c}, for $x\in[x_0,x_0+\epsilon)$ we have
\[
h^1_F(x)=\ch_2^{-x}(F^{\geq})-\ch_2^{-x}(F)=-\ch_2^{-x}(F/F^{\geq}),
\]
and this vanishes by hypothesis, so $F^{\geq}=F$ by the observation.
In the same way, for $x\in(x_0-\epsilon,x_0]$ we get $h^1_F(x)=-\ch_2^{-x}(F/F^+)=-\ch_2^{-x}(N)$.
By hypothesis this function is not identically zero near $x_0$, so $N\neq0$.
By \autoref{thm:limit}.\eqref{thm:limit:c}, the existence of a nonzero factor of slope $\nu_{0,\beta}=0$ forces $x_0$ to be a quadratic irrational; moreover $N$ is a factor of the Bridgeland limit HN filtration of $F$, hence $\sigma_{\alpha,\beta}$-semistable for all small $\alpha>0$, and its slope $\nu_{0,\beta}(N)=0$ means $\ch_2^{-x_0}(N)=0$ and $L\cdot\ch_1^{-x_0}(N)>0$, by \autoref{lem:coordenades}.\eqref{lem:coordenades:a}.
Since $F^{\geq}=F$, the object $N$ is the quotient $F/F^+$ of $F$, and the expansion of $h^1_F=-\ch_2^{-x}(N)$ is \eqref{eqn:Taylor}.

\eqref{thm:irracionalsPrecis:b} By \autoref{thm:limit}.\eqref{thm:limit:c}, $h^0_F(x)=\ch_2^{-x}(F^+)$ on $(x_0-\epsilon,x_0]$, which vanishes by hypothesis, so $F^+=0$ by the observation.
Then $h^0_F(x)=\ch_2^{-x}(N)$ on $[x_0,x_0+\epsilon)$, with $N=F^{\geq}\subset F$, and $N\neq0$ because $h^0_F$ does not vanish on $[x_0,x_0+\epsilon)$.
The rest is as in \eqref{thm:irracionalsPrecis:a}.
\end{proof}

\begin{proof}[Proof of \autoref{thm:irracionals}]
We first show that $F\in\Coh^{-x}(A)$ for $x$ close to $x_0$, that is, that every torsion-free quotient $Q$ of $F$ of positive rank has $\mu_L(Q)>-x_0$.
Let $x=\frac ab>x_0$ be a rational number such that $F\langle xL\rangle$ is IT(0).
Then the sheaf $\mu_b^*F\otimes L^{ab}$ satisfies IT(0), so it is continuously globally generated \cite[Proposition~2.13]{PareschiPopa:RegularityI}, and so is its quotient $\mu_b^*Q\otimes L^{ab}$.
Hence the first Chern class $b^2c_1(Q)+\rk(Q)\,ab\,L$ of this torsion-free sheaf is zero or effective, which gives $\mu_L(Q)\geq-x$.
Letting $x$ tend to $x_0$ we get $\mu_L(Q)\geq-x_0$, and the inequality is strict because $x_0$ is irrational.
In particular $h^2_F(x)=0$ for $x$ close to $x_0$.
By \autoref{lem:llindarFrontera}, $h^1_F$ vanishes on $[x_0,\infty)$ and on no interval $(x_0-t,x_0)$, so \autoref{thm:irracionalsPrecis}.\eqref{thm:irracionalsPrecis:a} applies, and the limit is $L\cdot\ch_1^{-x_0}(N)>0$.
\end{proof}

\subsection{\texorpdfstring{Semihomogeneous test bundles}{Semihomogeneous test bundles}}\label{subsec:fibratsProva}
The lower bound of \autoref{rem:punt} comes from the test object $\cO_A$.
Alvarado and Pareschi observed that simple semihomogeneous bundles are test objects for every rational twist: a simple semihomogeneous bundle of slope $x$ computes the cohomological rank functions at $x$ (\autoref{lem:semihomogenis} below), and the thresholds of $\cI_p$ are detected by the global generation and the zeroes of its sections \cite[Proposition~3.3]{AlvaradoPareschi:Semihomogeneous}; see also \cite{Pareschi:TorsionPoints}.

\begin{lem}[{\cite[Proposition~2.2]{AlvaradoPareschi:Semihomogeneous}; see also \cite[Lemma~3.4]{Polishchuk:BoundaryTStructures}}]\label{lem:semihomogenis}
Let $x\in\bQ$, and let $G$ be a simple semihomogeneous vector bundle of rank $\rho$ with $c_1(G)=-x\rho\,L$ in $\NS(A)_\bQ$.
Then, for every $E\in\Db(A)$ and $i\in\bZ$,
\[
h^i_{E,L}(x)=\tfrac1\rho\,\dim\Ext^i(G\otimes P_\xi,E)\qquad\text{for general }\xi\in\wA .
\]
\end{lem}

\begin{proof}
We have $\Ext^i(G\otimes P_\xi,E)\cong H^i(A,E\otimes G^\vee\otimes P_\xi^{-1})$, and $G^\vee$ is a simple semihomogeneous bundle with $c_1(G^\vee)=x\rho\,L$.
Write $x=\frac ab$ with $b>0$.
By \cite[Proposition~2.1]{AlvaradoPareschi:Semihomogeneous}, which follows from \autoref{prop:Mukai}.\eqref{prop:Mukai:b}, we have $\mu_b^*G^\vee\cong(M^{ab})^{\oplus\rho}$ for a line bundle $M$ algebraically equivalent to $L$.
Since $\mu_{b*}\mu_b^*$ is the sum of the twists by the $b^4$ elements of $\Pic^0(A)[b]$, for general $\xi$ we get
\[
\dim\Ext^i(G\otimes P_\xi,E)=b^{-4}\,h^i\bigl(A,\mu_b^*(E\otimes G^\vee\otimes P_\xi^{-1})\bigr)=b^{-4}\rho\,h^i\bigl(A,\mu_b^*E\otimes M^{ab}\otimes\mu_b^*P_\xi^{-1}\bigr)=\rho\,h^i_{E,L}(x),
\]
where the last equality is the definition of $h^i_{E,L}(x)$, because $M^{ab}\otimes L^{-ab}\in\Pic^0(A)$ and $\mu_b^*P_\xi$ is a general element of $\Pic^0(A)$.
\end{proof}

The point of the following lemma is that, combined with stability, simple semihomogeneous bundles give a vanishing for every twist by $\Pic^0(A)$, and that the Fourier--Mukai transform then detects when the bound that they give is not attained; it plays for the stability conditions $\sigma_{\alpha,\beta}$ the role that line bundles play in \cite[Lemma~6.5]{LahozRojas:ChernDegree}.
If $G$ is a simple semihomogeneous bundle, then $\sHom(G,G)$ has a filtration whose factors are elements of $\Pic^0(A)$, by \autoref{prop:Mukai}.\eqref{prop:Mukai:a}; hence for every $E\in\Db(A)$ we have
\begin{equation}\label{eqn:caracteristica}
\chi(G^\vee\otimes E,G^\vee\otimes E)=\chi\bigl(E,E\otimes\sHom(G,G)\bigr)=\rk(G)^2\,\chi(E,E).
\end{equation}

\begin{lem}[Test bundles]\label{lem:fibratsProva}
Let $E\in\Db(A)$ be an object with $\chi(E,E)\neq0$, and let $J\subset\bR$ be an open interval such that $E\in\Coh^{-x}(A)$ for every $x\in J$.
Let $G$ be a simple semihomogeneous vector bundle with $-\mu_L(G)\in J$, and let $g_1\leq g_2$ be the roots of its Hilbert polynomial $\chi_G$; they are real, symmetric with respect to $-\mu_L(G)$, and they coincide if and only if $c_1(G)\in\bQ L$.
\begin{enumerate}[{\rm (a)}]
\item\label{lem:fibratsProva:a} If $\chi(G,E)=1$, then $h^1_E$ does not vanish identically on any open interval contained in $J\cap(-\infty,g_1)$.
\item\label{lem:fibratsProva:b} If $\chi(G,E)=-1$, then $h^0_E$ does not vanish identically on any open interval contained in $J\cap(g_2,\infty)$.
\end{enumerate}
\end{lem}

\begin{proof}
Let $\rho=\rk(G)$ and $\mu=\mu_L(G)$; the statements on the roots follow from \eqref{eqn:chiSemihomogeni}.
For $\xi\in\wA$ let $G_\xi=G\otimes P_\xi$, where $P_\xi\in\Pic^0(A)$ is the line bundle parametrized by $\xi$; it is again a simple semihomogeneous bundle, with
\[
x_\beta(G_\xi)=\rho\,(\mu-\beta),\qquad\ch_2^\beta(G_\xi)=\chi_G(-\beta).
\]
Since $G_\xi$ is $\mu_L$-stable (\autoref{prop:Mukai}.\eqref{prop:Mukai:b}), we have $G_\xi\in\Coh^\beta(A)$ for $\beta<\mu$ and $G_\xi[1]\in\Coh^\beta(A)$ for $\beta\geq\mu$, and these objects are $\sigma_{\alpha,\beta}$-semistable for every $\alpha>0$ by \autoref{prop:longitud}, because $\ext^1(G_\xi,G_\xi)=2$ (\autoref{prop:Mukai}.\eqref{prop:Mukai:a}).
% The idea is to show that, under the vanishing that we want to exclude, the groups $\Ext^i(G_\xi,E)$ are concentrated in one degree, where they have dimension one, \emph{for every} $\xi\in\wA$ and not only for a general one; stability gives this, while cohomological rank functions only see the general $\xi$.

\eqref{lem:fibratsProva:a} Assume that $h^1_E$ vanishes on a neighbourhood of an irrational number $x\in J$ with $x<g_1$, and let $\beta=-x$, so that $\beta>\mu$.
By \eqref{eqn:alternada} we have $h^0_E=\chi_E$ near $x$, so the positive part $E^+$ of $E$ at $\beta$ satisfies $\chi_{E^+}=\chi_E$ by \autoref{thm:limit}.\eqref{thm:limit:c}; hence $v_L(E/E^+)=0$ and $E^+=E$, as in the proof of \autoref{thm:irracionalsPrecis}.
So for $\alpha$ small all the HN factors of $E$ with respect to $\sigma_{\alpha,\beta}$ have phase larger than $\frac12$.
On the other hand, $G_\xi[1]\in\Coh^\beta(A)$ is semistable, with $x_\beta(G_\xi[1])=\rho(\beta-\mu)>0$ and $\ch_2^\beta(G_\xi[1])=-\chi_G(x)<0$, so that $\nu_{\alpha,\beta}(G_\xi[1])<0$ for $\alpha$ small, and its phase is smaller than $\frac12$.
Therefore $\Hom(E,G_\xi[1])=0$, that is, $\Ext^1(G_\xi,E)=0$ by Serre duality.
The other groups vanish for formal reasons.
Since $E$ and $G_\xi[1]$ lie in the heart $\Coh^\beta(A)$, we have $\Hom(E,G_\xi[1][j])=0$ for $j<0$, that is, $\Ext^i(G_\xi,E)=0$ for $i\geq2$ by Serre duality.
Since $J$ is open and contains $-\mu$, there is $x'\in J$ with $x'>-\mu$; then $E$ and $G_\xi$ lie in $\Coh^{-x'}(A)$, so $\Ext^i(G_\xi,E)=0$ for $i<0$.
Hence $\hom(G_\xi,E)=\chi(G,E)=1$ for every $\xi\in\wA$.

Let $K=G^\vee\otimes E$, so that $H^i(A,K\otimes P_\xi^{-1})=\Ext^i(G_\xi,E)$.
By base change, the Fourier--Mukai transform $\Phi_{\cP}(K)$ of \autoref{subsec:FM} is an object of $\Db(\wA)$ whose derived restriction to every point is $\bC$ in degree zero, i.e.~a line bundle $M$ on $\wA$.
Since $\Phi_{\cP}$ is an equivalence \cite{Mukai:Duality}, we get $\chi(K,K)=\chi(M,M)=\chi(\cO_{\wA})=0$, which contradicts \eqref{eqn:caracteristica}.

\eqref{lem:fibratsProva:b} Assume that $h^0_E$ vanishes on a neighbourhood of an irrational number $x\in J$ with $x>g_2$, and let $\beta=-x$, so that $\beta<\mu$.
By \autoref{thm:limit}.\eqref{thm:limit:c} the non-negative part $E^{\geq}$ of $E$ at $\beta$ has $\chi_{E^{\geq}}=0$, so $E^{\geq}=0$, and for $\alpha$ small all the HN factors of $E$ with respect to $\sigma_{\alpha,\beta}$ have phase smaller than $\frac12$.
Now $G_\xi\in\Coh^\beta(A)$ is semistable, with $x_\beta(G_\xi)>0$ and $\ch_2^\beta(G_\xi)=\chi_G(x)>0$, so that $\nu_{\alpha,\beta}(G_\xi)>0$ for $\alpha$ small.
Therefore $\Hom(G_\xi,E)=0$.
Moreover $\Ext^i(G_\xi,E)=0$ for $i<0$ and, by Serre duality, for $i\geq3$, because $E$ and $G_\xi$ lie in $\Coh^\beta(A)$; and $\Ext^2(G_\xi,E)\cong\Hom(E,G_\xi)^*=0$, because $E$ and $G_\xi[1]$ lie in $\Coh^{-x'}(A)$ for $x'\in J$ with $x'<-\mu$.
Hence $\ext^1(G_\xi,E)=-\chi(G,E)=1$ for every $\xi\in\wA$, the transform $\Phi_{\cP}(K)$ is the shift by $-1$ of a line bundle, and we conclude as in \eqref{lem:fibratsProva:a}.
\end{proof}

\subsection{The basepoint-freeness threshold}\label{subsec:puntBase}
We now specialize to the ideal sheaf of a point $\cI_p$, which lies in $\Coh^{-x}(A)$ for every $x>0$.

\begin{prop}\label{prop:puntBase}
Assume that $d$ is not a square, let $(m,n)$ be a solution of $m^2-4dn^2=1$ in positive integers, and $(m_0,n_0)$ the minimal one.
\begin{enumerate}[{\rm (a)}]
\item\label{prop:puntBase:a} We have $h^0_{\cI_p}(x)>0$ for every $x>\frac{2n}{m+1}$, and $\epsilon_1(L)\geq\frac{2n}{m-1}$.
In particular
\[
\epsilon_1(L)\ \geq\ \frac{2n_0}{m_0-1}\ >\ \frac1{\sqrt d}.
\]
\item\label{prop:puntBase:b} For every irrational number $x$ in the interval $\bigl(\frac{2n_0}{m_0+1},\frac{2n_0}{m_0-1}\bigr)$, for instance for $x=\tfrac1{\sqrt d}$, the sheaf $\cI_p$ is $\sigma_{\alpha,-x}$-unstable for all sufficiently small $\alpha>0$.
Moreover $h^0_{\cI_p}$ has exactly two critical points in $(0,\infty)$: one in $\bigl(0,\frac{2n_0}{m_0+1}\bigr]$, and $\epsilon_1(L)\in\bigl[\frac{2n_0}{m_0-1},1\bigr]$.
\end{enumerate}
\end{prop}

Part \eqref{prop:puntBase:a} is sharp: both bounds are equalities when $\NS(A)=\bZ L$ (\cite{Rojas:BasepointFreeness,Ito:Remarks}).
For polarizations of type $(1,d)$ the bound for $\epsilon_1(L)$ follows from the lower bound of Alvarado and Pareschi, which is valid for polarized abelian varieties of any dimension \cite[Theorem~D]{AlvaradoPareschi:Semihomogeneous}, and from \cite[Lemma~2.2]{Ito:Remarks}. %; see the proof of \cite[Proposition~3.1]{Ito:Remarks}.
The hypothesis on $d$ is needed: if $d$ is a square, there are no solutions, and $\epsilon_1(L)=1/\sqrt d$ when $\NS(A)=\bZ L$.

\begin{proof}
Put $r=\frac{m+1}2$, so that $r(r-1)=dn^2$ and $r\geq2$, and
\[
x_1=\tfrac nr=\tfrac{2n}{m+1},\qquad x_2=\tfrac n{r-1}=\tfrac{2n}{m-1},\qquad\text{so that}\qquad x_1x_2=\tfrac1d\quad\text{and}\quad x_1<\tfrac1{\sqrt d}<x_2 .
\]
The Mukai vectors $w=(r,-nL,r-1)$ and $w'=(r-1,-nL,r)$ are primitive and isotropic, so they are the Mukai vectors of simple semihomogeneous vector bundles $F$ and $G$ (\autoref{prop:Mukai}.\eqref{prop:Mukai:d});
see \cite[Lemma~2.2]{Ito:Remarks} for their ranks when $L$ is of type $(1,d)$.
Their Hilbert polynomials are $\chi_F=dr(x-x_1)^2$ and $\chi_G=d(r-1)(x-x_2)^2$, and by Riemann--Roch
\[
\chi(F,\cI_p)=(r-1)-r=-1,\qquad\chi(G,\cI_p)=r-(r-1)=1,\qquad\chi(\cI_p,\cI_p)=-2 ,
\]
so \autoref{lem:fibratsProva} applies to $E=\cI_p$ and $J=(0,\infty)$, with $F$ in part \eqref{lem:fibratsProva:b} and $G$ in part \eqref{lem:fibratsProva:a}.

\eqref{prop:puntBase:a} The function $h^0_{\cI_p}$ is convex on $(0,\infty)$ by \autoref{cor:convex}.\eqref{cor:convex:b}, and $0\leq h^0_{\cI_p}\leq h^0_{\cO_A}=dx^2$ there, because $\cI_p\subset\cO_A$.
So if it vanishes at a point $x_0>0$, it vanishes on $(0,x_0]$.
By \autoref{lem:fibratsProva}.\eqref{lem:fibratsProva:b} it vanishes on no open interval contained in $(x_1,\infty)$, hence $h^0_{\cI_p}(x)>0$ for every $x>x_1$.
By \autoref{lem:fibratsProva}.\eqref{lem:fibratsProva:a}, $h^1_{\cI_p}$ vanishes on no open interval contained in $(0,x_2)$; since it vanishes on $[\epsilon_1(L),\infty)$ by \autoref{lem:llindarFrontera}, we get $\epsilon_1(L)\geq x_2$.
Finally $x_2=\frac1{\sqrt d}\bigl(\frac r{r-1}\bigr)^{1/2}$ decreases with $r$, so the best bound is given by the minimal solution.

\eqref{prop:puntBase:b} Let $x_1<x_2$ be the numbers attached to the minimal solution, and let $x\in(x_1,x_2)$ be irrational.
If $\cI_p$ were $\sigma_{\alpha,-x}$-semistable for arbitrarily small values of $\alpha$, it would be so for all small $\alpha$ by \autoref{thm:limit}.\eqref{thm:limit:a}, and it would be its own limit filtration at $-x$.
By \autoref{thm:limit}.\eqref{thm:limit:c}, if $\chi_{\cI_p}(x)=dx^2-1\leq0$ then $h^0_{\cI_p}=0$ on a left neighbourhood of $x$, which contradicts \eqref{prop:puntBase:a} because $x>x_1$.
If $dx^2-1>0$, then $h^1_{\cI_p}=h^0_{\cI_p}-\chi_{\cI_p}=0$ on a neighbourhood of $x$, which contradicts \autoref{lem:fibratsProva}.\eqref{lem:fibratsProva:a} because $x<x_2$.

By \autoref{thm:cadena}.\eqref{thm:cadena:a}, $h^0_{\cI_p}$ has at most two critical points in $(0,\infty)$, since $\ext^1(\cI_p,\cI_p)=4$.
It vanishes near $0$: by \autoref{thm:cadena}.\eqref{thm:cadena:b} it is given there by the Hilbert polynomial of a subobject $G_0\subset\cI_p$ in $\Coh^{-x}(A)$, and the inequalities $0\leq\chi_{G_0}\leq dx^2$ force $v_L(G_0)=(\rho,0,0)$ with $\rho\in\set{0,1}$; if $\rho=1$, the quotient $\cI_p/G_0$ would have $v_L=(0,0,-1)$, against \autoref{lem:coordenades}.\eqref{lem:coordenades:a}.
So the end point of the zero set of $h^0_{\cI_p}$ is a critical point in $(0,x_1]$.
On the other hand $\epsilon_1(L)\geq x_2$ is a critical point of $h^1_{\cI_p}$ by \autoref{lem:llindarFrontera}, hence of $h^0_{\cI_p}$, and $\epsilon_1(L)\leq1$.
\end{proof}

In the language of Alvarado and Pareschi, \autoref{prop:puntBase} answers on abelian surfaces the question of when their two thresholds coincide.
They consider the supremum $\beta^0(L)$ of the rational numbers $x>0$ such that $\cI_p\langle xL\rangle$ is IT(1), and $\beta^1(L)=\epsilon_1(L)$, which measure the zeroes and the global generation of the simple semihomogeneous bundles of slope $x$ \cite[Proposition~3.3]{AlvaradoPareschi:Semihomogeneous}, and they observe that $\beta^0(L)\leq\beta^1(L)$, with equality for principal polarizations \cite[Remark~3.4]{AlvaradoPareschi:Semihomogeneous}.
Here $\cI_p\langle xL\rangle$ is IT(1) if, for $x=\frac ab$ with $b>0$, the groups $H^i(A,\mu_b^*\cI_p\otimes L^{ab}\otimes\alpha)$ vanish for all $i\neq1$ and all $\alpha\in\Pic^0(A)$.
In terms of cohomological rank functions, $\beta^0(L)=\sup\set{x>0\mid h^0_{\cI_p}(x)=0}$.
Indeed, one inequality is clear.
For the other one, let $x'=\frac ab>0$ be such that $h^0_{\cI_p}$ vanishes on a neighbourhood of $x'$.
The groups $H^2$ vanish because $x'>0$, and if $\mu_b^*\cI_p\otimes L^{ab}\otimes\alpha$ had a non-zero section for some $\alpha$, then, pulling it back by $\mu_c$ and multiplying it by the sections of $L\otimes\alpha'$, $\alpha'\in\Pic^0(A)$, we would get $h^0_{\cI_p}\bigl(x'+\frac1{b^2c^2}\bigr)>0$ for every $c\geq1$.

\begin{cor}\label{cor:AP}
We have $\beta^0(L)=\beta^1(L)$ if and only if $\epsilon_1(L)=\frac1{\sqrt d}$.
In particular, if $d$ is not a square, then
\[
\beta^0(L)\ \leq\ \frac{2n_0}{m_0+1}\ <\ \frac1{\sqrt d}\ <\ \frac{2n_0}{m_0-1}\ \leq\ \beta^1(L).
\]
If $d$ is a square, then $\beta^0(L)=\beta^1(L)$ whenever $\cI_p$ has no actual wall in the region $\beta<0$, for instance if $\NS(A)=\bZ L$.
\end{cor}

\begin{proof}
The function $h^0_{\cI_p}$ is convex and non-negative on $(0,\infty)$ (\autoref{cor:convex}.\eqref{cor:convex:b}) and vanishes near $0$ (see the proof of \autoref{prop:puntBase}.\eqref{prop:puntBase:b}), so it vanishes exactly on $(0,\beta^0(L)]$; and $h^1_{\cI_p}$ vanishes on $[\epsilon_1(L),\infty)$ (\autoref{lem:llindarFrontera}).
If $\beta^0(L)=\beta^1(L)=x$, then $dx^2-1=\chi_{\cI_p}(x)=h^0_{\cI_p}(x)-h^1_{\cI_p}(x)=0$.
Conversely, if $\epsilon_1(L)=x=\frac1{\sqrt d}$, then $h^0_{\cI_p}(x)=h^1_{\cI_p}(x)+\chi_{\cI_p}(x)=0$, so $\beta^0(L)\geq\beta^1(L)$, and equality holds because $h^0_{\cI_p}=\chi_{\cI_p}>0$ on $(\epsilon_1(L),\infty)$.
The displayed inequalities are \autoref{prop:puntBase}.\eqref{prop:puntBase:a}, and if $d$ is a square and $\cI_p$ has no actual wall in the region $\beta<0$, then $\epsilon_1(L)=\frac1{\sqrt d}$ by \cite[Proposition~4.4]{LiSongWang:Syzygies}, which holds if $\NS(A)=\bZ L$ by \cite[Theorem~A]{Rojas:BasepointFreeness}.
\end{proof}

The two inequalities of \autoref{prop:puntBase}.\eqref{prop:puntBase:a} are also exchanged by the duality of Alvarado and Pareschi: if $\widehat L$ is the dual polarization on $\wA$, then $\widehat L^2=L^2$ and $\beta^0(L)\,\beta^1(\widehat L)=\frac1d$ \cite[Theorem~3.6]{AlvaradoPareschi:Semihomogeneous}, so the bound $\epsilon_1(\widehat L)\geq\frac{2n_0}{m_0-1}$ on $\wA$ is equivalent to the bound $\beta^0(L)\leq\frac{2n_0}{m_0+1}$ on $A$, because $\frac{2n_0}{m_0-1}\cdot\frac{2n_0}{m_0+1}=\frac1d$.

\begin{rem}[Finite subschemes]\label{rem:subesquemes}
\autoref{lem:fibratsProva} gives bounds for other thresholds.
Let $Z\subset A$ be a finite subscheme of length $k$, so that $\chi(\cI_Z,\cI_Z)=-2k$, and $h^1_{\cI_Z}\geq k-dx^2$ on $(0,\infty)$, which gives $\epsilon(Z,L)\geq\sqrt{k/d}$.
If $r$ and $c$ are positive integers with $dc^2=r(kr+1)$, then $(r,-cL,kr+1)$ is a primitive isotropic Mukai vector, and a simple semihomogeneous bundle $G$ with this Mukai vector has $\chi(G,\cI_Z)=1$ and $\chi_G=dr(x-c/r)^2$; so \autoref{lem:fibratsProva}.\eqref{lem:fibratsProva:a} and \autoref{lem:llindarFrontera} give
\[
\epsilon(Z,L)\ \geq\ \tfrac cr\ >\ \sqrt{\tfrac kd}.
\]
If $dk$ is not a square such integers exist: for a solution of $X^2-4dkY^2=1$ in positive integers, take $r=4dY^2$ and $c=2XY$.
Hence the bound $\epsilon(Z,L)\geq\sqrt{k/d}$ is never attained when $dk$ is not a square, for any $Z$ and any Picard rank.
In the same way, $h^0_{\cI_Z}(x)>0$ for $x>c/r$ whenever $dc^2=r(kr-1)$.
% When $\NS(A)=\bZ L$, the classes $w$ with $\chi(w,E)=\pm1$ to which the lemma applies are those which appear in the numerical solutions of Yanagida and Yoshioka for the class of $E$.
\end{rem}

\begin{cor}\label{cor:punt}
Assume that $\epsilon_1(L)$ is irrational, and let $p\in A$.
Then $\cI_p$ has a quotient $N$ in $\Coh^{-\epsilon_1(L)}(A)$ of negative rank, which is $\sigma_{\alpha,-\epsilon_1(L)}$-semistable for all sufficiently small $\alpha>0$, with $\ch_2^{-\epsilon_1(L)}(N)=0$ and $h^1_{\cI_p}(x)=-\ch_2^{-x}(N)$ for $x\leq\epsilon_1(L)$ close to $\epsilon_1(L)$.
\end{cor}

\begin{proof}
Let $x_0=\epsilon_1(L)$.
By \autoref{lem:llindarFrontera}, applied to $\cI_p$, the function $h^1_{\cI_p}+h^2_{\cI_p}$ vanishes on $[x_0,\infty)$ and on no interval $(x_0-\epsilon',x_0)$, and $h^2_{\cI_p}=0$ on $(0,\infty)$ because $\cI_p\in\Coh^{-x}(A)$ for $x>0$.
So \autoref{thm:irracionalsPrecis}.\eqref{thm:irracionalsPrecis:a} gives a nonzero quotient $N$ of $\cI_p$ with the stated properties.
Its rank satisfies $r_N\leq1$ by \autoref{lem:coordenades}.\eqref{lem:coordenades:b}, and $r_N\neq0$, because otherwise $0=\ch_2^{-x_0}(N)=s_N+\ell_Nx_0$ with $\ell_N=L\cdot\ch_1^{-x_0}(N)>0$ would make $x_0$ rational.
If $r_N=1$, the kernel $K$ of $\cI_p\to N$ in $\Coh^{-x_0}(A)$ has rank zero.
The long exact sequence of cohomology sheaves shows that $K$ is a sheaf, that $\cH^{-1}(N)$, which is torsion-free, is a subsheaf of $K$, hence zero, and that $K$ is a subsheaf of $\cI_p$, hence zero.
So $N=\cI_p$; then $\ch_2^{-x_0}(\cI_p)=dx_0^2-1=0$ gives $\epsilon_1(L)=x_0=1/\sqrt d$ with $d$ not a square, which contradicts \autoref{prop:puntBase}.
Hence $r_N<0$.
\end{proof}

\begin{rem}[Comparison with \cite{LiSongWang:Syzygies}]\label{rem:LSW}
Li, Song and Wang show that, if $\cI_p$ is strictly semistable on an actual wall in the region $\beta<0$, then its two stable factors $F\subset\cI_p\twoheadrightarrow Q$ are as follows, for some $r\geq1$ and some class $C$ \cite[Proposition~4.3]{LiSongWang:Syzygies}: if $r=1$, then $F\cong\cO_A(-C)$ with $C\neq0$ effective and $C^2=0$; if $r\geq2$, then $Q\cong G[1]$, where $0\to G\to F\to\cI_p\to0$ is an exact sequence of sheaves, $F$ and $G$ are simple semihomogeneous vector bundles with
\[
\ch(F)=(r,-C,r-1),\qquad\ch(G)=(r-1,-C,r),\qquad C^2=2r(r-1),
\]
and $C$ is ample.
Using the first actual wall, they obtain $\epsilon_1(L)=1/(L\cdot C)$ if it has $r=1$, and
\[
\epsilon_1(L)=\frac{L\cdot C-\sqrt{\overline\Delta}}{2d(r-1)}=\frac{2r}{L\cdot C+\sqrt{\overline\Delta}},\qquad\overline\Delta=(L\cdot C)^2-4dr(r-1),
\]
if it has $r\geq2$ \cite[Proposition~4.4]{LiSongWang:Syzygies}.
This is the smaller root of $\chi_G$, and when it is irrational the object $N$ of \autoref{cor:punt} is $G[1]$, of rank $1-r$; so \cite{LiSongWang:Syzygies} gives a more precise form of \autoref{cor:punt}, whereas our argument does not use the wall analysis and applies to every object through \autoref{thm:irracionalsPrecis}.

In the other direction, \autoref{lem:fibratsProva} shows that these formulas give bounds for \emph{every} class, and not only for the class of the first wall.
Let $C$ be a divisor class with $L\cdot C>0$ and $C^2=2r(r-1)$ for an integer $r\geq2$.
Then $(r,-C,r-1)$ and $(r-1,-C,r)$ are primitive isotropic Mukai vectors, and simple semihomogeneous bundles $F$ and $G$ with these Mukai vectors satisfy $\chi(F,\cI_p)=-1$ and $\chi(G,\cI_p)=1$.
As in the proof of \autoref{prop:puntBase}, the lemma gives
\[
h^0_{\cI_p}(x)>0\quad\text{for }x>\frac{L\cdot C+\sqrt{\overline\Delta}}{2dr},\qquad\qquad\epsilon_1(L)\ \geq\ \frac{L\cdot C-\sqrt{\overline\Delta}}{2d(r-1)},
\]
where the numbers on the right-hand sides are the larger root of $\chi_F$ and the smaller root of $\chi_G$; \autoref{prop:puntBase} is the case $C=nL$.
Together with \cite[Proposition~4.4]{LiSongWang:Syzygies} this says that, when the first actual wall of $\cI_p$ has rank at least two, $\epsilon_1(L)$ is the \emph{maximum} of the numbers $\frac{L\cdot C-\sqrt{\overline\Delta}}{2d(r-1)}$ over all pairs $(r,C)$ as above, and the first critical point of $h^0_{\cI_p}$ is the minimum of the numbers $\frac{L\cdot C+\sqrt{\overline\Delta}}{2dr}$.
Combined with \cite[Proposition~4.4]{LiSongWang:Syzygies}, \autoref{prop:puntBase} also says that $\cI_p$ has an actual wall in the region $\beta<0$ whenever $d$ is not a square, and that this wall contains in its closed half-disc the numerical wall with end points $-\frac{2n_0}{m_0-1}$ and $-\frac{2n_0}{m_0+1}$, which is the actual wall when $\NS(A)=\bZ L$; when $d$ is a square there may be none \cite[Example~8.2]{LiSongWang:Syzygies}.
\end{rem}

Finally, we describe the functions of $\cI_p$ in terms of its first wall, which illustrates \autoref{thm:limit} and \autoref{thm:cadena}.

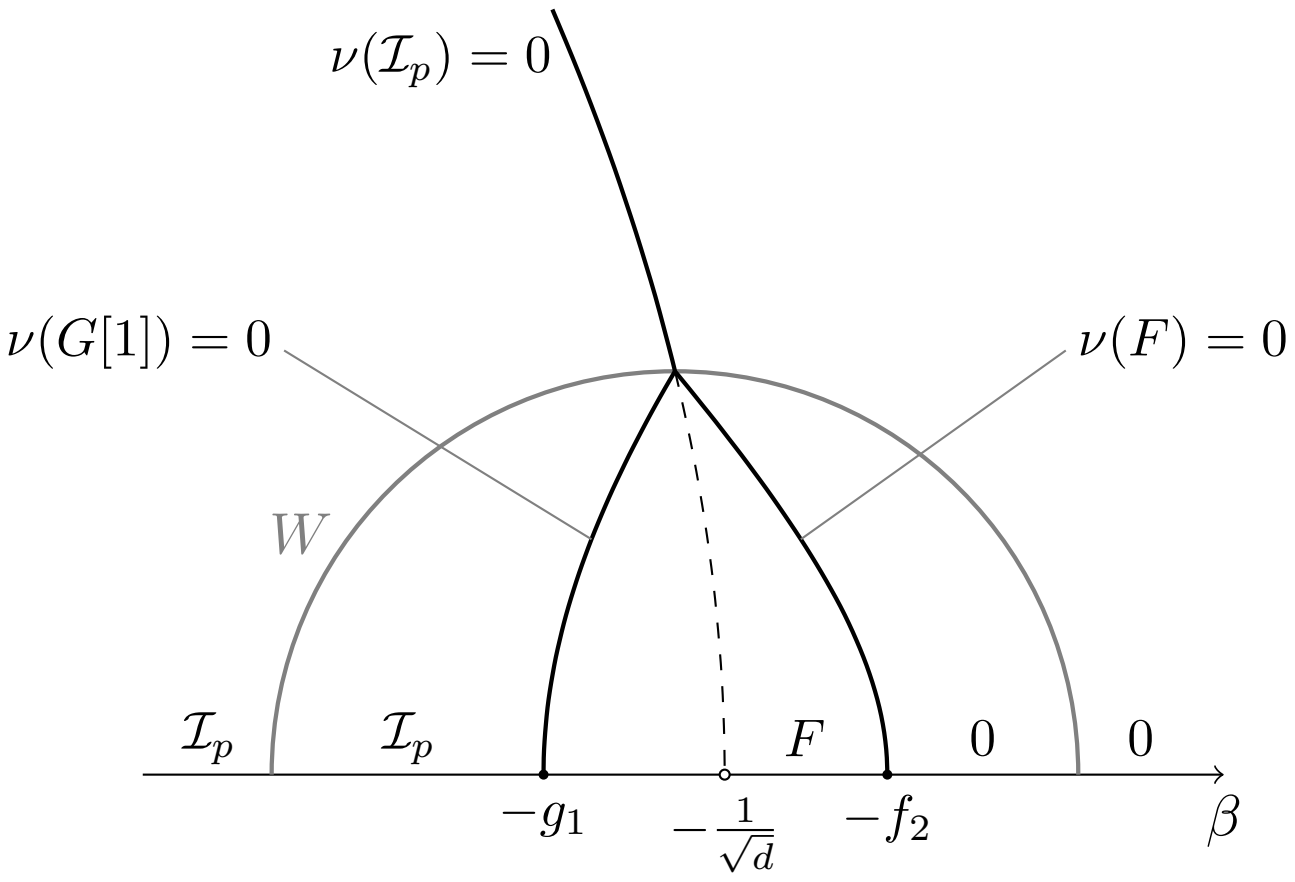
\begin{figure}[ht]
\centering
\begin{tikzpicture}[scale=1.1]
\draw[->] (-3.2,0)--(3.3,0) node[below]{$\beta$};
\draw[gray,thick] (2.425,0) arc (0:180:2.425);
\node[gray] at (-2.25,1.45) {$W$};
\draw[thick] plot[smooth] coordinates {(-0.737,4.600) (-0.656,4.408) (-0.578,4.217) (-0.503,4.025) (-0.431,3.833) (-0.362,3.642) (-0.297,3.450) (-0.234,3.258) (-0.175,3.067) (-0.118,2.875) (-0.066,2.683) (-0.016,2.492) (0.000,2.425)};
\draw[dashed] plot[smooth] coordinates {(0.000,2.425) (0.030,2.300) (0.072,2.108) (0.111,1.917) (0.146,1.725) (0.178,1.533) (0.206,1.342) (0.231,1.150) (0.251,0.958) (0.268,0.767) (0.282,0.575) (0.291,0.383) (0.297,0.192) (0.299,0.000)};
\draw[thick] plot[smooth] coordinates {(0.000,2.425) (0.083,2.324) (0.164,2.223) (0.245,2.122) (0.323,2.021) (0.401,1.920) (0.476,1.819) (0.550,1.718) (0.621,1.617) (0.690,1.516) (0.757,1.415) (0.821,1.314) (0.882,1.213) (0.940,1.112) (0.995,1.011) (1.045,0.910) (1.091,0.808) (1.133,0.707) (1.170,0.606) (1.202,0.505) (1.229,0.404) (1.250,0.303) (1.265,0.202) (1.274,0.101) (1.277,0.000)};
\draw[thick] plot[smooth] coordinates {(0.000,2.425) (-0.059,2.324) (-0.116,2.223) (-0.171,2.122) (-0.224,2.021) (-0.276,1.920) (-0.325,1.819) (-0.373,1.718) (-0.418,1.617) (-0.461,1.516) (-0.502,1.415) (-0.540,1.314) (-0.576,1.213) (-0.609,1.112) (-0.640,1.011) (-0.668,0.910) (-0.693,0.808) (-0.716,0.707) (-0.735,0.606) (-0.752,0.505) (-0.766,0.404) (-0.776,0.303) (-0.784,0.202) (-0.789,0.101) (-0.790,0.000)};
\fill (1.277,0) circle (0.03) node[below]{\small $-f_2$};
\fill (-0.790,0) circle (0.03) node[below]{\small $-g_1$};
\draw[fill=white] (0.299,0) circle (0.03);
\node[below] at (0.299,-0.02) {\small $-\tfrac1{\sqrt d}$};
\node[left] at (-0.62,4.3) {\small $\nu(\cI_p)=0$};
\draw[thin,gray] (0.757,1.415)--(2.35,2.55);
\node[right] at (2.3,2.6) {\small $\nu(F)=0$};
\draw[thin,gray] (-0.502,1.415)--(-2.35,2.55);
\node[left] at (-2.3,2.6) {\small $\nu(G[1])=0$};
\node at (0.78,0.22) {\small $F$};
\node at (-1.6,0.22) {\small $\cI_p$};
\node at (1.85,0.22) {\small $0$};
\node at (-2.8,0.22) {\small $\cI_p$};
\node at (2.8,0.22) {\small $0$};
\end{tikzpicture}
\caption{\small The first wall of $\cI_p$ on the abelian surface of Ito and of Li, Song and Wang (\autoref{ex:puntCadena}), in the $(\alpha,\beta)$-plane, near $\beta=-\frac14$. The curve $\nu_{\alpha,\beta}(\cI_p)=0$ is drawn above the wall $W$; its continuation (dashed) would reach the boundary at $-\frac1{\sqrt d}$.
At the top of $W$ it splits into the curves $\nu_{\alpha,\beta}=0$ of the two HN factors $F$ and $G[1]$, which reach the boundary at $-f_2$ and $-g_1$.
The labels on the boundary give the positive part of $\cI_p$.}\label{fig:Ito}
\end{figure}

\begin{ex}[The functions of the ideal sheaf of a point]\label{ex:puntCadena}
Let $J=(0,\infty)$; since $\ext^1(\cI_p,\cI_p)=4$, the function $h^0_{\cI_p}$ has at most two critical points in $J$ by \autoref{thm:cadena}.\eqref{thm:cadena:a}.
If $\cI_p$ has no actual wall in the region $\beta<0$, it is its own limit filtration at every irrational point of $(-\infty,0)$, the chain is $0\to\cI_p$, and $h^0_{\cI_p}=\max\set{0,dx^2-1}$, with a corner $2\sqrt d=\sqrt{\odisc(\cI_p)}$ at $1/\sqrt d$; by \autoref{cor:AP} this only happens if $d$ is a square.

Assume now that the first actual wall $W$ has rank $r\geq2$, in the terminology of \autoref{rem:LSW} (the case $r=1$ is similar), and let $F$ and $G[1]$ be the two stable factors of $\cI_p$ along $W$.
They are semistable everywhere in the $(\alpha,\beta)$-plane, by \autoref{prop:longitud}, since $\ext^1(F,F)=\ext^1(G,G)=2$.
Let $w_-<w_+$ be the points, in the coordinate $x=-\beta$, in which $W$ ends, let $f_2$ be the larger root of $\chi_F=drx^2-(L\cdot C)x+r-1$ and $g_1$ the smaller root of $\chi_G=d(r-1)x^2-(L\cdot C)x+r$; both polynomials have discriminant $\overline\Delta$, and $\chi_F-\chi_G=dx^2-1$.
For $x\notin[w_-,w_+]$ the object $\cI_p$ is its own limit filtration at $-x$, while for $x\in(w_-,w_+)$ its limit filtration is $F\subset\cI_p$.
So \autoref{thm:limit}.\eqref{thm:limit:c} and continuity give
\[
h^0_{\cI_p}(x)=\begin{cases}0&0\leq x\leq f_2,\\[-4pt] \chi_F(x)&f_2\leq x\leq g_1,\\[-4pt] dx^2-1&x\geq g_1,\end{cases}
\qquad
h^1_{\cI_p}(x)=\begin{cases}1-dx^2&0\leq x\leq f_2,\\[-4pt] \chi_G(x)&f_2\leq x\leq g_1,\\[-4pt] 0&x\geq g_1,\end{cases}
\]
with $w_-\leq f_2<1/\sqrt d<g_1\leq w_+$, where the strict inequalities are \cite[(4.11)]{LiSongWang:Syzygies}; in particular $g_1=\epsilon_1(L)$, in agreement with \cite[Proposition~4.4]{LiSongWang:Syzygies}.
The chain is $0\to F\to\cI_p$, with the two semirigid pieces $F$ and $G[1]$, so the bound of \autoref{thm:cadena}.\eqref{thm:cadena:a} is attained, and both corners are equal to $\sqrt{\overline\Delta}$; in Picard rank one $\overline\Delta=0$, and both critical points are of class $C^1$.

For instance, Ito and Li, Song and Wang show that there are abelian surfaces with $\NS(A)=\bZ L\oplus\bZ C$, $L^2=34$, $L\cdot C=12$ and $C^2=4$, on which $\epsilon_1(L)=\frac{6-\sqrt2}{17}$ is irrational \cite[Corollary~1.4]{Ito:Remarks}, \cite[Example~8.1]{LiSongWang:Syzygies}; there $r=2$ and $G=\cO_A(-C)$ \cite[Example~8.1]{LiSongWang:Syzygies}, so that the object $N$ of \autoref{cor:punt} is $\cO_A(-C)[1]$.
The formulas above give in addition the first critical point $f_2=\frac{6+\sqrt2}{34}$ of $h^0_{\cI_p}$, and two corners of size $2\sqrt2$ on both sides of $1/\sqrt{17}$, while the wall $W$ ends at $w_\pm=\frac14\pm\frac1{4\sqrt{17}}$, which are not critical points (\autoref{fig:Ito}).
\end{ex}

So a critical point is not, in general, a point where a wall reaches the boundary $\alpha=0$, but a point where the curve $\nu_{\alpha,\beta}(C_j)=0$ of a piece does.
In Picard rank one the two coincide for semirigid pieces, since the curve $\nu_{\alpha,\beta}=0$ and the walls of a semihomogeneous bundle $N$ with $c_1(N)\in\bQ L$ all end at $\mu_L(N)$; this is why the critical points of $\cI_p$ are the end points of its first wall in \cite{Rojas:BasepointFreeness}.

In Picard rank one, \autoref{prop:distancia} also gives the distance between the two critical points.

\begin{ex}[The ideal sheaf of a point in Picard rank one]\label{ex:distanciaPunt}
Let $\NS(A)=\bZ L$ with $d$ not a square, let $(m_0,n_0)$ be the minimal positive solution of $m^2-4dn^2=1$, and put $r=\frac{m_0+1}2$, so that $r(r-1)=dn_0^2$.
By \cite[Theorem~A]{Rojas:BasepointFreeness} and \cite[Theorem~1.3 and Remark~3.4]{Ito:Remarks}, the function $h^0_{\cI_p}$ has two critical points in $(0,\infty)$, both of class $C^1$, namely
\[
x_1=\frac{n_0}r=\frac{2n_0}{m_0+1}\qquad\text{and}\qquad x_2=\frac{n_0}{r-1}=\frac{2n_0}{m_0-1}=\epsilon_1(L),
\]
and $h^0_{\cI_p}$ vanishes on $(0,x_1]$.
\autoref{thm:cadena} determines the classes of the two pieces.
Since the corners vanish, $\chi_{C_j}$ has a double root at $x_j$ by \autoref{thm:cadena}.\eqref{thm:cadena:c}, so $v_L(C_j)=r_j\,(1,-2dx_j,dx_j^2)$; since $v_L(C_1)+v_L(C_2)=v_L(\cI_p)=(1,0,-1)$, we get
\[
v_L(C_1)=(r,-2dn_0,r-1),\qquad v_L(C_2)=-(r-1,-2dn_0,r),\qquad\chi_L(C_1,C_2)=-1,
\]
the classes of the simple semihomogeneous bundles of Mukai vectors $(r,-n_0L,r-1)$ and of the shift of $(r-1,-n_0L,r)$, that is, of the pieces $F$ and $G[1]$ of \autoref{ex:puntCadena} with $C=n_0L$.
In particular $h^0_{\cI_p}=\chi_{C_1}=dr(x-x_1)^2$ and $h^1_{\cI_p}=h^0_{\cI_p}-\chi_{\cI_p}=d(r-1)(x_2-x)^2$ on $[x_1,x_2]$, by \autoref{thm:cadena}.\eqref{thm:cadena:b}.
The bound \eqref{eqn:distanciaC1} is attained, and $x_2-x_1=1/\sqrt{d\,r(r-1)}=1/(dn_0)$.
Since $\ch(\cI_p)$ and $\dim\Ext^1(\cI_p,\cI_p)=4$ do not depend on $d$, while $dn_0\geq d$, there is no lower bound for the distance between critical points in terms of these invariants.
\end{ex}

In contrast with \autoref{thm:irracionals}, at a rational threshold the order of vanishing can be two: in \autoref{ex:distanciaPunt}, $h^1_{\cI_p}(x)=d(r-1)\bigl(\epsilon_1(L)-x\bigr)^2$ on the left of $\epsilon_1(L)$.

\subsection{\texorpdfstring{Irrational critical points in Picard rank one}{Irrational critical points in Picard rank one}}\label{subsec:rangU}
All the critical points computed so far on abelian surfaces with $\NS(A)=\bZ L$ are rational: those of semihomogeneous bundles, which are the double roots of their Hilbert polynomials, and those of the ideal sheaf of a point (\cite{Rojas:BasepointFreeness,Ito:Remarks}).
For $\cI_p$ the reason is given by \autoref{lem:fibratsProva}: there are semihomogeneous bundles $G$ with $\chi(G,\cI_p)=\pm1$, and they force two of the functions of $\cI_p$ to be non-zero near the root $1/\sqrt d$ of its Hilbert polynomial, when this root is irrational.
In this subsection we show that this is the only obstruction for the very general stable sheaf with a given Mukai vector, by a theorem of Yoshioka on Fourier--Mukai transforms; as a consequence, irrational critical points and irrational thresholds exist on every polarized abelian surface of Picard rank one.

We use the Mukai vectors and the Mukai pairing of \autoref{subsec:semihomogenis}.
When $\NS(A)=\bZ L$, the pairing of $u=(r,cL,s)$ and $u'=(r',c'L,s')$ is $2dcc'-rs'-r's$, which is the form $\langle v_L(u),v_L(u')\rangle$ of \autoref{subsec:murs}.
For a primitive Mukai vector $u$ of positive rank with $\langle u,u\rangle>0$ we denote by $M_L(u)$ the moduli space of $L$-stable sheaves with Mukai vector $u$.
If $\NS(A)=\bZ L$, it is a non-empty, smooth and irreducible quasi-projective variety of dimension $\langle u,u\rangle+2$ \cite[Theorem~0.1]{Yoshioka:ModuliAbelian}; see also \cite[Section~1 and Proposition~2.1]{Yoshioka:FourierMukai}, where this result is quoted.
Finally, since $\odisc(u)=2d\langle u,u\rangle>0$, the Hilbert polynomial $\chi_u$ has two real roots $c_-<c_+$, and
\begin{equation}\label{eqn:arrels}
c_-<-\mu_L(u)<c_+,\qquad\text{because}\qquad\chi_u\bigl(-\mu_L(u)\bigr)=-\frac{\odisc(u)}{4d\,\rk(u)}<0 .
\end{equation}

\begin{prop}\label{prop:rangU}
Let $(A,L)$ be a polarized abelian surface over $\bC$ with $\NS(A)=\bZ L$, and let $u$ be a primitive Mukai vector of positive rank with $\langle u,u\rangle>0$.
Assume that $\langle u,w\rangle\neq\pm1$ for every isotropic Mukai vector $w$.
Then, for a very general sheaf $E\in M_L(u)$, at every point at most one of the functions $h^k_{E,L}$ is non-zero; more precisely, if $c_-<c_+$ are the roots of $\chi_u$,
\[
h^0_{E,L}=\begin{cases}0&\text{on }(-\infty,c_+],\\[-4pt] \chi_u&\text{on }[c_+,\infty),\end{cases}\qquad
h^1_{E,L}=\begin{cases}-\chi_u&\text{on }[c_-,c_+],\\[-4pt] 0&\text{elsewhere},\end{cases}\qquad
h^2_{E,L}=\begin{cases}\chi_u&\text{on }(-\infty,c_-],\\[-4pt] 0&\text{on }[c_-,\infty).\end{cases}
\]
In particular:
\begin{enumerate}[{\rm (a)}]
\item\label{prop:rangU:a} The critical points of the functions $h^k_{E,L}$ are $c_-$ and $c_+$, the corners are equal to $\sqrt{\odisc(u)}$, and $c_\pm$ are irrational if and only if $2d\langle u,u\rangle$ is not a square.
\item\label{prop:rangU:b} The IT(0)-threshold of $E$ is $\tau_L(E)=c_+$.
\item\label{prop:rangU:c} $E$ is $\sigma_{\alpha,\beta}$-semistable for every $\alpha>0$ and every $\beta<\mu_L(u)$.
\end{enumerate}
\end{prop}

So the very general sheaf of $M_L(u)$ behaves like a line bundle $M$ with $c_1(M)\notin\bQ L$ on a surface of higher Picard rank (\autoref{ex:fibratsLinia}): it satisfies the index theorem at every twist, it is never destabilized, and at $\beta=-c_+$ it is its own limit filtration, with slope zero.
The hypothesis on $u$ is discussed in \autoref{rem:rangU}.
The idea of the proof is that, by \autoref{lem:semihomogenis}, the vanishing of all but one of the numbers $h^k_{E,L}(x)$ at a rational point $x$ says that the Fourier--Mukai transform of $E$ defined by the simple semihomogeneous bundles of slope $-x$ is a sheaf up to shift, at least generically; Yoshioka proved that this holds for the general stable sheaf, unless its transform is an extension of two semihomogeneous sheaves, which is a numerical condition on $u$.

\begin{proof}
\emph{Step 1: test families.}
Let $x=\frac ab$ with $b>0$, $\gcd(a,b)=1$ and $\gcd(b,d)=1$; these numbers form a dense subset of $\bR$.
The Mukai vector $w_x=(b^2,-abL,da^2)$ is primitive and isotropic, so the moduli space $Y_x=M_L(w_x)$ is an abelian surface, whose points are simple semihomogeneous vector bundles of rank $b^2$ with $c_1=-x\,b^2L$ \cite[Proposition~4.2 and its proof]{Yoshioka:FourierMukai}.
It is a fine moduli space, because $\langle w_x,(r',0,s')\rangle=-b^2s'-da^2r'$ is equal to $1$ for suitable integers $r'$ and $s'$ \cite[Theorem~A.6]{Mukai:ModuliBundlesK3}. % the same criterion is used in [Yos09, proof of Lemma 3.2]
Let $\cG$ be a universal family on $A\times Y_x$, which is locally free, and for $y\in Y_x$ let $G_y$ be the corresponding bundle on $A$.
The functor
\[
\Phi_x\colon\Db(A)\to\Db(Y_x),\qquad\Phi_x(E)=Rp_{2*}\bigl(p_1^*E\otimes\cG^\vee\bigr),
\]
is an equivalence, because it is a shift of the inverse of the equivalence $\Db(Y_x)\to\Db(A)$ with kernel $\cG$; and every equivalence between the derived categories of two abelian surfaces is, up to shift, of the form considered in \cite[Section~3.1]{Yoshioka:FourierMukai} (Mukai, Orlov; see \cite[Theorem~1.4]{Yoshioka:FourierMukai}).
By base change, the derived restriction of $\Phi_x(E)$ to a point $y\in Y_x$ computes the spaces $\Ext^i(G_y,E)$.
Fix $y_0\in Y_x$ and let $G=G_{y_0}$.
The morphism $\wA\to Y_x$ which maps $\xi$ to the point of $G\otimes P_\xi$ has finite fibres, because $G\otimes P_\xi\cong G$ implies $P_\xi^{b^2}\cong\cO_A$; so it is surjective, and \autoref{lem:semihomogenis} gives
\begin{equation}\label{eqn:generic}
h^i_{E,L}(x)=\frac1{b^2}\dim\Ext^i(G_y,E)\qquad\text{for every }E\in\Db(A)\text{ and general }y\in Y_x .
\end{equation}

\emph{Step 2: the theorem of Yoshioka.}
We claim that there is a sheaf $E_x\in M_L(u)$ such that $\Phi_x(E_x)$ is a sheaf up to shift.
Note that $L$ is general with respect to $u$ in the sense of \cite[Definition~1.1]{Yoshioka:FourierMukai}, because $\NS(A)=\bZ L$.
If the claim is false, then by \cite[Theorem~3.1]{Yoshioka:FourierMukai} there are an integer $k$ and, for a general $E\in M_L(u)$, an exact triangle
\[
A_0\longrightarrow\Phi_x(E)[k]\longrightarrow A_1[-1]\longrightarrow A_0[1],
\]
where $A_0$ and $A_1$ are semistable sheaves on $Y_x$ with Mukai vectors $n_0v_0$ and $n_1v_1$, the vectors $v_0,v_1$ are primitive and isotropic, $\langle v_0,v_1\rangle=-1$, and $(n_0-1)(n_1-1)=0$.
The equivalence $\Phi_x$ induces an isometry between the lattices of Mukai vectors of $A$ and of $Y_x$ \cite[Proposition~4.5]{Yoshioka:FourierMukai}.
So $u=\pm(n_0u_0-n_1u_1)$ for isotropic Mukai vectors $u_0,u_1$ on $A$ with $\langle u_0,u_1\rangle=-1$, hence $\langle u,u_0\rangle=\pm n_1$ and $\langle u,u_1\rangle=\mp n_0$; one of these two numbers is $\pm1$, which contradicts the hypothesis.

\emph{Step 3: an open condition.}
For $i\in\set{0,1,2}$ let $T^i_x\subset M_L(u)$ be the set of sheaves $E$ such that $\Ext^i(G_y,E)=0$ for general $y\in Y_x$.
It is open: in a flat family of sheaves $\cE_t$ parametrized by a scheme $T$, the set of pairs $(t,y)$ with $\Ext^i(G_y,\cE_t)\neq0$ is closed in $T\times Y_x$ by semicontinuity, and the image of its complement under the projection to $T$ is open, because this projection is flat; and $M_L(u)$ is a geometric quotient of the base of such a family by a group action.
If $\Phi_x(E)\cong S[-j]$ for a coherent sheaf $S$ on $Y_x$, then the derived restriction of $\Phi_x(E)$ to a point at which $S$ is locally free is concentrated in degree $j$, so $E\in T^i_x$ for $i\neq j$.
Hence the open set
\[
U_x=(T^0_x\cap T^1_x)\cup(T^0_x\cap T^2_x)\cup(T^1_x\cap T^2_x)
\]
contains $E_x$, and it is dense because $M_L(u)$ is irreducible.
By \eqref{eqn:generic}, for $E\in U_x$ at most one of the numbers $h^0_{E,L}(x)$, $h^1_{E,L}(x)$, $h^2_{E,L}(x)$ is non-zero.

\emph{Step 4: the functions.}
Let $E$ be a point of the intersection of the countably many dense open sets $U_x$, and write $h^k_E=h^k_{E,L}$ and $\mu=\mu_L(u)$.
Since $E$ is a $\mu_L$-semistable torsion-free sheaf, $E\in\Coh^{-x}(A)$ for $x>-\mu$ and $E[1]\in\Coh^{-x}(A)$ for $x\leq-\mu$.
By \eqref{eqn:alternada} and \autoref{thm:LR}.\eqref{thm:LR:c} this gives $h^2_E=0$ on $[-\mu,\infty)$, $h^0_E=0$ on $(-\infty,-\mu]$, and $h^0_E-h^1_E+h^2_E=\chi_u$ on $\bR$.
Now let $x$ be as in Step~1.
If $\chi_u(x)>0$, the only non-zero number among the $h^k_E(x)$ has even index and is equal to $\chi_u(x)$; by \eqref{eqn:arrels} the index is $0$ if $x>c_+$ and $2$ if $x<c_-$.
If $\chi_u(x)<0$, the non-zero number is $h^1_E(x)=-\chi_u(x)$, and if $\chi_u(x)=0$ the three numbers vanish.
So the formulas of the statement hold on a dense set, and everywhere by continuity (\autoref{thm:LR}.\eqref{thm:LR:a}).

\emph{Step 5.}
The derivative of $\chi_u$ at $c_\pm$ is $\pm\sqrt{\odisc(u)}$, so the three functions are not differentiable at their critical points $c_\pm$, with corner $\sqrt{\odisc(u)}$; and $c_\pm=\bigl(-L\cdot\ch_1(u)\pm\sqrt{\odisc(u)}\bigr)/2d\rk(u)$ is irrational if and only if $\odisc(u)=2d\langle u,u\rangle$ is not a square.
This is \eqref{prop:rangU:a}.
By \autoref{thm:criteriIT}, for a rational number $x_0$ the twist $E\langle x_0L\rangle$ is IT(0) if and only if $x_0>c_+$, which gives \eqref{prop:rangU:b}.
Finally, $h^0_E$ and $h^1_E$ are never both non-zero, so $E$ is $\sigma_{\alpha,\beta}$-semistable for every $\alpha>0$ and $\beta<\mu$ by \cite[Proposition~7.1]{LahozRojas:ChernDegree}, which is \eqref{prop:rangU:c}.
\end{proof}

\begin{ex}[Rank two]\label{ex:rangU}
Let $\NS(A)=\bZ L$ and $u=(2,L,-2)$, the Mukai vector of the sheaves of rank two with $c_1=L$ and $c_2=d+2$.
It is primitive, $\langle u,u\rangle=2d+8$, and $\langle u,(r',c'L,s')\rangle=2dc'-2s'+2r'$ is even for every Mukai vector, so the hypothesis of \autoref{prop:rangU} holds.
We have $\mu_L(u)=\frac12$, $\chi_u(x)=2dx^2+2dx-2$ and $\odisc(u)=4d(d+4)$, which is not a square because $(d+1)^2<d(d+4)<(d+2)^2$.
Hence, for a very general $E\in M_L(u)$,
\[
h^0_{E,L}(x)=\max\set{0,\,2dx^2+2dx-2}\quad\text{for }x\geq-\tfrac12,\qquad\tau_L(E)=c_+=\frac{-d+\sqrt{d(d+4)}}{2d} .
\]
So $c_+$ is an irrational critical point of $h^0_{E,L}$, with corner $2\sqrt{d(d+4)}$, and an irrational threshold at which $h^1_{E,L}$ vanishes to order one, as in \autoref{thm:irracionals}.
For a principal polarization, $c_+=\frac{\sqrt5-1}2$ and $c_-=-\frac{\sqrt5+1}2$.
In the language of \autoref{thm:cadena}, on $J=(-\frac12,\infty)$ the chain is $0\to E$: its only piece is $E$ itself, which is not semirigid, since $\ext^1(E,E)=2d+10$.
\end{ex}

\begin{rem}[The hypotheses of \autoref{prop:rangU}]\label{rem:rangU}
The hypothesis on $u$ cannot be removed.
Let $w$ be a primitive isotropic Mukai vector of positive rank with $\langle u,w\rangle=\pm1$ and $\mu_L(w)<\mu_L(u)$, and let $G$ be a simple semihomogeneous bundle with Mukai vector $w$.
Then $\chi(G,E)=\mp1$ for every $E\in M_L(u)$, the number $-\mu_L(w)$ is the double root of $\chi_G$, and $\chi_u(-\mu_L(w))=\chi(G,E)/\rk(G)$.
By \autoref{lem:fibratsProva}, applied on $J=(-\mu_L(u),\infty)$, the functions $h^0_{E,L}$ and $h^1_{E,L}$ are both non-zero at points arbitrarily close to $-\mu_L(w)$, for \emph{every} $E\in M_L(u)$.
In fact the hypothesis of \autoref{prop:rangU} fails exactly when $u=\pm(u_0-nu_1)$ for isotropic Mukai vectors $u_0,u_1$ with $\langle u_0,u_1\rangle=-1$ and $n=\frac12\langle u,u\rangle$: given $w$ with $\langle u,w\rangle=\epsilon\in\set{1,-1}$, take $u_1=w$ and $u_0=-\epsilon u+nw$.
We do not know whether the critical points of the very general sheaf of such a class are always rational.

We say \emph{very general} because the proof imposes countably many open conditions, one for each rational number $x$ whose denominator is prime to $d$.
%; we do not know whether finitely many of them imply the others, that is, whether only finitely many of the walls of $u$ which approach the boundary points $-c_\pm$ destabilize some sheaf of $M_L(u)$.
Finally, the assumption on the Picard rank is used to know that $L$ is general with respect to $u$ and to make the hypothesis on $u$ explicit; \cite[Theorem~3.1]{Yoshioka:FourierMukai} holds on every abelian surface.
\end{rem}

\subsection{Continuous rank functions}\label{subsec:rangContinu}
Throughout, $a\colon X\to A$ is a morphism from a complex projective variety to the polarized abelian surface $(A,L)$, $\cL$ is a line bundle on $X$ and $T\subset X$ is a closed subscheme.

For an integer $b>0$ consider the cartesian square
\[
\xymatrix{
X^{(b)}\ar[r]^-{\mu'_b}\ar[d]_{a_b} & X\ar[d]^{a}\\
A\ar[r]^-{\mu_b} & A,
}
\]
let $T^{(b)}=\mu_b'^{-1}(T)$, $\cL^{(b)}=\mu_b'^*\cL$, and for $x=e/b^2\in\bQ$ let
\[
\phi_T(x)=b^{-4}\,\rk\Bigl(H^0\bigl(X^{(b)},\cL^{(b)}\otimes a_b^*(L^{e}\otimes\alpha)\bigr)\longrightarrow H^0\bigl(T^{(b)},\cL^{(b)}\otimes a_b^*(L^{e}\otimes\alpha)_{|T^{(b)}}\bigr)\Bigr)
\]
for general $\alpha\in\Pic^0(A)$.
This is the continuous rank function $h^0_a(X_{|T},\cL\otimes a^*L^{x})$ of \cite[Definition~4.1]{BarjaPardiniStoppino:LinearSystems}, written with our notation; it does not depend on the representation $x=e/b^2$ \cite[Proposition~2.5]{BarjaPardiniStoppino:LinearSystems}.
The normalization by $b^2x\in\bZ$ agrees with the one used for $h^k_{F,L}$ in the introduction, with $x=e'/b'$ and the twist $L^{e'b'}$, because $\mu_{b'}^*L$ is algebraically equivalent to $L^{b'^2}$.

\begin{lem}\label{lem:BPS}
For $G\in\Db(X)$, $i\in\bZ$ and $x=e/b^2\in\bQ$, the generic value of $b^{-4}h^i\bigl(X^{(b)},\mu_b'^*G\otimes a_b^*(L^{e}\otimes\alpha)\bigr)$, for $\alpha\in\Pic^0(A)$, is $h^i_{Ra_*G}(x)$.
In particular, for every $x\in\bR$,
\[
\phi_T(x)=h^0_{Ra_*\cL}(x)-h^0_{Ra_*(\cL\otimes\cI_T)}(x).
\]
\end{lem}

\begin{proof}
Since $\mu_b$ is flat, flat base change gives $\mu_b^*Ra_*G\cong Ra_{b*}\mu_b'^*G$, and the projection formula gives
\[
H^i\bigl(A,\mu_b^*Ra_*G\otimes L^{e}\otimes\alpha\bigr)\cong H^i\bigl(X^{(b)},\mu_b'^*G\otimes a_b^*(L^{e}\otimes\alpha)\bigr).
\]
Taking generic values over $\alpha\in\Pic^0(A)$ and dividing by $b^4$ gives the first statement, by the definition of $h^i_{Ra_*G}$ recalled in the introduction.
For the second one, assume first that $x$ is rational.
The kernel of the restriction map in the definition of $\phi_T(x)$ is $H^0$ of $\cL^{(b)}\otimes\cI_{T^{(b)}}\otimes a_b^*(L^{e}\otimes\alpha)$, and $\cI_{T^{(b)}}=\mu_b'^*\cI_T$ because $\mu_b'$ is flat.
So the rank is the difference of two values of $h^0$, which are computed by $Ra_*\cL$ and by $Ra_*(\cL\otimes\cI_T)$ by the first statement; note that the same general $\alpha$ can be used for both.
The right-hand side is a continuous function of $x\in\bR$ by \cite[Theorem~3.2]{JiangPareschi:CohomologicalRankFunctions}, so it is the continuous extension of $\phi_T$ to $\bR$; this is the extension of \cite[Theorem~4.2]{BarjaPardiniStoppino:LinearSystems}, which is stated there when $a_{|T}$ is strongly generating.
\end{proof}

For a sheaf $G$ on $X$ we have $h^0_{Ra_*G}=h^0_{a_*G}$, because the cohomology sheaves of $Ra_*G$ sit in non-negative degrees.

\begin{cor}\label{cor:rangContinu}
Let $a\colon X\to A$ be a morphism from a complex projective variety, $\cL$ a line bundle on $X$ and $T\subset X$ a closed subscheme.
Then there are finitely many real numbers, each rational or a quadratic irrational, such that $\phi_T$ is a polynomial of degree at most two with rational coefficients on each of the closed intervals that they determine; their number is at most the sum of the bounds of \autoref{cor:nombre} for $Ra_*\cL$ and for $Ra_*(\cL\otimes\cI_T)$.
The same holds for the functions $h^i_{Ra_*G,L}$, for every $G\in\Db(X)$ and $i\in\bZ$.
\end{cor}

\begin{proof}
By \autoref{lem:BPS}, the function $h^i_{Ra_*G,L}$ is a cohomological rank function of an object of $\Db(A)$, and $\phi_T$ is the difference of two of them; we apply \autoref{thm:principal} and \autoref{cor:nombre}.
\end{proof}

No assumption on $a$ is needed.
In particular $\phi_T$ is differentiable outside a finite set, and the boundary points of $\set{\phi_T=0}$ are rational or quadratic irrationals, as in the proof of \autoref{cor:llindars}.
In the proofs of Clifford--Severi inequalities one deduces an inequality between the values of two continuous rank functions $f$ and $g$ from an inequality $D^-f(t)\geq c\,D^-g(t)$ between their left derivatives at the rational points of an interval \cite{BarjaPardiniStoppino:LinearSystems}, \cite[Theorem~3.1]{Jiang:SeveriType}; %, \cite[Proposition~2.1]{DuJiangZhang:SurfacesPg2};
by \autoref{cor:rangContinu} this is immediate, since on each of the finitely many pieces $f-cg$ is a polynomial whose derivative is non-negative at the rational points, hence everywhere.

%\bibliography{refer}
%\bibliographystyle{alphaspecial}

\end{document}